\documentclass{article}
\usepackage{arxiv}

\usepackage{graphicx} 

\newcommand{\secref}[1]{Section~\ref{#1}}
\newcommand{\secsref}[2]{Sections~\ref{#1} and~\ref{#2}}
\newcommand{\figref}[1]{Figure~\ref{#1}}
\newcommand{\figsref}[2]{Figures~\ref{#1} and~\ref{#2}}
\newcommand{\tabref}[1]{Table~\ref{#1}}
\newcommand{\tabsref}[2]{Tables~\ref{#1} and~\ref{#2}}

\newcommand{\myvec}[1]{\mathbf{#1}} 
\newcommand{\mat}[1]{\boldsymbol{#1}} 
\newcommand{\tensor}[1]{\boldsymbol{#1}} 
\newcommand{\tensorFour}[1]{\mathbb{#1}} 

\newcommand{\realNumbers}{\mathbb{R}}
\newcommand{\naturalNumbers}{\mathbb{N}}
\newcommand{\spaceOfDim}[2]{#1^#2}

\newcommand{\trans}[1]{#1^\mathrm{T}} 

\newcommand{\sobolevSpace}{H}
\newcommand{\functionSpace}{V}

\newcommand{\dx}{\,\mathrm{d}} 
\newcommand{\identity}{I} 

\newcommand{\boundary}{\Gamma}
\newcommand{\boundaryOf}[1]{\partial #1}
\newcommand{\dirichlet}[1]{#1_{\mathrm{D}}}
\newcommand{\domain}{\Omega}
\newcommand{\interface}{\Gamma}
\newcommand{\neumann}[1]{#1_{\mathrm{N}}}

\newcommand{\bodyforce}{b} 
\newcommand{\constitutiveTensor}{C}
\newcommand{\coord}{\boldsymbol{x}} 
\newcommand{\density}{\rho} 
\newcommand{\disp}{d} 
\newcommand{\massmat}{M} 
\newcommand{\normal}{n} 
\newcommand{\perturbationPotential}{\phi}
\newcommand{\perturbationPotentialJump}{\delta\phi}
\newcommand{\potential}{\Phi} 
\newcommand{\pressure}{p} 
\newcommand{\stiffmat}{K} 
\newcommand{\strain}{\varepsilon} 
\newcommand{\stress}{\sigma} 
\newcommand{\test}{w} 
\newcommand{\timeEnd}{T} 
\newcommand{\traction}{h} 
\newcommand{\ttime}{t} 
\newcommand{\velocity}{v} 

\newcommand{\xb}{\boldsymbol{x}}
\newcommand{\yb}{\boldsymbol{y}}

\newcommand{\dd}{\,\mathrm{d}}
\newcommand{\nablab}  {{\boldsymbol{\nabla}}}

\newcommand{\indDisc}{h}
\newcommand{\indFluid}{\mathrm{f}}
\newcommand{\indFsi}{\mathrm{fsi}}
\newcommand{\indSolid}{\mathrm{s}}

\newcommand{\indexedFluid}[1]{#1^\indFluid}
\newcommand{\indexedFsi}[1]{#1^\indFsi}
\newcommand{\indexedSolid}[1]{#1^\indSolid}
\newcommand{\indexedCoup}[2]{{#1}^{(#2)}}
\newcommand{\atFsiInterface}[1]{#1_{\indexedFsi{\interface}}}
\newcommand{\disc}[1]{#1_\indDisc} 

\newcommand{\discFunctionSpace}[1]{{\functionSpace_\indDisc}} 

\newcommand{\solidSolver}{\mathcal{S}}
\newcommand{\fluidSolver}{\mathcal{F}}
\newcommand{\convergenceCheck}{\mathcal{C}}
\newcommand{\accelerationOperator}{\mathcal{A}}
\newcommand{\fixedpointFunction}{\mathcal{H}}
\newcommand{\couplingResidual}{R}
\newcommand{\coupIter}{k}
\newcommand{\coupTol}{\epsilon}

\newcommand{\interpOp}{\mathcal{I}} 
\newcommand{\interpOpSolidFluid}{\interpOp^{\solidSolver\rightarrow\fluidSolver}}
\newcommand{\interpOpFluidSolid}{\interpOp^{\fluidSolver\rightarrow\solidSolver}}
\newcommand{\nodes}{\mathcal{N}}
\newcommand{\numNodes}{n}
\newcommand{\mesh}{\mathcal{T}}

\newcommand{\SoftwarePackage}[1]{\textsc{#1}} 
\newcommand{\dealII}{\SoftwarePackage{deal.II}}

\newcommand{\piBEM}{\SoftwarePackage{$\pi$-BEM}}
\newcommand{\precice}{\SoftwarePackage{preCICE}}

\newcommand{\ie}{i.e.,}
\newcommand{\cf}{c.f.,}

\newcommand{\fixedpoint}{fixed-point}
\newcommand{\fluidsolid}{fluid-structure}
\newcommand{\ost}{one-step-$\theta$}

\usepackage{xcolor}

\usepackage[T1]{fontenc}
\usepackage{lmodern}
\usepackage{pgfplots}
\usepackage{grffile}
\pgfplotsset{compat=newest}
\usetikzlibrary{intersections}
\usetikzlibrary{plotmarks}
\usetikzlibrary{arrows.meta}
\usepgfplotslibrary{patchplots}
\usepackage{amsmath,amssymb}
\usepackage{tikz}

\usepackage[utf8]{inputenc} 
\usepackage{hyperref}       
\usepackage{url}            
\usepackage{amsfonts}       
\usepackage{nicefrac}       
\usepackage{microtype}      
\usepackage[numbers]{natbib}
\usepackage{doi}

\usepackage{subcaption}

\usepackage{siunitx}
\usepackage{booktabs}

\usepackage{caption}
\usepackage{ifpdf}

\ifpdf
\usepackage{pdfsync}
\fi

\title{A partitioned BEM-FEM framework for {\fluidsolid} interaction of flexible hydrofoils}

\author{ \href{https://orcid.org/0000-0000-0000-0000}{\includegraphics[scale=0.06]{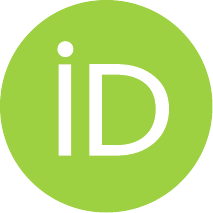}\hspace{1mm}Luca Cattarossi} \\
	MUSAM Research Unit\\
	IMT School for Advanced Studies Lucca\\
	Piazza S. Ponziano, 6, Lucca, 55100, Toscana, Italy\\
	\texttt{luca.cattarossi@imtlucca.it} \\
	\And
	\href{https://orcid.org/0000-0000-0000-0000}{\includegraphics[scale=0.06]{orcid.pdf}\hspace{1mm}Max Firmbach} \\
	Institute for Mathematics and Computer-Based Simulation\\
	Universit\"at der Bundeswehr M\"unchen\\
	Werner-Heisenberg-Weg 39,  Neubiberg, 85577, Bavaria, Germany\\
	\texttt{max.firmbach@unibw.de} \\
    \And
	\href{https://orcid.org/0000-0000-0000-0000}{\includegraphics[scale=0.06]{orcid.pdf}\hspace{1mm}Matthias Mayr} \\
	Institute for Mathematics and Computer-Based Simulation, Data Science \& Computing Lab\\
	Universit\"at der Bundeswehr M\"unchen\\
	Werner-Heisenberg-Weg 39,  Neubiberg, 85577, Bavaria, Germany\\
	\texttt{matthias.mayr@unibw.de} \\
    \And
	\href{https://orcid.org/0000-0000-0000-0000}{\includegraphics[scale=0.06]{orcid.pdf}\hspace{1mm}Andrea Mola} \\
	MUSAM Research Unit\\
	IMT School for Advanced Studies Lucca\\
	Piazza S. Ponziano, 6, Lucca, 55100, Toscana, Italy\\
	\texttt{andrea.mola@imtlucca.it} \\
    \And
	\href{https://orcid.org/0000-0000-0000-0000}{\includegraphics[scale=0.06]{orcid.pdf}\hspace{1mm}Alexander Popp} \\
	Institute for Mathematics and Computer-Based Simulation\\
	Universit\"at der Bundeswehr M\"unchen\\
	Werner-Heisenberg-Weg 39,  Neubiberg, 85577, Bavaria, Germany\\
	\texttt{alexander.popp@unibw.de} \\
    \And
	\href{https://orcid.org/0000-0000-0000-0000}{\includegraphics[scale=0.06]{orcid.pdf}\hspace{1mm}Marco Paggi} \\
	MUSAM Research Unit\\
	IMT School for Advanced Studies Lucca\\
	Piazza S. Ponziano, 6, Lucca, 55100, Toscana, Italy\\
	\texttt{marco.paggi@imtlucca.it} \\
}

\renewcommand{\shorttitle}{A partitioned BEM-FEM framework for FSI of flexible hydrofoils}

\begin{document}
\maketitle

\begin{abstract}
\noindent
This article presents a fluid-structure interaction (FSI) solver based on a partitioned coupling approach for studying the behavior of three-dimensional lift-generating bodies, such as wings and hydrofoils. The solver has been specifically developed for the early stages of the design process, which require rapid evaluations of the fluid-dynamic forces generated by each tested shape. To this end, the fluid model is based on quasi-potential flow theory. The resulting problem, governed by the Laplace equation and featuring nonlinear boundary conditions, is discretized in space using the Boundary Element Method (BEM) and in time using the backward Euler scheme. The structural domain is modeled using linear elasticity, discretized in space via the Finite Element Method (FEM), and advanced in time using a one-step-$\theta$ method. Data exchange between the BEM and FEM grids of the two solvers is managed through the open-source library preCICE for multiphysics surface coupling. Within the coupling framework, field interpolation between the fluid and solid grids is combined with implicit fixed-point iterations and acceleration techniques to enhance the robustness and convergence of the overall procedure. Numerical results obtained for benchmark cases from the literature confirm the stability and efficiency of the coupled FSI solver, with accuracy comparable to that of reference Navier--Stokes models.

\end{abstract}



\section{Introduction}
\label{sec:Introduction}

Hydrofoils have become an enabling technology in modern maritime engineering.
Their ability to generate lift and elevate a vessel above the water surface substantially reduces hydrodynamic resistance,
leading to higher speeds, improved energy efficiency, and enhanced maneuverability.
Consequently, hydrofoils are increasingly employed in high-performance sailing yachts, racing vessels, passenger ferries, autonomous surface vehicles,
and emerging sustainable maritime transportation concepts~\citet{Ng2025a,Speranza2024a}.
In these applications, the hydrodynamic performance of the hydrofoil is closely linked to its structural response.
Fluid-dynamic loads can induce deformations that alter the initial foil geometry, modify the local angle of attack, and thereby affect the generated lift and drag forces.
Accurate prediction of these hydro-elastic effects is therefore essential for the design, optimization, and safe operation of hydrofoil-based systems.

The development of modern hydrofoils relies heavily on numerical simulation.
Fluid-structure interaction (FSI) analyses provide valuable insight into the coupled behavior of the surrounding flow and the deformable structure,
allowing engineers to assess performance, investigate design alternatives, and optimize operating conditions before costly experimental campaigns or prototype manufacturing.
Two main families of solution algorithms have emerged:
(i) \emph{partitioned schemes} that iterate between the solid and the fluid fields and exchange coupling information,
see \citet{Badia2008,Gerbeau2003a,Kuettler2009a,Kuttler2008,Nobile2008a,vanBrummelen2005a} and many others;
(ii) \emph{monolithic solvers} that assemble a global nonlinear system containing all fields and solve the related equations simultaneously, see e.g.~\citet{Barker2010,Bazilevs2008a,Deparis2016,Gee2011,Heil2008a,Jodlbauer2019a,Langer2016,Mayr2015,Mayr2020a}.

Yet, modeling of the fluid field through the incompressible Navier--Stokes equations is computationally demanding,
limiting the applicability of FSI schemes to the design-space exploration, uncertainty quantification, and optimization studies,
which require evaluating the response of a large number of models with different input parameters.
To address this challenge, reduced-cost modeling strategies have attracted increasing interest.
For flapping hydrofoils under periodic flow conditions,
specialized flow solvers accounting for a prescribed motion of the hydrofoil have been proposed based on simultaneous space-time discretizations~\citet{Lotz2024b}
or projection-based reduced-order models~\citet{Lotz2024a}.
In particular, potential-flow formulations provide an efficient alternative to full Navier--Stokes simulations for streamlined lifting bodies operating at moderate angles of attack,
while retaining the capability to accurately predict the dominant hydrodynamic loads~\citet{HESS19671, LiuEtAl1996, PhillipsEtAl2001}.
Because of their lower numerical cost, potential-flow solvers remain widely used among aircraft and vessel designers,
particularly during early design stages~\citet{HESS19671, LiuEtAl1996, PhillipsEtAl2001}, when rapid feedback is required
and insufficient data are available for higher-fidelity solvers, as well as for analyses of cruising conditions.
When combined with suitable structural models,
such approaches offer the potential to capture the essential hydro-elastic behavior at a small fraction of the computational cost of conventional FSI frameworks.
In addition, the BEM offers a further advantage for fluid-structure interaction problems, as it does not require the deformation of a volumetric computational mesh. Thus, there is no need to increase the number of unknowns by including the displacement field. Indeed the latter can also become distorted, cause the simulation to crash and further increase the computational cost (since grid displacements are vector variables).
Due to its ability to deliver very accurate pressure force estimates while requiring very limited computational resources, potential flow theory has established itself as a key technique in aerospace and naval engineering and is adopted for the fluid dynamics simulations in the present work.

When discussing lifting surfaces in the context of potential flow methods, a distinction is usually made between approaches that linearize boundary conditions, such as lifting line~\citet{PhillipsEtAl2001} and lifting surface theory~\citet{LiuEtAl1996}, and those that impose the exact Neumann non-penetration boundary condition on body-fitted computational grids \citet{HESS19671}. The latter methods are commonly discretized using the boundary element method (BEM) and offer a significant advantage over linearized approaches in their ability to handle complex geometries while retaining a low computational cost. This makes these methods particularly competitive in the presence of bodies with finite thickness and configurations involving arbitrarily shaped hydrodynamic bodies surrounding lifting surfaces.

While extensive research has been devoted to FSI frameworks with fluid solvers based on finite-volume and finite-element discretizations of the Navier--Stokes equations, considerably fewer studies have investigated hydroelastic coupling between body-fitted boundary-element potential-flow solvers and finite-element solid models~\citet{Anevlavi2026,Faye2024,Li2016,Maljaars2018Validation,Maljaars2018BEM}.
As a result, there remains a lack of computational frameworks that combine the efficiency of modern BEM-based hydrodynamic solvers with the flexibility of contemporary FEM-based structural analysis.

To address this gap, we propose a partitioned FSI framework for flexible hydrofoils that interfaces a BEM solver for three-dimensional quasi-potential flows with a FEM solver for deformable solid bodies.
The main novelty of this work is the development of a hydro-elastic simulation framework that combines a three-dimensional quasi-potential-flow BEM formulation with a FEM structural model within a partitioned coupling environment.
The resulting methodology enables the simulation of flexible hydrofoils at computational costs significantly lower than those of conventional FSI approaches based on Navier--Stokes equations, while retaining the capability to capture the dominant hydro-elastic effects.
The fluid model is based on the geometry-aware BEM formulation presented in our previous work~\citet{CATTAROSSI2026257}, which incorporates an explicit wake representation and a nonlinear Kutta condition to accurately predict the hydrodynamic loads generated by lifting surfaces. In particular, the fluid dynamics solver computes accurate local pressure values at the fluid degrees of freedom. These values are then directly used as stress boundary conditions in the solid problem, rather than reconstructing them indirectly from integral mass and momentum balances, as is done in other approaches~\citet{Ragni2011}.
The structural response is described by the equations of linear elastodynamics and discretized using the FEM.

Coupling of the two solvers is achieved through the library {\precice}~\citet{Bungartz2016, Chourdakis2022},
which provides a modular black-box coupling environment including data mapping between non-matching meshes, implicit coupling iterations, and convergence acceleration techniques.
The resulting partitioned framework allows the independent development and execution of the fluid and solid solvers while ensuring a consistent transfer of shared quantities at the fluid-structure interface.
In particular, displacements and velocities of the deformable body are transferred to the fluid solver to update the hydrofoil geometry and enforce the kinematic coupling conditions,
whereas hydrodynamic pressure loads computed by the BEM formulation are transferred to the solid solver as Neumann boundary conditions for the solid mechanics problem.

Compared to conventional FSI approaches using the incompressible Navier--Stokes equations in the flow field,
the proposed framework substantially reduces computational cost while retaining the capability to capture the dominant hydro-elastic effects governing the deformation of flexible hydrofoils.
This makes the approach particularly attractive for design studies, parametric investigations, optimization procedures, and uncertainty quantification workflows, where a large number of model evaluations is required.

To demonstrate these advantages, the remainder of this work presents the underlying mathematical and computational framework
before assessing its performance for a representative hydro-elastic application. Thus, the remainder of this manuscript is structured as follows. Section~\ref{sec:Mathematical models and their discretization} introduces the equations and numerical discretization adopted for the solid and fluid dynamics solvers. Section~\ref{sec:Coupling} describes the coupling strategy and its implementation within the preCICE framework, including the management of interface data transfer. Section~\ref{sec:NumericalExamples} provides a description of the application case and of the results obtained. Finally, Section~\ref{sec:Conclusions} summarizes the main results and outlines possible directions for future developments.

\section{Mathematical models and their discretization}
\label{sec:Mathematical models and their discretization}

In this work, we consider the governing equations and discretizations of a {\fluidsolid} interaction problem.
First, we introduce the individual physical fields, namely the fluid and solid fields in \secsref{sec:BEM}{sec:GovEqSolid}. Afterwards,
we formulate the {\fluidsolid} coupling conditions and the resulting interaction problem in \secref{sec:FsiCouplingConditions}.

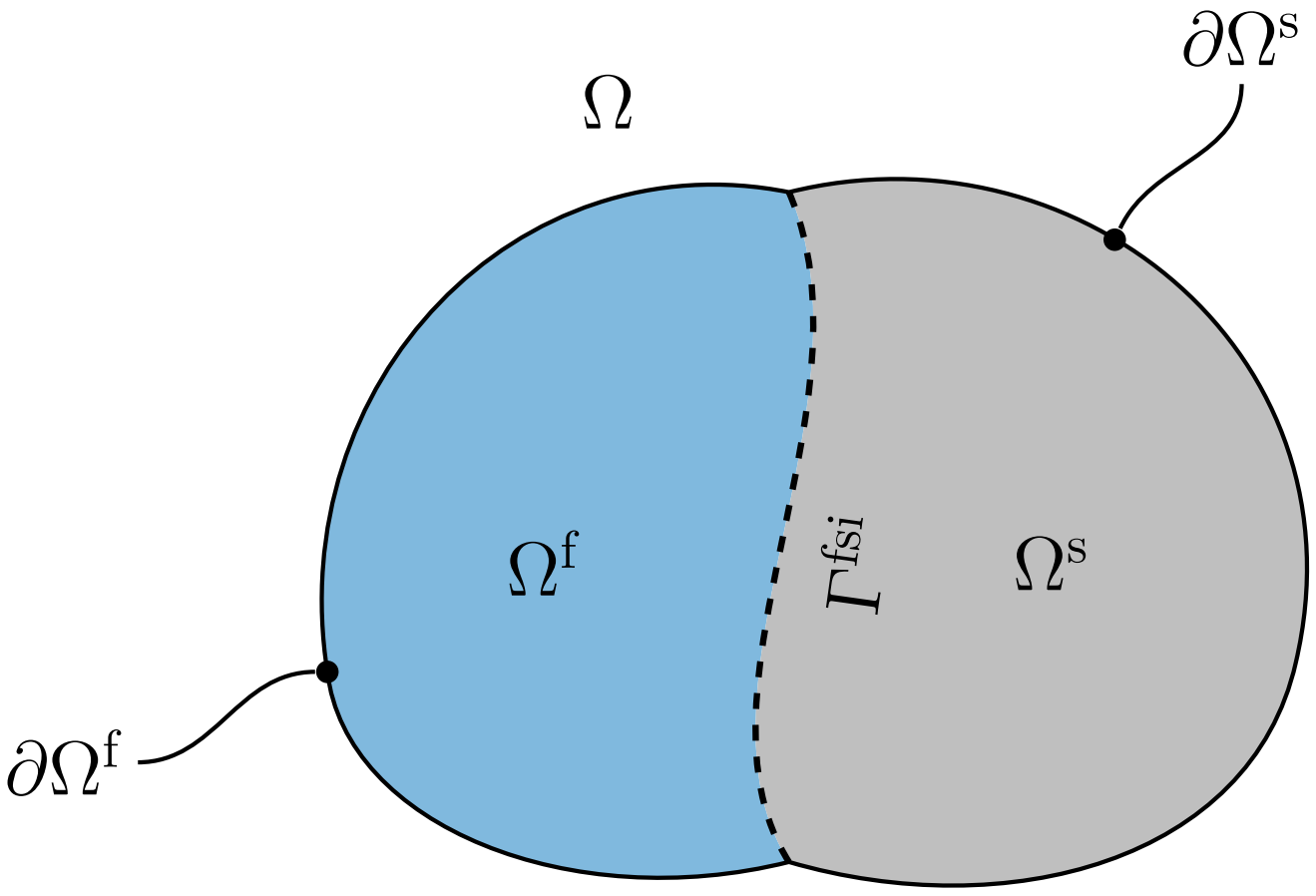
\begin{figure}
\centering
\begin{tikzpicture}[scale=1.2, font=\Large]
\definecolor{matlabblue}{RGB}{0,114,189}


\fill[matlabblue!50]
  (3,0.45) 
  .. controls (2.4,1.4) and (3.5,3.0) .. (3,4.15) 
  .. controls (1.5,4.45) and (0.2,3.1) .. (0.45,1.5) 
  .. controls (0.55,0.65) and (1.8,0.15) .. (3,0.45) 
  -- cycle;

\fill[gray!50]
  (3,0.45) 
  .. controls (4.2,0.1) and (5.55,0.45) .. (5.8,1.55) 
  .. controls (6.2,3.25) and (4.6,4.55) .. (3,4.15) 
  .. controls (3.5,3.0) and (2.4,1.4) .. (3,0.45) 
  -- cycle;

\draw[thick]
  (3,0.45)
  .. controls (4.2,0.1) and (5.55,0.45) .. (5.8,1.55)
  .. controls (6.2,3.25) and (4.6,4.55) .. (3,4.15)
  .. controls (1.5,4.45) and (0.2,3.1) .. (0.45,1.5)
  .. controls (0.55,0.65) and (1.8,0.15) .. (3,0.45)
  -- cycle;

\draw[very thick, dashed, black]
  (3,0.45)
  .. controls (2.4,1.4) and (3.5,3.0) .. (3,4.15);

\node at (1.65, 2.10) {$\indexedFluid{\domain}$};
\node at (4.45, 2.10) {$\indexedSolid{\domain}$};
\node at (2.00, 4.65) {$\domain$};
\node[rotate=82] at (3.35,2.1) {$\indexedFsi{\interface}$};

\node[align=center] at (-1.0, 1.0) {$\indexedFluid{\boundaryOf{\domain}}$};
\node[circle, fill=black, inner sep=1.5pt] (A1) at (0.45, 1.5) {};
\node (B1) at (-0.7, 1.0) {};
\draw[thick] (A1) to[out=180, in=360] (B1);

\node[align=center] at (5.5, 5.0) {$\indexedSolid{\boundaryOf{\domain}}$};
\node[circle, fill=black, inner sep=1.5pt] (A1) at (4.8, 3.8875) {};
\node (B1) at (5.5, 4.85) {};
\draw[thick] (A1) to[out=65, in=270] (B1);

\end{tikzpicture}
\caption{Visualization of the full computational domain and its decomposition into fluid and solid regions,
with the respective boundaries and the {\fluidsolid} coupling interface.}
\label{fig:fluid_solid_domain}
\end{figure}

The following notation is adopted throughout the article:
superscripts~$\indexedFluid{(\cdot)}$, $\indexedSolid{(\cdot)}$, and~$\indexedFsi{(\cdot)}$ denote quantities associated with the
fluid field, solid field, and {\fluidsolid} interface, respectively. The domain~$\domain$ is decomposed into a fluid domain~$\indexedFluid{\domain}$
and a solid domain~$\indexedSolid{\domain}$ such that $\domain = \indexedFluid{\domain} \cup \indexedSolid{\domain}$, with the
respective boundaries denoted by $\boundaryOf{\indexedSolid{\domain}}$ and $\boundaryOf{\indexedFluid{\domain}}$.
The {\fluidsolid} interface~$\indexedFsi{\interface} = \boundaryOf{\indexedSolid{\domain}} \cap \boundaryOf{\indexedFluid{\domain}}$
serves as the interaction surface between the two domains, with $\indexedFluid{\domain} \cap \indexedSolid{\domain} = \emptyset$.
A visualization of the full computational domain and its decomposition into a fluid domain and a solid domain with the respective
boundaries and the {\fluidsolid} interface is shown in \figref{fig:fluid_solid_domain}. Considering boundary conditions, the
generic boundary of a domain is partitioned into a Dirichlet part, a Neumann part, and the {\fluidsolid} interface such
that~$\boundaryOf{\domain} = \boundary = \dirichlet{\boundary} \cup \neumann{\boundary} \cup \indexedFsi{\boundary}$.

Further, let $D \subset \realNumbers^{3}$ be a bounded domain with Lipschitz boundary $\boundaryOf{D}$.
For $s \in \naturalNumbers_0$, we denote by $\sobolevSpace^s(D)$ the classical Sobolev space,
with corresponding product space $[\sobolevSpace^s(D)]^{3}$.
For $s > \tfrac{1}{2}$, the trace operator
$T : \sobolevSpace^s(D) \to \sobolevSpace^{s-\frac{1}{2}}(\boundaryOf{D})$
is well-defined and continuous. We refer to $\sobolevSpace^{s-\frac{1}{2}}(\boundaryOf{D})$
as the associated trace space on $\boundaryOf{D}$. In particular,
$\sobolevSpace^{\frac{1}{2}}(\boundaryOf{D})=T\sobolevSpace^1(D)$.
Analogously, we define the vector-valued trace space $[\sobolevSpace^{s-\frac{1}{2}}(\boundaryOf{D})]^3$.
We use the subscript $(\cdot)_h$ to denote discrete counterparts of continuous quantities.

\subsection{Numerical approximation of the fluid field based on the Boundary Element Method}
\label{sec:BEM}

This section introduces the numerical approximation adopted for the fluid field. The fluid dynamics problem is modeled under the assumption of potential
flow and discretized using the Boundary Element Method (BEM). For the sake of conciseness, a general overview of the computational fluid dynamics solver is provided. For further
details, the reader is referred to~\citet{CATTAROSSI2026257}.

We consider a fluid domain~$\indexedFluid{\domain} \subset \spaceOfDim{\realNumbers}{3}$, with a boundary defined
as~$\boundaryOf{\indexedFluid{\domain}} = \indexedFluid{\boundary} = \indexedFluid{\dirichlet{\boundary}} \cup \indexedFluid{\neumann{\boundary}} \cup \indexedFsi{\boundary}$.
Hereby, $\indexedFluid{\dirichlet{\boundary}}$ is considered to be the Dirichlet part of the boundary, $\indexedFluid{\neumann{\boundary}}$ denotes
the Neumann part of the boundary and $\indexedFsi{\boundary}$ the {\fluidsolid} interface, respectively. All subsets of the boundary do not intersect
with each other,
{\ie} $\indexedFluid{\dirichlet{\boundary}} \cap \indexedFluid{\neumann{\boundary}}
= \indexedFluid{\dirichlet{\boundary}} \cap \indexedFsi{\boundary}
= \indexedFluid{\neumann{\boundary}} \cap \indexedFsi{\boundary} = \emptyset$.

In the analysis of a flow field that runs over a slender body aligned with the free-stream velocity, the vorticity is confined to the
boundary layer region and to a thin wake following the body. This means that it is reasonable to approximate the fluid as inviscid and the flow field with velocity~$\indexedFluid{\myvec{\velocity}}\left(\xb,\ttime\right)$ as irrotational and incompressible and hence the following conditions apply:
\begin{align}
\nabla \cdot \indexedFluid{\myvec{\velocity}} & = 0, \label{eq:Continuity}\\
\nabla \times \indexedFluid{\myvec{\velocity}} & = 0. \label{eq:Inviscid}
\end{align}
Under these assumptions, the velocity field can be expressed as the gradient of a scalar
potential function $\potential(\boldsymbol{\coord},\ttime)$:
\begin{equation}
\indexedFluid{\myvec{\velocity}} = \nabla \potential \qquad \text{ in } \indexedFluid{\domain}.
\label{eq:velocity_potential}
\end{equation}
%
Substituting Eq.~\eqref{eq:velocity_potential} into the continuity equation, Eq.~\eqref{eq:Continuity}, leads to
the \emph{Laplace equation}
\begin{align*}
\Delta \potential &= 0  \qquad \text{ in } \indexedFluid{\domain},
\end{align*}
while the \emph{steady Bernoulli equation} reads
\begin{align*}
\frac{1}{2}\left\|\nabla\potential\right\|^2 +\frac{\indexedFluid{\pressure}}{\indexedFluid{\density}} &= C \qquad \text{ in } \indexedFluid{\domain}.
\end{align*}
The fluid density $\indexedFluid{\density}$ is assumed constant, and $\indexedFluid{\pressure}(\coord,\ttime)$ denotes the local static pressure. This formulation replaces the full Navier--Stokes equations with an elliptic boundary-value problem, thereby substantially reducing the computational cost. It separates the potential $\potential$ from the pressure $\indexedFluid{\pressure}$. Consequently, solving the Laplace problem first yields the velocity potential, and the pressure field is then recovered in a post-processing step via the Bernoulli equation.

It is also convenient to split the potential $\potential(\coord)$
into the sum of a \emph{mean flow potential}~$\myvec{V}_{\infty}\cdot\coord$ (due to the free-stream velocity~$\myvec{V}_{\infty}$)
and the so-called \emph{perturbation potential}~$\perturbationPotential(\coord)$, namely
\begin{align*}
\potential(\coord)
& = \myvec{V}_{\infty}\cdot\coord +
\perturbationPotential(\coord),
\end{align*}
yielding the following decomposition of the velocity field
\begin{align*}
\indexedFluid{\myvec{\velocity}}(\myvec{\coord}) = \nabla\potential(\coord) = \myvec{V}_{\infty} +
\nabla\perturbationPotential(\coord).
\end{align*}
The perturbation potential still satisfies the Laplace equation
\begin{equation}\label{eq:laplacian_perturb}
\Delta\perturbationPotential = 0 \quad \text{ in } \indexedFluid{\domain}.
\end{equation}
Over the past decades, numerous mathematical and numerical models have been proposed to address and solve this class of fluid-dynamic problems \citet{HESS19671, LiuEtAl1996, PhillipsEtAl2001}.
Most of these approaches differ in the way they treat the boundary conditions associated with the potential flow equation, {\ie} the Laplace equation. Among these, one of the most effective
approaches imposes a non-penetration (Neumann) boundary condition on the surface of the body, as originally proposed by Hess and Smith \citet{HESS19671}:
\begin{equation}\label{eq:body_Neumann_bc}
\perturbationPotential_n := \nablab \perturbationPotential \cdot \indexedFluid{\myvec{\normal}} = -\indexedFluid{\myvec{\normal}}\cdot\myvec{V}_{\infty} \quad \text{ on } \indexedFluid{\neumann{\boundary}}.
\end{equation}
As the name suggests, the perturbation potential represents the flow response in the presence of an object. Clearly, this influence is expected to fade at
an infinite distance from the body itself. Thus, a possible condition for the perturbation potential on the far-field boundary 
is the homogeneous Dirichlet condition
\begin{equation}\label{eq:far_field_Dirichlet_bc}
\perturbationPotential = 0 \quad \text{ on } \indexedFluid{\dirichlet{\boundary}}.
\end{equation}
An accurate estimate of the perturbation potential is obtained based on the boundary integral formulation of the governing equations.
This approach allows to discretize only the boundary of the domain rather than its entire volume. As a direct result, the number
of degrees of freedom (DoFs) is greatly reduced. To rewrite Eq.~\eqref{eq:laplacian_perturb}
as a Boundary Integral Equation (BIE), we employ the fundamental solution (or Green’s function) of the Laplace equation, thus obtaining:
\begin{equation}\label{eq:BIE}
  \perturbationPotential(\coord) =\int_{\indexedFluid{\boundary}}G(\yb-\coord)\frac{\partial \perturbationPotential}{\partial n}(\boldsymbol{y})\dd s_y
-\int_{\indexedFluid{\boundary}}\perturbationPotential(\boldsymbol{y}){\nablab G(\yb-\coord)\cdot\indexedFluid{\myvec{\normal}}(\yb)}\dd s_y,
\ \ \forall\coord\in\domain,
\end{equation}
where in this case $\yb\in\indexedFluid{\boundary}$ is a generic integration point on the domain boundary --- as indicated by the subscript
in the differential $\dd s_y$ --- and $\indexedFluid{\myvec{\normal}}(\yb)$ is the outward unit normal vector to the boundary $\indexedFluid{\boundary}$.
The Green's function in this formulation is the free-space Green's function $G(\yb-\xb) = \frac{1}{4\pi|\yb-\xb|}$, thus its gradient is $\nablab G(\yb-\xb) = (\yb-\xb)/(-4\pi|\yb-\xb|^3)$.

The numerical discretization of Eq.~\eqref{eq:BIE} leads to a real-valued BEM. Such discretizations are
based on standard Lagrangian finite element spaces defined on $\indexedFluid{\interface}$, also used to describe the geometry.
For the integrals in Eq.~\eqref{eq:BIE} to be bounded, the perturbation potential $\perturbationPotential$
and its normal derivative $\frac{\partial \perturbationPotential}{\partial \normal}$ must lie in the spaces $\indexedFluid{\functionSpace}_{\phi}$ and $\indexedFluid{\functionSpace}_{\phi_n}$, respectively, defined as

\begin{equation*}
\begin{aligned}
\indexedFluid{\functionSpace}_{\phi} &:= \left\{ \perturbationPotential \in H^{\frac{1}{2}}(\indexedFluid{\boundary})   \right\}
\qquad \text{and} \qquad
\indexedFluid{\functionSpace}_{\phi_n} &:= \left\{ \frac{\partial \perturbationPotential}{\partial n} \in H^{-\frac{1}{2}}(\indexedFluid{\boundary})   \right\}.
\end{aligned}
\end{equation*}
Let $\indexedFluid{\disc{\mesh}}$ be a quadrilateral mesh of~$\indexedFluid{\boundary}$ with nodes $\indexedFluid{\nodes} := \{\indexedFluid{\coord}_1, \dots, \indexedFluid{\coord}_{\indexedFluid{\numNodes}}\}$.
Then, the discretized spaces $\indexedFluid{\functionSpace}_{\phi, h}$ and $\indexedFluid{\functionSpace}_{\phi_n, h}$ are constructed as conforming finite-dimensional subspaces of $\indexedFluid{\functionSpace}_{\phi}$ and $\indexedFluid{\functionSpace}_{\phi_n}$, respectively, given by
\begin{align}\label{eq:shape_functs}
  \indexedFluid{\functionSpace}_{\phi, h} &:= \left\{ \phi_h \in C^0(\indexedFluid{\disc{\boundary}})  :  \phi_{h|K} \in \mathcal{Q}^{r}(K), \,K \in \indexedFluid{\disc{\mesh}}   \right\}  \equiv \text{span}\{\psi_i\}_{i=1}^{N_V}, \\
  \indexedFluid{\functionSpace}_{\phi_n, h} &:= \left\{ \gamma_h \in C^0(\indexedFluid{\disc{\boundary}})  :  \gamma_{h|K} \in \mathcal{Q}^{s}(K), \,K \in \indexedFluid{\disc{\mesh}}   \right\}  \equiv \text{span}\{\varphi_k\}_{k=1}^{N_Q}.
\end{align}
Here, on each cell $K$ located on the boundary, 
$\mathcal{Q}^{r}(K)$ and $\mathcal{Q}^{s}(K)$ are the spaces of polynomials of order $r$ and $s$, respectively, in each coordinate direction, while $\perturbationPotential_{h|K}$ and $\gamma_{h|K}$ denote the corresponding polynomial functions.
The variables $\psi_i$ and $\varphi_k$ denote the Lagrangian shape function associated with the $i$-th and $k$-th degree of freedom.
Thus, we can define functions $\disc{\perturbationPotential} \in \indexedFluid{\functionSpace}_{\phi, h}$ and $\gamma_h \in \indexedFluid{\functionSpace}_{\phi_n, h}$ that approximate $\perturbationPotential$ and $\frac{\partial\perturbationPotential}{\partial n}$, respectively, in the discretized spaces. The generic element of the discretized space reads
\begin{equation}
\phi_h(\coord)=\sum_{j=1}^{N_V}\hat{\phi}_j \psi_j(\coord)
\qquad \text{and} \qquad
\gamma_h(\coord)=\sum_{j=1}^{N_Q}\hat{\gamma}_j \varphi_j(\coord),
\end{equation}
where the vector $\hat{\boldsymbol{\perturbationPotential}}\in\mathbb{R}^{N_V}$ contains the values of the discretized potential $\disc{\perturbationPotential}$ on each collocation point
located on the wing surface $\indexedFluid{\boundary_B}$, and the vector $\hat{\boldsymbol{\gamma}}\in\mathbb{R}^{N_Q}$ contains the values of the discretized normal potential derivatives.
We remark that the polynomial degrees selected for the primal and dual unknown discretization are equal in the present work, namely $r=s$.
A study on the impact of the degrees of the spaces on the solution accuracy was carried out in~\citet{Giuliani2013}, where it was pointed out that the use of different
spaces for $\phi$ and $\frac{\partial \phi}{\partial n}$ does not lead to a significant accuracy gain with
respect to using the same basis functions for the two unknowns.
So, in the aforementioned numerical setup, $N_V = N_Q$ represents the overall number of degrees of freedom of the discretized problem, which reads

\begin{equation}
(\alpha+N) \hat{\phi} - D \hat{\gamma} = 0,
\label{LaplaceLinearSystem}
\end{equation}
where
\begin{enumerate}
\item{$\alpha$ is a diagonal matrix with the values $\alpha(x_i)$, where $x_i$ represents the i-th collocation point;}
\item{
\begin{equation*}
N_{ij}=\sum_{k=1}^K \int_{\hat{K}} \dfrac{\partial G}{\partial n}(x_i - x(u,v)) \psi^j(u,v) J^K(u,v) du\, dv,
\end{equation*}
where $\hat{K}$ represents the reference cell, $J^K(u,v)$ is the determinant of the first fundamental form for
each panel $K$, $u$ and $v$ are the local coordinates on the reference panel $\hat{K}$;}
\item{
\begin{equation*}
D_{ij}=\sum_{k=1}^K \int_{\hat{K}} G(x_i- x(u,v)) \psi^j(u,v) J^K(u,v) du\,dv.
\end{equation*}
}
\end{enumerate}
Consistently with this formulation, the fluid dynamics solver used is based on the {\piBEM} library~\citet{pi-BEM}, which employs an iso-parametric discretization of arbitrary order based
on Lagrangian finite elements. The library is geometry-aware \citet{heltaiEtAlACMTOMS2021} and interfaces directly with CAD models, allowing for automatic generation of grid points on the
prescribed surfaces. This potential model, described by Eq.~\eqref{eq:laplacian_perturb} and its boundary conditions given by Eq.~\eqref{eq:body_Neumann_bc} and Eq.~\eqref{eq:far_field_Dirichlet_bc}, does
not allow for an accurate prediction of the forces exchanged between the fluid and the body immersed in it. This is known as D'Alembert paradox~\citet{GRIMBERG20081878}. It cannot be used
for the analysis of load-bearing surfaces, as it does not take the wake into account. To overcome this limitation, the model has been recently extended in \citet{CATTAROSSI2026257} by introducing a zero-thickness
free vortex sheet detaching from the trailing edge, leading to the \emph{quasi-potential} flow theory~\citet{GENNARETTI1996281, morinoGennaretti1992}.  Hence, the wake is treated as an additional
boundary~$\indexedFluid{\boundary_W}$, where the unknown is the jump of the perturbation potential. The correct value of this jump~$\perturbationPotentialJump$ is enforced through the
nonlinear Kutta condition, which ensures the continuity of the pressure at the trailing edge. The modifications to the system
described by Eq.~\eqref{LaplaceLinearSystem} associated with the wake treatment are described in detail in~\citet{CATTAROSSI2026257}. Once the solution of the potential problem is obtained, the wake is ``relaxed'' by computing the velocity at the wake points. 
The resulting nonlinear system is solved by means of Newton's method and the solver is typically able to converge to the solution in a few iterations.

\subsubsection{Unsteady algorithm}
\label{subsec:unsteady}

The formulation for solving potential flow problems in Section~\ref{sec:BEM} is not suitable for FSI including transient effects. To overcome these limitations, the original
solver requires several modifications. This section outlines the main modifications implemented in the computational
framework, with particular emphasis on the treatment of the non-penetration Neumann boundary condition and on the changes
made to the motion of the wake sheet.

\paragraph{\textbf{Unsteady formulation}}

The Laplace equation introduced in the previous section can naturally be extended to account for unsteady flow conditions by allowing the velocity potential to depend explicitly on
time, {\ie} $\perturbationPotential = \perturbationPotential(\myvec{\coord},\ttime)$. Under the assumptions of an inviscid and incompressible fluid as well as an irrotational flow,
Eq.~\eqref{eq:laplacian_perturb} turns into
\begin{align}
\label{eq:lap_pertub_time}
\Delta \perturbationPotential = 0 \qquad \text{in } \indexedFluid{\domain} \times (0, \timeEnd].
\end{align}
In fact, Eq.~\eqref{eq:lap_pertub_time} defines an elliptic problem in which any change in the boundary conditions is instantaneously propagated throughout the entire fluid domain. Although the Laplace equation does not show explicit dependence on time, the explicit time dependence of the potential is, as will be shown, induced by unsteady boundary conditions. In addition, the Bernoulli equation which links pressure to flow potential, has to be updated to the unsteady conditions. For the perturbation potential $\perturbationPotential$ it reads
\begin{equation*}
\begin{aligned}
    \frac{\partial\perturbationPotential}{\partial t} + \frac{\left|\myvec{V}_{\infty} +\nabla\perturbationPotential\right|^2}{2} + \frac{p}{\density} = C(t).
\end{aligned}
\end{equation*}
The free-stream velocity $\myvec{V}_\infty$ is also constant in the unsteady formulation. To determine $C(t)$, the equation is evaluated at a point infinitely far from the body, where both the perturbation potential and its time derivative vanish. So, the Bernoulli equation reads
\begin{align*}
    \frac{\left|\myvec{V}_{\infty}\right|^2}{2} + \frac{p_\infty}{\density} = C(t)
\end{align*}
Moreover, the 
gauge pressure ($p_\infty =  p -p_{atm}$)
is set to zero, since pressure is defined up to an arbitrary reference constant (the atmospheric pressure). Under these far-field conditions, the constant $C(t)$ becomes
\begin{equation*}
\begin{aligned}
    C(t) = \frac{\left|\myvec{V}_{\infty}\right|^2}{2}.
\end{aligned}
\end{equation*}
Since the fluid grid moves in our FSI framework, the Eulerian time derivative appearing in the unsteady Bernoulli equation cannot be directly evaluated at fixed spatial positions. Therefore, an Arbitrary Lagrangian-Eulerian (ALE) formulation is adopted, which relates the Eulerian time derivative to the time derivative computed on the moving grid via the grid velocity $\indexedFluid{\myvec{\velocity}}_g$. This relation states
\begin{equation*}
\begin{aligned}
    \frac{\partial\perturbationPotential}{\partial t} = \frac{\delta\perturbationPotential}{\delta t} - \indexedFluid{\myvec{\velocity}}_g \cdot\nabla\perturbationPotential,
\end{aligned}
\end{equation*}
where $\delta\perturbationPotential/\delta\ttime$ denotes the time derivative evaluated at a fixed grid point in the moving computational frame.
The grid velocity is induced by the deformation of the fluid-structure interface and is assumed to coincide with the time derivative of the displacement computed on the body surface and is given by
\begin{align*}
\indexedFluid{\myvec{\velocity}}_g
= \left. \indexedSolid{\myvec{\velocity}} \right|_{\indexedFsi{\interface}}
= \left. \frac{d\indexedSolid{\myvec{\disp}}}{d\ttime}\right|_{\indexedFsi{\interface}}.
\end{align*}
Inserting these intermediate results into the Bernoulli equation, we obtain the expression for the pressure field after some manipulation:
\begin{align*}
    \indexedFluid{\pressure} = \indexedFluid{\density}\left[\frac{1}{2} \left| \nabla \perturbationPotential \right|^2 + \nabla \perturbationPotential \cdot (\indexedFluid{\myvec{\velocity}}_g - \myvec{V}_{\infty} - \nabla \perturbationPotential) - \frac{\delta \perturbationPotential}{\delta \ttime}\right].
\end{align*}

\paragraph{\textbf{Moving body boundary}}

A key difference from the steady formulation lies in the treatment of boundary conditions of the body, $\indexedFluid{\boundary_B}$, which coincides with the interface $\indexedFsi{\interface}$. In fact, in the presence of a moving or deforming boundary,
the Neumann non-penetration condition must be reformulated by also considering the movement of the body mesh. This leads to
\begin{align}\label{eq:moove_BC}
\frac{\partial \perturbationPotential}{\partial n} = \left( \indexedFluid{\myvec{\velocity}}_g - \myvec{V}_{\infty} \right) \cdot \indexedFluid{\myvec{\normal}} \qquad \text{on } \indexedFluid{\boundary} \times (0, \timeEnd],
\end{align}
where $\indexedFluid{\myvec{\velocity}}_g$ denotes, again, the local velocity of the deforming body wall.
From a physical point of view, the inclusion of a moving boundary is essential to accurately capture the effects of FSI.

When hydrodynamic loads cause the wing to deform, the geometry of the body changes with time, altering the flow field. Specifically, wing flexing alters the local orientation of the surface relative to the incoming flow, thus changing the local angle of attack. Upward deformation
generally leads to a reduction in the effective angle of attack, resulting in a decrease in the generated lift. This phenomenon consequently tends to reduce
the deformation, giving rise to a stabilizing feedback mechanism. This hydroelastic interaction continues until convergence, when the deformation of the wing reaches its steady state.

\paragraph{\textbf{Far-field and wake boundaries}}

\begin{figure}
\centering

  \ifpdf
  \resizebox{0.7\textwidth}{!}{
    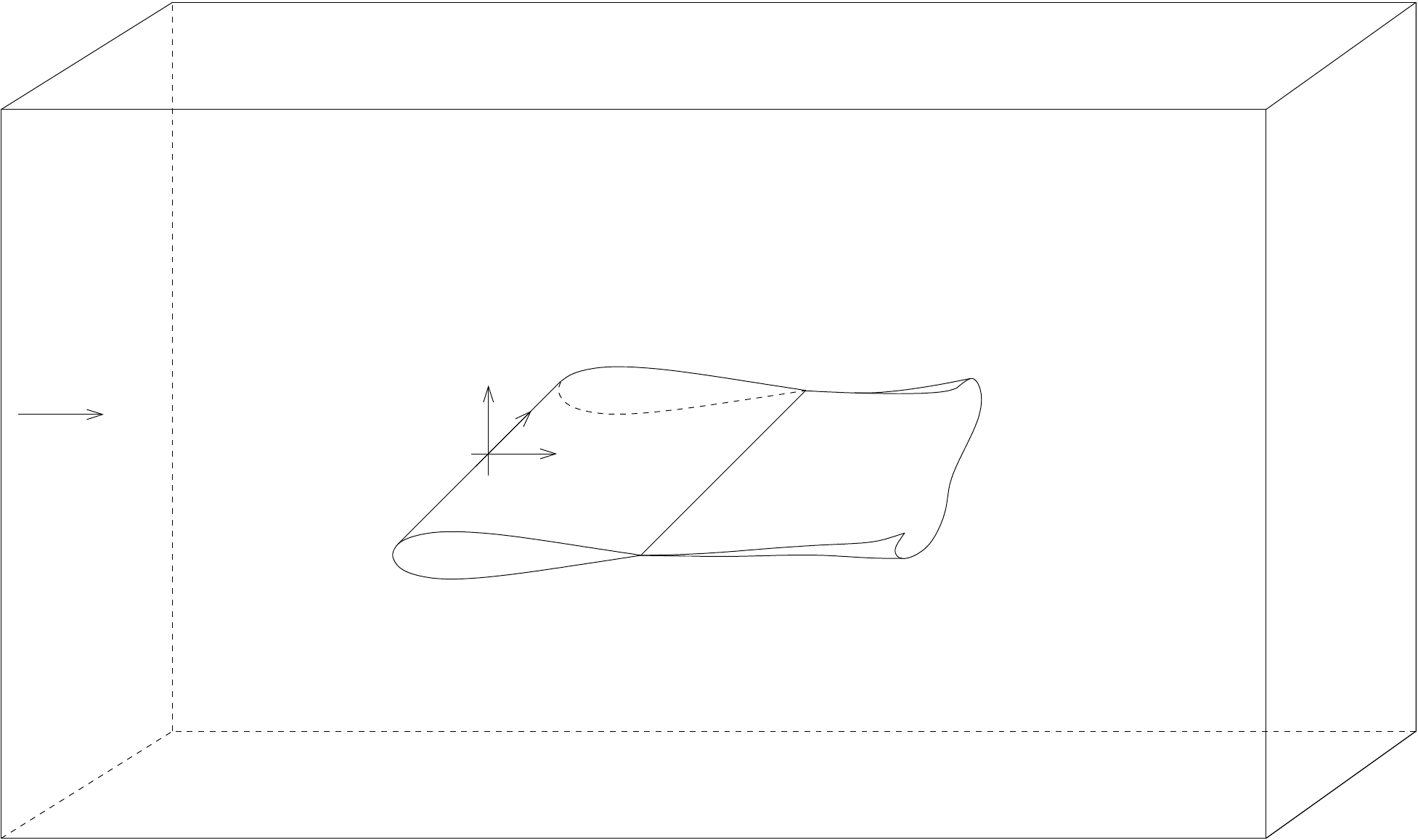
  }
  \else
  \resizebox{0.7\textwidth}{!}{
    \input{./FIGURES/XFIG/naca_domain_wake_FSI.pstex_t}
  }
  \fi

\caption{Fluid domain used in the BEM formulation: The computational domain~$\indexedFluid{\domain}$ and the relevant boundary subsets $\indexedFluid{\boundary_B}$, $\indexedFluid{\boundary_\infty}$, $\indexedFluid{\boundary_{TE}}$, and $\indexedFluid{\boundary_W}$ are shown with the body-fixed reference frame.} \label{fig:FluidDom}
\end{figure}

We remark that the tank and the wake regions are also complementary parts of the fluid domain $\indexedFluid{\domain}$, as shown in~\figref{fig:FluidDom}.
In our case, the tank represents the far-field boundary $\indexedFluid{\boundary_\infty}$. Here, a homogeneous Dirichlet boundary condition is imposed, which requires that the perturbation potential $\perturbationPotential$ tends to zero. On the other hand, $\indexedFluid{\boundary_W}$ represents the wake boundary and $\indexedFluid{\boundary_{TE}}$ the trailing edge, where the continuity of the pressure is ensured by the nonlinear Kutta condition.

\paragraph{\textbf{Wake update}}

An additional aspect of unsteady potential flow simulations is the treatment of the wake, whose evolution must be continuously tracked in time.
The main difference from the steady-state formulation lies in the fact that the wake is geometrically reconstructed by aligning it with the local flow direction, without retaining any trace of the flow history.
In contrast, in the unsteady formulation, the wake is treated as a Lagrangian solid and transported according to the local velocity field. Although the equation governing the potential remains elliptic, its evolution is explicitly time-dependent and governed by the time step size, giving rise to a dynamic wake that transports vorticity downstream and introduces a memory effect into the system.
Denoting by $\indexedFluid{\coord_{w}}$ the position of a generic wake node, its motion is governed by the kinematic condition
\begin{align}
\frac{d \indexedFluid{\coord_{w}}}{d t} = \indexedFluid{\myvec{\velocity}}(\indexedFluid{\coord_{w}},t),
\end{align}
which is discretized in time using an explicit first-order scheme,
\begin{align}
\coord_{w}^{n+1, \indFluid} = \coord_{w}^{n, \indFluid} + \Delta t \, \indexedFluid{\myvec{\velocity}}(\coord_{w}^{n, \indFluid},t^n).
\end{align}
As a result, the wake evolution is fully coupled with the instantaneous fluid solution and the structural deformation of the lifting surface.

\subsection{Linear elastic solid dynamics}
\label{sec:GovEqSolid}

Under normal operating conditions,
the wing geometry is expected to undergo small deformations.
Hence, its behavior can be described by the theory of linear elasticity and we adopt the small-displacement assumption.
In the context of time-dependent behavior,
the solid displacement field~$\indexedSolid{\myvec{\disp}}\left(\coord,\ttime\right)$ is governed by the equations
of linear elastodynamics.

To this end, we consider a time slab~$(0,\timeEnd]$ and a deformable body~$\indexedSolid{\domain} \subset \spaceOfDim{\realNumbers}{3}$,
whose boundary~$\boundaryOf{\indexedSolid{\domain}} = \indexedSolid{\dirichlet{\boundary}} \cup \indexedSolid{\neumann{\boundary}} \cup \indexedFsi{\boundary}$
is decomposed into a Dirichlet boundary~$\indexedSolid{\dirichlet{\boundary}}$,
a Neumann boundary~$\indexedSolid{\neumann{\boundary}}$
and a {\fluidsolid} interface~$\indexedFsi{\boundary}$.
All subsets of the boundary do not intersect with each other,
{\ie} $\indexedSolid{\dirichlet{\boundary}} \cap \indexedSolid{\neumann{\boundary}}
= \indexedSolid{\dirichlet{\boundary}} \cap \indexedFsi{\boundary}
= \indexedSolid{\neumann{\boundary}} \cap \indexedFsi{\boundary} = \emptyset$.

The solid's primary field of unknowns is the displacement field~$\indexedSolid{\myvec{\disp}}\left(\coord,\ttime\right) \in \spaceOfDim{\realNumbers}{3}$.
The symbols~$\indexedSolid{\dot{\myvec{\disp}}}$ and~$\indexedSolid{\ddot{\myvec{\disp}}}$
to denote the first and second derivative of the displacement field~$\indexedSolid{\myvec{\disp}}$ with respect to time,
{\ie} velocity and acceleration.
Therefore, the local balance of linear momentum reads:
\begin{align*}
\indexedSolid{\density} \indexedSolid{\ddot{\myvec{\disp}}} = \nabla \cdot \indexedSolid{\tensor{\stress}} + \indexedSolid{\myvec{\bodyforce}}
\quad \text{ in } \indexedSolid{\domain} \times (0, \timeEnd],
\end{align*}
with the mass density~$\indexedSolid{\density}$,
the Cauchy stress tensor~$\indexedSolid{\tensor{\stress}}$
and the body force vector~$\indexedSolid{\myvec{\bodyforce}}$.
The stress tensor~$\indexedSolid{\tensor{\stress}}$ is related to the linear strain tensor~$\indexedSolid{\tensor{\strain}} = \frac{1}{2}\left(\nabla\indexedSolid{\myvec{\disp}} + \trans{(\nabla\indexedSolid{\myvec{\disp}})}\right)$ through Hooke's law~$\indexedSolid{\tensor{\stress}} = \tensorFour{\constitutiveTensor} : \indexedSolid{\tensor{\strain}}$
with~$\tensorFour{\constitutiveTensor}$ denoting the fourth-order elasticity tensor.
At the Dirichlet and Neumann boundaries, displacements~$\dirichlet{\indexedSolid{\myvec{\disp}}}$ and tractions~$\neumann{\indexedSolid{\myvec{\traction}}}$ are prescribed as follows:
\begin{align*}
\indexedSolid{\myvec{\disp}} & = \dirichlet{\indexedSolid{\myvec{\disp}}} \quad \text{ on } \indexedSolid{\dirichlet{\boundary}},\\
\indexedSolid{\tensor{\stress}}\indexedSolid{\myvec{\normal}} & = \neumann{\indexedSolid{\myvec{\traction}}} \quad \text{ on } \indexedSolid{\neumann{\boundary}}.
\end{align*}
The initial conditions for the time-dependent problem are:
\begin{align*}
\indexedSolid{\myvec{\disp}}(\coord,0) & = \indexedSolid{\myvec{\disp}}_0(\coord), \\
\indexedSolid{\dot{\myvec{\disp}}}(\coord,0) & = \indexedSolid{\dot{\myvec{\disp}}}_0(\coord).
\end{align*}
In the framework of a finite element discretization, the governing equations are transformed into the following weak form:
Find~$\indexedSolid{\myvec{\disp}} \in \dirichlet{\indexedSolid{\functionSpace}}$ for all~$\indexedSolid{\myvec{\test}} \in \indexedSolid{\functionSpace}_{0}$ such that
\begin{align*}
\int_{\indexedSolid{\domain}}\left[
\indexedSolid{\density} \indexedSolid{\ddot{\myvec{\disp}}} \cdot \indexedSolid{\myvec{\test}}
+ \indexedSolid{\tensor{\stress}} (\indexedSolid{\myvec{\disp}}) : \indexedSolid{\tensor{\strain}} (\indexedSolid{\myvec{\test}})
- \indexedSolid{\myvec{\bodyforce}} \cdot \indexedSolid{\myvec{\test}} \right]\dx \indexedSolid{\domain}
- \int_{\indexedSolid{\neumann{\boundary}}} \indexedSolid{\myvec{\traction}} \cdot \indexedSolid{\myvec{\test}} \dx \indexedSolid{\boundary}
= 0,
\end{align*}
with the space of trial functions~$\dirichlet{\indexedSolid{\functionSpace}} := \{\indexedSolid{\myvec{\disp}} \in [\sobolevSpace^1(\indexedSolid{\domain})]^3~|~ \indexedSolid{\myvec{\disp}} = \dirichlet{\indexedSolid{\myvec{\disp}}} \text{ on } \indexedSolid{\dirichlet{\boundary}}\}$
and the space of test functions~$\indexedSolid{\functionSpace}_{0} := \{\indexedSolid{\myvec{\test}} \in [\sobolevSpace^{1}(\indexedSolid{\domain})]^3~|~ \indexedSolid{\myvec{\test}} = \myvec{0} \text{ on } \indexedSolid{\dirichlet{\boundary}}\}$.

Let $\indexedSolid{\mesh}_h$ be the mesh defined on $\indexedSolid{\domain}$ with nodes $\indexedSolid{\nodes} := \{\indexedSolid{\coord}_1, \dots, \indexedSolid{\coord}_{\indexedSolid{\numNodes}}\}$.
Relying on the isoparametric concept and employing a nodal finite element discretization of the unknown displacement field
with finite-dimensional approximations $\indexedSolid{\functionSpace}_{D, h} \approx \dirichlet{\indexedSolid{\functionSpace}}$ and $\indexedSolid{\functionSpace}_{0, h} \approx \indexedSolid{\functionSpace}_{0}$ gives rise to the semi-discrete system of algebraic equations
\begin{align*}
\indexedSolid{\mat{\massmat}}\indexedSolid{\disc{\ddot{\myvec{\disp}}}}(\ttime) + \indexedSolid{\mat{\stiffmat}}\indexedSolid{\disc{\myvec{\disp}}}(\ttime) = \indexedSolid{\myvec{f}}(\ttime).
\end{align*}
Time integration is done according to the {\ost} method.
Finally, each time step requires solving the linear system
\begin{align}
\label{eq:DiscreteSolidSystem}
\indexedSolid{\mat{\stiffmat}}_{\mathrm{eff}}\indexedSolid{\disc{\myvec{\disp}}} = \indexedSolid{\myvec{f}}_{\mathrm{eff}},
\end{align}
where the subscript~$(\cdot)_{\mathrm{eff}}$ indicates effective dynamic quantities.
In the case of static problems, all time-dependent terms are dropped from Eq.~\eqref{eq:DiscreteSolidSystem}.

\subsection{Interface coupling conditions}
\label{sec:FsiCouplingConditions}

Both domains~$\indexedFluid{\domain}$ and~$\indexedSolid{\domain}$ interact with each other at the {\fluidsolid} interface~$\indexedFsi{\interface}$.
There, both kinematic and dynamic coupling conditions need to be satisfied, {\ie} continuity of velocities and normal tractions:
\begin{alignat}{2}
\label{eq:KinematicContinuity}
\indexedFluid{\myvec{\velocity}} \cdot \indexedFluid{\myvec{\normal}} &= - \indexedSolid{\dot{\myvec{\disp}}} \cdot \indexedSolid{\myvec{\normal}} \quad &\text{on} \; \indexedFsi{\interface}, \\
\label{eq:DynamicContinuity}
\indexedSolid{\tensor{\stress}}\indexedSolid{\myvec{\normal}} &= -\indexedFluid{\tensor{\stress}}\indexedFluid{\myvec{\normal}}  \quad &\text{on} \; \indexedFsi{\interface}.
\end{alignat}
Therein, $\indexedFluid{\myvec{\normal}}$ and $\indexedSolid{\myvec{\normal}}$ denote the normal vectors pointing outward from
the fluid and solid domain, respectively, such that $\indexedFluid{\myvec{\normal}} = - \indexedSolid{\myvec{\normal}}$.

To prepare the overall approach for a partitioned coupling scheme (see~\secref{sec:Coupling}),
we first discuss the relation of the solid and the fluid velocity fields.
We treat the velocity of the solid as a condition for the fluid by
setting a Neumann condition on the potential field
\begin{equation}
\potential_n = \nabla \potential \cdot \indexedFluid{\myvec{\normal}} = \dot{\indexedSolid{\myvec{\disp}}} \cdot \indexedFluid{\myvec{\normal}} \quad \text{on} \; \indexedFsi{\boundary}.
\label{eq:velocity_potential_conversion}
\end{equation}
The fluid domain is updated by transferring the solid displacement directly to the boundary mesh used in the BEM formulation. In volumetric solvers, harmonic extension or smoothing is usually required to propagate boundary displacements into the interior fluid mesh. Here, however, the fluid mesh is defined only on the boundary, so no such extension is necessary. Moreover, because the Laplace equation contains no time derivative, the potential-flow problem does not require an ALE formulation. As discussed in \secref{subsec:unsteady}, however, post-processing steps such as pressure evaluation and wake-mesh motion must still be formulated in an ALE framework.

As far as the dynamic coupling is concerned, this is enforced through continuity of interface tractions.
As the fluid is being treated as inviscid, {\ie} neglecting viscosity, the fluid stress tensor is hydrostatic and given by $\indexedFluid{\tensor{\stress}} = -\indexedFluid{\pressure}\tensor{\identity}$.
Therefore, the fluid only applies a pressure load onto the solid.
Note that the positive normal vector~$\indexedFluid{\myvec{\normal}}$ points outward of the fluid domain,
such that positive fluid pressure on the interface boundary corresponds to a local pressure force directed from the fluid domain to the solid domain, {\ie} a compressive force acting onto the solid.
Indeed, in the BEM discretization presented here,
we transfer the scalar pressure field rather than the fluid traction vector.
This choice is motivated primarily by the fact that in the context of potential flow,
since there is no skin friction, the only stress component is pressure, and it is convenient to pass it as a scalar quantity.
Furthermore, the normal vector is not uniquely defined at geometric singularities, such as corners or sharp edges.
To represent such configurations consistently, so-called \emph{double nodes} are introduced into the BEM mesh, each associated with a different local normal direction.
Direct transfer of the fluid traction would therefore require a consistent treatment of these multiple normal directions on the solid side. Instead, the pressure field, which is independent of the local orientation of the boundary, is transferred to the solid interface, and the traction acting on the solid is reconstructed using the normal vector of the solid boundary.
Based on the equilibrium of the interface tractions, see Eq.~\eqref{eq:DynamicContinuity}, the traction at the coupling interface acting on the solid domain can be expressed as
\begin{equation}
\indexedSolid{\myvec{\traction}} = \indexedSolid{\tensor{\stress}} \indexedSolid{\myvec{\normal}} = -\indexedFluid{\tensor{\stress}} \indexedFluid{\myvec{\normal}} = +\indexedFluid{\pressure} \indexedFluid{\myvec{\normal}} = -\indexedFluid{\pressure} \indexedSolid{\myvec{\normal}} \quad \text{ on } \indexedFsi{\boundary}.
\label{eq:pressure_traction_conversion}
\end{equation}

As different spatial discretization techniques are employed for the solid and fluid sub-problems, a transfer operator
is required to allow for flexible mesh generation and non-conforming meshes at the interface. Recalling that $\indexedFluid{\nodes}$
and $\indexedSolid{\nodes}$ define the node sets associated with the meshes $\indexedFluid{\disc{\mesh}}$ and~$\indexedSolid{\disc{\mesh}}$,
respectively, and restricting these to the discrete {\fluidsolid} interface $\indexedFsi{\disc{\interface}}$, yields point clouds for each interaction pair:
\begin{equation*}
\atFsiInterface{\indexedSolid{\nodes}}
:= \indexedSolid{\nodes} \cap \indexedFsi{\disc{\interface}},
\quad \text{and} \quad
\atFsiInterface{\indexedFluid{\nodes}}
:= \indexedFluid{\nodes} \cap \indexedFsi{\disc{\interface}}.
\end{equation*}
In general, $\atFsiInterface{\indexedSolid{\nodes}} \neq \atFsiInterface{\indexedFluid{\nodes}}$, due to non-conformal discretization at the {\fluidsolid} interface~$\indexedFsi{\disc{\interface}}$.  Therefore,
we introduce discrete linear transfer operators $\disc{\interpOpSolidFluid}$ and $\disc{\interpOpFluidSolid}$ to map data between
$\atFsiInterface{\indexedSolid{\nodes}}$ and  $\atFsiInterface{\indexedFluid{\nodes}}$. The specific equations for those operators are provided in \secref{sec:DataMapping}.

Within such a formalism, we rewrite the kinematic continuity condition from Eq.~\eqref{eq:velocity_potential_conversion}
and the dynamic continuity condition given by Eq.~\eqref{eq:pressure_traction_conversion} in discrete form as
\begin{equation}
\potential_{n,h} = \nabla \disc{\potential} \cdot \indexedFluid{\myvec{\normal}}
= \Bigl(\disc{\interpOpSolidFluid} \dot{\indexedSolid{\disc{\myvec{\disp}}}}\Bigr) \cdot \indexedFluid{\myvec{\normal}}
\quad \text{ on } \indexedFsi{\disc{\boundary}},
\end{equation}
and
\begin{equation}
\indexedSolid{\myvec{h}}_h = \indexedSolid{\tensor{\stress}_h} \indexedSolid{\myvec{\normal}}
= \Bigl(\disc{\interpOpFluidSolid}\indexedFluid{\tensor{\stress}_h}\Bigr) \indexedSolid{\myvec{\normal}}
= -\Bigl(\disc{\interpOpFluidSolid}\indexedFluid{\pressure}_h\Bigr) \indexedSolid{\myvec{\normal}}
\quad \text{ on } \indexedFsi{\boundary}_h.
\label{eq:abstract_interpolation_problem}
\end{equation}
Hence, the coupling conditions are fully described by using solid displacements, solid velocities, and fluid pressures.

Unlike formulations based on the Navier--Stokes equations, in which the velocity is the main unknown and the kinematic condition is naturally imposed as a Dirichlet boundary condition, the present potential flow formulation adopts the velocity potential as the main unknown. Consequently, the kinematic condition prescribes the normal derivative of the potential given by the normal velocity of the fluid, thereby establishing a Neumann boundary condition on the fluid side. Therefore, from a mathematical point of view, the coupled problem is of Neumann--Neumann type, which differs from the more common Dirichlet--Neumann coupling found in classical FSI formulations  \citet{BADIA20092768, DEPARIS20065797, 3dc06d69a81d43bf9a74ef7a6a6a9a5c}.

\section{Coupling algorithm}
\label{sec:Coupling}

We consider a \textit{partitioned} coupling approach \citet{Badia2008, Degroote2009, Degroote2008} to solve
the FSI problem. In this framework, the fluid and solid sub-problems are solved independently by single-field solvers, while the coupling algorithm coordinates data exchange and enforces the multi-physics interaction between the two domains. This is especially interesting if distinct numerical solvers for both the fluid and solid problems already exist and can be reused with minimally invasive changes to the existing software implementations.
While this ``black-box'' approach is appealing from an implementation point of view, its major drawback can be the potential partial loss of robustness for strongly coupled problems due to the so-called added-mass effect \citet{Causin2005}.

In the following, we describe the essential components of the coupling algorithm to connect the solid and fluid sub-problems to form the
solution process for the FSI problem. In a first step, we consider the coupling scheme itself, as well as the related acceleration
of the iterative process. Afterwards, we discuss the mapping of values in the case of non-matching meshes at the coupling interface. The software implementation and the aspects and details of parallel computing are outlined at the end of this section.

\subsection{Coupling scheme and acceleration}
\label{sec:CouplingScheme}

Partitioned coupling algorithms can be characterized by two main features: the execution order and the type of interaction. The first concerns whether the sub-solvers are run in parallel or sequentially; the second concerns whether the coupling is unidirectional or bidirectional. In this work, we use a sequential bidirectional coupling to solve the FSI problem appropriately.

We consider the solution process of our coupled problem to be a {\fixedpoint} iteration
\begin{equation}
\indexedCoup{\myvec{\traction}}{\coupIter+1}_h = \fixedpointFunction(\indexedCoup{\myvec{\traction}}{\coupIter}_h),
\label{eq:fixpoint_iteration}
\end{equation}
with some function $\fixedpointFunction$.
Now, we introduce the serial coupling of two participants:
First, the solid field takes a pressure-based traction at the coupling interface and calculates its displacement field,
$\solidSolver: \indexedFluid{\myvec{\traction}}_h \rightarrow \indexedSolid{\myvec{\disp}}_h$.
Then, the fluid solver $\fluidSolver: \indexedSolid{\myvec{\disp}}_h \rightarrow \indexedFluid{\myvec{\traction}}_h$ uses
the computed solid displacement at the interface to update the fluid domain and then computes new velocity and pressure fields therein.
We can therefore rewrite the {\fixedpoint} iteration from Eq.~\eqref{eq:fixpoint_iteration} as
\begin{equation}
\indexedCoup{\myvec{\traction}}{\coupIter+1}_h = \fluidSolver\Bigl(\solidSolver(\indexedCoup{\myvec{\traction}}{\coupIter}_h)\Bigr) = (\fluidSolver \circ \solidSolver)(\indexedCoup{\myvec{\traction}}{\coupIter}_h).
\label{eq:coupled_iteration}
\end{equation}
In the scope of this work, we consider only this type of ordering, {\ie} the action of $\solidSolver$ is
calculated first and afterwards the one of $\fluidSolver$, thus $\fixedpointFunction:=(\fluidSolver \circ \solidSolver)$.
Since the solid problem has to be solved first at the beginning of the algorithm, we use forces obtained by a pressure field calculated from a fluid dynamics analysis performed prior to the start of the coupling process, as the initial guess.

With the notation of a residual operator $\couplingResidual(\indexedCoup{\myvec{\traction}}{\coupIter}_h):=\indexedCoup{\myvec{\traction}}{\coupIter+1}_h - \indexedCoup{\myvec{\traction}}{\coupIter}_h = \fixedpointFunction(\indexedCoup{\myvec{\traction}}{\coupIter}_h)-\indexedCoup{\myvec{\traction}}{\coupIter}_h$, we define the convergence (stopping) criterion \citet{Mehl2016} of the {\fixedpoint} iteration for one time window and the intermediate solution at the current iteration~$\coupIter+1$ as
\begin{equation*}
\convergenceCheck(\indexedCoup{\myvec{\traction}}{\coupIter}_h, \indexedCoup{\myvec{\disp}}{\coupIter}_h, \dots) :=
\quad \frac{||\couplingResidual(\indexedCoup{\myvec{\traction}}{\coupIter}_h)||}{||\indexedCoup{\myvec{\traction}}{\coupIter+1}_h||} < \coupTol_{\text{rel}}
\quad \text{and} \quad \frac{||\couplingResidual(\indexedCoup{\myvec{\disp}}{\coupIter}_h)||}{||\indexedCoup{\myvec{\disp}}{\coupIter+1}_h||} < \coupTol_{\text{rel}}
\quad \text{or} \quad \coupIter \geq \coupIter^{\text{max}}.
\end{equation*}
Thus, the iteration is stopped if either the residual of the coupling iteration is below a threshold~$\coupTol$ or the maximum number of iterations~$\coupIter^{\text{max}}$ is exceeded.

Due to the artificial added-mass effect,
the {\fixedpoint} iteration given by Eq.~\eqref{eq:coupled_iteration} usually converges slowly or not at all
for strongly coupled scenarios without any additional modifications~\citet{Causin2005}.
As a remedy, we formally introduce the acceleration operator~${\accelerationOperator:=\accelerationOperator(\indexedCoup{\myvec{\traction}}{\coupIter}_h, \fixedpointFunction(\indexedCoup{\myvec{\traction}}{\coupIter}_h), \dots)}$.
Now, we can rewrite Eq.~\eqref{eq:coupled_iteration} into its residual form
\begin{equation}
\indexedCoup{\myvec{\traction}}{\coupIter+1}_h = \indexedCoup{\myvec{\traction}}{\coupIter}_h + \accelerationOperator\Bigl(\couplingResidual(\indexedCoup{\myvec{\traction}}{\coupIter}_h)\Bigr).
\label{eq:accelerated_coupling_equation}
\end{equation}
One can easily see that for $\accelerationOperator = I$ we recover the original {\fixedpoint} problem. Introducing an iteration-dependent scaling parameter $\omega_{\coupIter}$ yields $\accelerationOperator = \omega_{\coupIter} I$.
This is usually considered to be an under-relaxation of the iteration.
A popular algorithm to select $\omega_{\coupIter}$ based on the current state of the iteration is known as Aitken relaxation \citet{Irons1969}.
In our case, the acceleration is given by a modified Newton scheme with $\accelerationOperator=-\hat{\mathcal{J}}^{-1}$ being represented by an approximation to the inverse of the Jacobian, which yields
\begin{equation}
\indexedCoup{\myvec{\traction}}{\coupIter+1}_h = \indexedCoup{\myvec{\traction}}{\coupIter}_h - \hat{\mathcal{J}}^{-1}\couplingResidual(\indexedCoup{\myvec{\traction}}{\coupIter}_h).
\label{eq:quasi_newton_coupling_equation}
\end{equation}
We do not discuss the given acceleration presented in Eq.~\eqref{eq:quasi_newton_coupling_equation} further, but refer to \citet{Degroote2009} as it represents the classical interface quasi-Newton inverse least squares method (IQN-ILS). Further acceleration to convergence can be achieved by using information from previous time windows \citet{Scheufele2017} as a warm start of the algorithm, which can be stabilized by using a filtering technique to avoid nearly linearly dependent vectors as this would lead to a breakdown of the method.

\begin{figure}
\centering
\begin{tikzpicture}
\tikzset{
  connection/.style={
    thick
  }
}
\tikzset{
  connector/.style={
    thick,
    -latex
  }
}
\tikzset{
  timestepseparator/.style={
    thick,
    dashed
  }
}
\node[draw] (solid_solver_1) at (0,0) {$\solidSolver$};
\node[draw] (fluid_solver_1) at (2,0) {$\fluidSolver$};
\node[draw, circle] (convergence_check_1) at (4,0) {$\convergenceCheck$};
\draw[connector] (solid_solver_1) -- (fluid_solver_1) node [above, pos=0.5] {$\dot{\indexedSolid{\myvec{\disp}}_h}$};
\draw[connector] (fluid_solver_1) -- (convergence_check_1) node [above, pos=0.5] {$\indexedFluid{\pressure}$};
\node[draw] (acceleration_1) at ([yshift=-1cm]fluid_solver_1.south) {$\accelerationOperator$};
\draw[connection] (convergence_check_1.south) |- (acceleration_1);
\draw[connector] (acceleration_1) -| (solid_solver_1.south);
\node[draw] (solid_solver_2) at (6,0) {$\solidSolver$};
\node[draw] (fluid_solver_2) at (8,0) {$\fluidSolver$};
\node[draw, circle] (convergence_check_2) at (10,0) {$\convergenceCheck$};
\draw[connector] (solid_solver_2) -- (fluid_solver_2) node [above, pos=0.5] {$\dot{\indexedSolid{\myvec{\disp}}_h}$};
\draw[connector] (fluid_solver_2) -- (convergence_check_2) node [above, pos=0.5] {$\indexedFluid{\pressure}$};
\node[draw] (acceleration_2) at ([yshift=-1cm]fluid_solver_2.south) {$\accelerationOperator$};
\draw[connection] (convergence_check_2.south) |- (acceleration_2);
\draw[connector] (acceleration_2) -| (solid_solver_2.south);
\draw[connector] (-1.5, 0.0) -- (-1.0, 0.0);
\draw[timestepseparator] (-1.0, -2.0) node[below] {$\ttime^{n-1}$} -- (-1.0, 1.0); 
\filldraw (-1.0, 0.0) circle (2pt);
\draw[connector] (-1.0, 0.0) -- (solid_solver_1.west);
\draw[connector] (convergence_check_1.east) -- (5.0, 0.0);
\draw[timestepseparator] (5.0, -2.0) node[below] {$\ttime$} -- (5.0, 1.0); 
\filldraw (5.0, 0.0) circle (2pt);
\draw[connector] (5.0, 0.0) -- (solid_solver_2.west);
\draw[connector] (convergence_check_2.east) -- (11.0, 0.0);
\draw[timestepseparator] (11.0, -2.0) node[below] {$\ttime^{n+1}$} -- (11.0, 1.0); 
\filldraw (11.0, 0.0) circle (2pt);
\draw[connector] (11.0, 0.0) -- (11.5, 0.0);
\end{tikzpicture}
\caption{Accelerated serial implicit coupling scheme for two time steps: The solid solver~$\solidSolver$, fluid solver~$\fluidSolver$, convergence check~$\convergenceCheck$, and acceleration operator~$\accelerationOperator$ are shown within the iterative FSI procedure.}
\label{fig:coupling_scheme}
\end{figure}
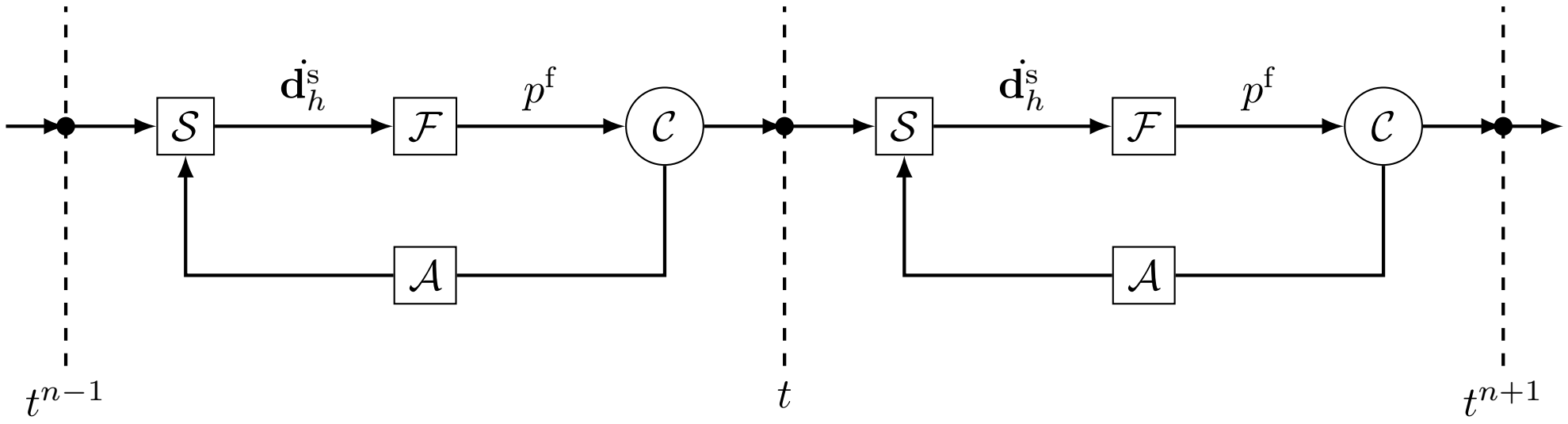

An illustration of the final coupling algorithm is given in \figref{fig:coupling_scheme}, showing the essential steps given by the sequential application of the solid solver and the fluid solver, the convergence check and, if not yet converged, the acceleration step.

\subsection{Data mapping}
\label{sec:DataMapping}

To exchange data between the solid and the fluid at the FSI interface, we have postulated the existence of discrete linear transfer operators~$\disc{\interpOpSolidFluid}$  and~$\disc{\interpOpFluidSolid}$ in~\secref{sec:FsiCouplingConditions}.
After discretization, their construction can now be detailed.
Their main task is to obtain the fluid and solid solution values on any point of the interface boundary. Crucially,  transfer operators must be able to take into account non-conforming discretizations, which implies non-matching meshes~$\indexedSolid{\disc{\mesh}}$ and~$\indexedFluid{\disc{\mesh}}$ as well as non-coinciding point clouds~$\atFsiInterface{\indexedSolid{\nodes}}$ and~$\atFsiInterface{\indexedFluid{\nodes}}$ of the solid and fluid domains at the {\fluidsolid} interface.

In this work, we adopt the nearest-neighbor mapping. For each exchange direction, the nearest neighbor point within the source coupling mesh is
identified for each target mesh point, and the solution value corresponding to such a point is directly transferred.
Let $\indexedFluid{x}_i\in\mathbb{R}^3$ and $\indexedSolid{x}_i\in\mathbb{R}^3$ denote the position vectors of node $i$ on the fluid and structural interface meshes, respectively.
The resulting transfer operators are defined as follows
\begin{equation*}
(\disc{\interpOpSolidFluid})_{ij} =
\begin{cases}
1 \quad \text{if} \quad j = \underset{k}{\text{arg} \min} ||\indexedFluid{x}_i-\indexedSolid{x}_k||_2, \\
0 \quad \text{otherwise},
\end{cases}
\end{equation*}
and
\begin{equation*}
(\disc{\interpOpFluidSolid})_{ij} =
\begin{cases}
1 \quad \text{if} \quad j = \underset{k}{\text{arg} \min} ||\indexedSolid{x}_i-\indexedFluid{x}_k||_2, \\
0 \quad \text{otherwise}.
\end{cases}
\end{equation*}
The nearest-neighbor interpolation operators employed here preserve constant fields but do not, in general, preserve quadrature-weighted interface integrals
or discrete interface work~\citet{Chourdakis2022}. In the present simulations, the relative imbalance between the resultant fluid and structural interface forces
reaches \(1\text{--}2\,\%\). Such an imbalance may affect the robustness of the coupled iteration. Although improved conservation could
potentially permit larger time steps, the influence of the transfer error on the admissible time-step size has not been isolated in the present study.

More sophisticated data-transfer strategies for non-matching interfaces include mortar methods~\citet{Kloeppel2011a,Mayr2015}, the INTERNODES
approach~\citet{Deparis2016a}, and radial basis function methods~\citet{Deparis2014,Lindner2017,Schneider2025}. However, the adoption of a conservative
transfer strategy in the present framework is limited by the current treatment of the fluid--structure interface. Because the
discrete fluid and structural surface normals differ, particularly at sharp edges, the quantity transferred from the fluid mesh to the structural
mesh is the scalar pressure field rather than the traction vector. A consistent mapping is therefore the natural choice, while a scaled-consistent
pressure mapping could additionally preserve the scalar surface integral of the pressure. Nevertheless, conservation of this scalar integral does
not guarantee conservation of the vector resultant force, moment, or discrete interface work when the corresponding surface normals differ. Achieving
these properties requires a consistent treatment and transfer of the discrete tractions, or equivalent nodal forces, including the multiple normal
directions occurring at sharp edges. This extension is left for future work.

\subsection{Software implementation}

In the case of a partitioned coupling scheme, all single-field solvers are often already available as standalone solvers with the goal of reusing them for the solution process of the coupled problem. In our case, the BEM fluid solver ({\cf} \secref{sec:BEM})and the FEM solid solver ({\cf} \secref{sec:GovEqSolid}) are standalone implementations both built upon the C++ software library {\dealII} \citet{Arndt2021, Arndt2025}.
The two field solvers need to be connected to enable the transfer of data, provide coupling schemes ({\cf} \secref{sec:CouplingScheme}) and also handle the mapping of data between non-matching meshes (as discussed in \secref{sec:DataMapping}). For these tasks, we rely on the coupling library {\precice} \citet{Bungartz2016, Chourdakis2022}.

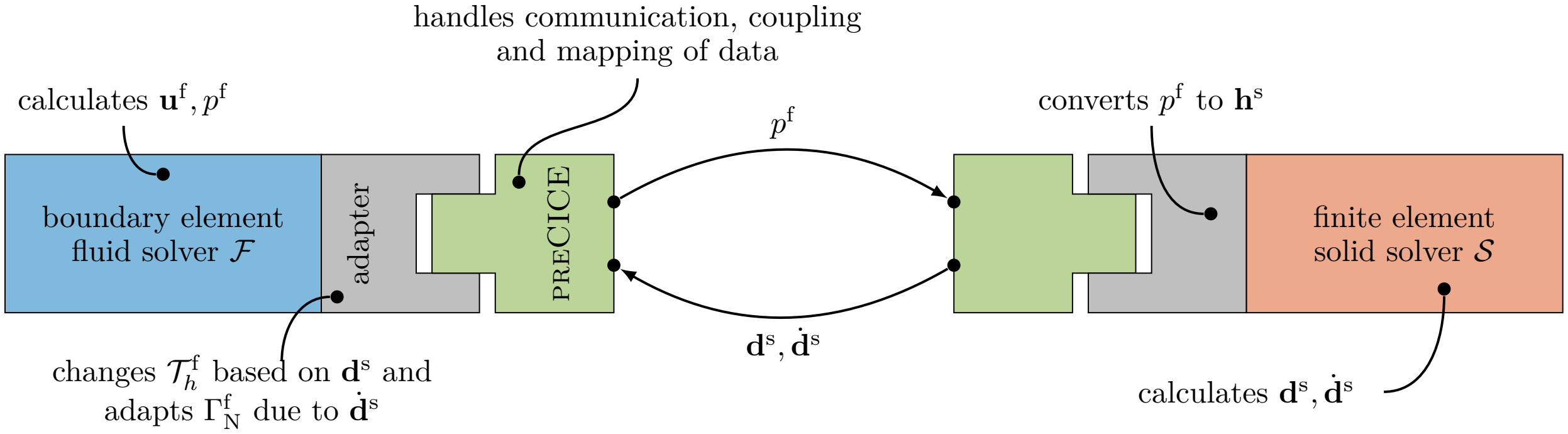
\begin{figure}
\centering
\resizebox{\linewidth}{!}{\begin{tikzpicture}[scale=0.9]
\definecolor{matlabblue}{RGB}{0, 114, 189}
\definecolor{matlabgreen}{RGB}{119, 172, 48}
\definecolor{matlaborange}{RGB}{217, 83, 25}
\tikzset{
  transfer/.style={
    thick,
    -latex
  }
}
\draw[fill=matlabblue!50] (0.0, 0.0) rectangle (4.0, 2.0);
\node[align=center] at (2.0, 1.0) {boundary element \\ fluid solver $\fluidSolver$};

\node[align=center] at (1.5, 2.7) {calculates $\indexedFluid{\myvec{u}}, \indexedFluid{p}$};
\node[circle, fill=black, inner sep=1.5pt] (A1) at (2.0, 1.75) {};
\node (B1) at (1.5, 2.5) {};
\draw[thick] (A1) to[out=180, in=270] (B1);

\def\yTop{1.5}
\def\yBot{0.5}
\def\gap{0.2}

\def\xRight{6.0}
\def\xNotch{5.2}

\draw[fill=gray!50] (4.0, 0.0) -- (\xRight, 0.0) -- (\xRight,\yBot) -- (\xNotch,\yBot) -- (\xNotch,\yTop) -- (\xRight,\yTop) -- (\xRight, 2.0) -- (4.0, 2.0) -- cycle;
\node[rotate=90] at (4.5, 1.0) {adapter};

\node[align=center] at (3.0, -1.0) {changes $\indexedFluid{\mathcal{T}_h}$ based on $\indexedSolid{\myvec{d}}$ and \\
adapts $\indexedFluid{\neumann{\boundary}}$ due to $\indexedSolid{\dot{\myvec{d}}}$};
\node[circle, fill=black, inner sep=1.5pt] (A2) at (4.2, 0.2) {};
\node (B2) at (3.5, -0.75) {};
\draw[thick] (A2) to[out=180, in=90] (B2);

\draw[fill=matlabgreen!50] (\xRight+\gap,0) -- (7.5+\gap, 0.0) -- (7.5+\gap, 2.0) -- (\xRight+\gap, 2.0) -- (\xRight+\gap,\yTop) -- (\xNotch+\gap,\yTop) -- (\xNotch+\gap,\yBot) -- (\xRight+\gap,\yBot) -- cycle;
\node[rotate=90] at (7.0, 1.0) {\precice};

\node[align=center] at (8.0, 3.5) {handles communication, coupling \\ and mapping of data};
\node[circle, fill=black, inner sep=1.5pt] (A3) at (6.5, 1.65) {};
\node (B3) at (8.0, 3.1) {};
\draw[thick] (A3) to[out=90, in=270] (B3);

\def\xLeft{12.0}
\def\xNotch{13.5}
\def\xRight{14.3}

\draw[fill=matlabgreen!50] (\xLeft,0) -- (\xNotch,0) -- (\xNotch,\yBot) -- (\xRight,\yBot) -- (\xRight,\yTop) -- (\xNotch,\yTop) -- (\xNotch,2.0) -- (\xLeft,2.0) -- cycle;

\node[circle, fill=black, inner sep=1.5pt]  (F1) at (7.5+\gap, 1.4) {};
\node[circle, fill=black, inner sep=1.5pt]  (F2) at (7.5+\gap, 0.6) {};

\node[circle, fill=black, inner sep=1.5pt]  (S1) at (\xLeft, 1.4) {};
\node[circle, fill=black, inner sep=1.5pt]  (S2) at (\xLeft, 0.6) {};

\draw[transfer] (F1) to[out=30, in=150] node[above] {$\indexedFluid{p}$} (S1);
\draw[transfer] (S2) to[out=210, in=330] node[below] {$\indexedSolid{\myvec{d}}, \indexedSolid{\dot{\myvec{d}}}$} (F2);

\draw[fill=gray!50]
(\xNotch+\gap, 0.0) -- (\xNotch+2.0+\gap, 0.0) -- (\xNotch+2.0+\gap, 2.0) -- (\xNotch+\gap, 2.0) -- (\xNotch+\gap, \yTop) -- (\xRight+\gap, \yTop) -- (\xRight+\gap, \yBot) -- (\xNotch+\gap, \yBot) -- cycle;

\draw[fill=matlaborange!50] (\xNotch+2.0+\gap, 0.0) rectangle (\xNotch+6.0+\gap, 2.0);
\node[align=center] at (\xNotch+4.0+\gap, 1.0) {finite element \\ solid solver $\solidSolver$};

\node[align=center] at (\xNotch+2.0+\gap, -1.0) {calculates $\indexedSolid{\myvec{d}}, \indexedSolid{\dot{\myvec{d}}}$};
\node[circle, fill=black, inner sep=1.5pt] (A4) at (\xNotch+4.5+\gap, 0.3) {};
\node (B4) at (17.3, -1.0) {};
\draw[thick] (A4) to[out=270, in=0] (B4);

\node[align=center] at (14.5, 2.7) {converts $\indexedFluid{p}$ to $\indexedSolid{\myvec{h}}$};
\node[circle, fill=black, inner sep=1.5pt] (A5) at (15.25, 1.25) {};
\node (B5) at (14.5, 2.5) {};
\draw[thick] (A5) to[out=180, in=270] (B5);

\end{tikzpicture}}
\caption{Software architecture of the coupled solver: The fluid solver~$\fluidSolver$ (blue), solid solver~$\solidSolver$ (orange), adapters (grey), and the preCICE coupling library (green) are shown together with the data flow between them.}
\label{fig:software_implementation}
\end{figure}

To enable a minimally invasive implementation, we make use of the {\precice} software concept of an ``adapter'' \citet{Uekermann2017}.
This piece of code acts as an intermediate layer between the actual solver implementation and the external coupling library. The adapter therefore handles the conversion of data structures, but also implements functionality necessary for the coupling, which does not fit the single-field solvers.
In our case, the solid adapter takes the fluid pressure values and converts them to a solid interface load by multiplying them by the normals of the solid mesh as stated in Eq.~\eqref{eq:pressure_traction_conversion}.
Those values are used as Neumann boundary data for the solid solver.
In contrast, the fluid adapter takes the displacement of the solid domain and handles the update of the fluid mesh, but also uses the solid velocity to impose the Neumann boundary condition on the fluid domain. An abstract overview of the software implementation and the overall flow of data are visualized in~\figref{fig:software_implementation}.

Parallelization across multiple computing cores is employed primarily on the fluid side of the coupled simulation.
The fluid solver is executed in parallel using a distributed-memory paradigm in combination with the Message Passing Interface (MPI) standard and distributes the computational workload across multiple processes. The solid solver is executed on a single process.
For this scenario, the coupling library {\precice} carries out the coupling operations on a designated root process.
To this end, the fluid pressure values are first collected from all MPI processes into a global vector on the root process.
The coupling data are then exchanged with the solid solver via {\precice}, and the resulting interface quantities are
broadcast back to the fluid-solver processes.
This procedure involves collective communication operations, but avoids a fully distributed coupling implementation.

\section{Numerical experiments}
\label{sec:NumericalExamples}

We now present numerical experiments to evaluate the accuracy of the proposed FSI framework in comparison to a benchmark taken from \citet{Knight}. We consider two different scenarios: the steady case and the unsteady case. The steady-state configuration, which is less computationally demanding, is first analyzed in \secref{sec:SteadyCase}. It is used to evaluate the reliability of the numerical method by analyzing spatial convergence orders under mesh refinement. Furthermore, it allows the convergence properties of the coupled FSI solver to be evaluated before introducing time-dependent effects. The time-dependent formulation is then studied in \secref{sec:TimeDependentCase}. Commonalities in the numerical setup and mesh generation for both cases are outlined in \secref{MeshGeneration}.

\begin{figure}
\begin{center}
\includegraphics[width=\textwidth]{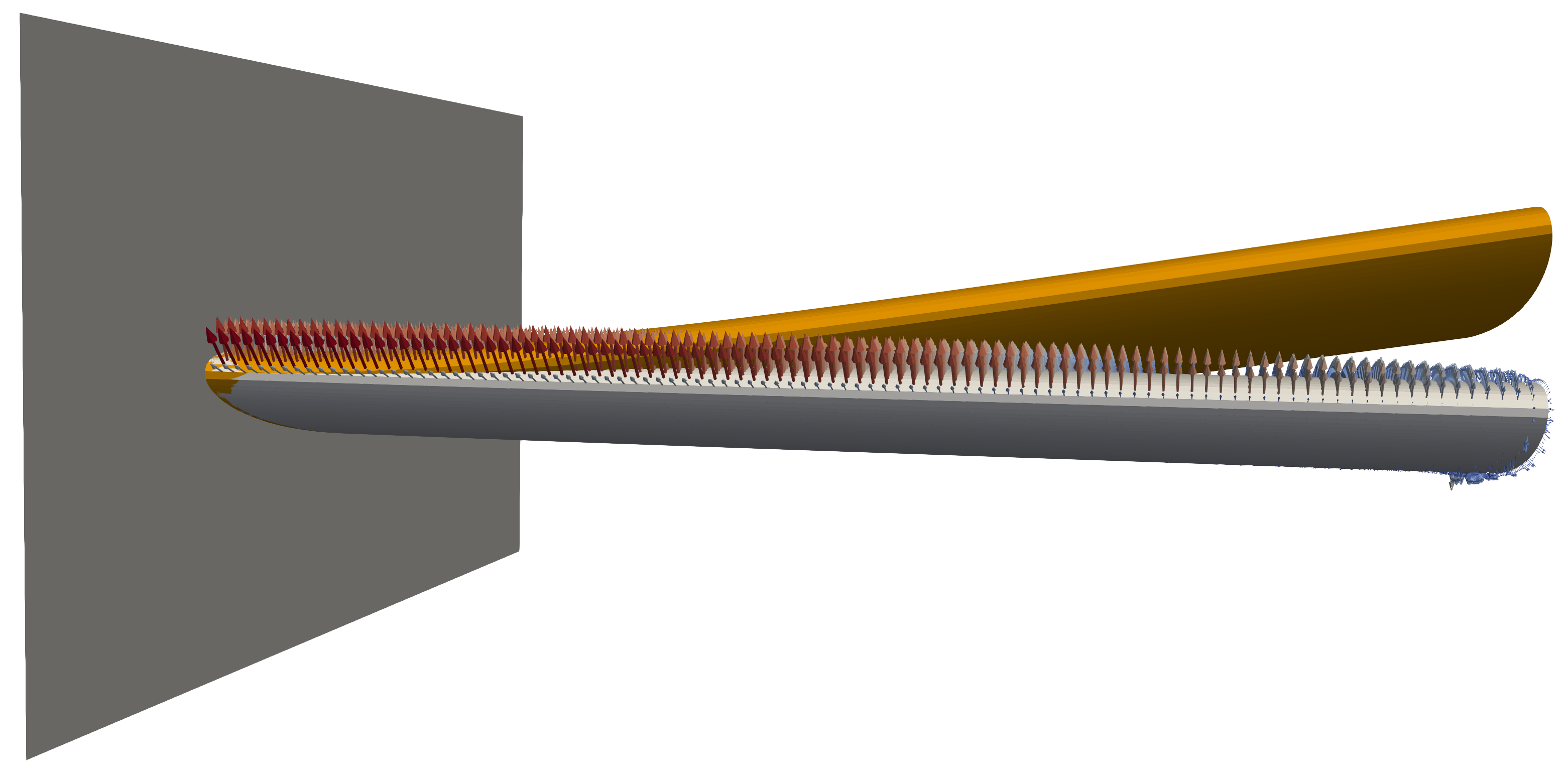}
\caption{Hydrofoil deformation under fluid-dynamic loading: The half-geometry is shown to highlight the clamped central region due to symmetry,
while the fluid-dynamic loading onto the solid is indicated by arrows. The deformation is amplified by a factor of 30 for better visibility.\label{fig:wing_load_scheme}}
\end{center}
\end{figure}

The benchmark under consideration consists of a three-dimensional hydrofoil, which is fully submerged in water.
It is characterized by a rectangular wing planform and is based on the NACA 0012 airfoil.
A visualization of the overall configuration is shown in \figref{fig:wing_load_scheme}.
Due to the complexity of the system, no analytical solution is available. Therefore, we rely on the results presented in~\citet{Knight}, which addresses the same physical problem with comparable modeling assumptions. The main difference lies in the fluid dynamics solver: the present work adopts a potential flow model \citet{CATTAROSSI2026257}, while the reference example employs the full Navier--Stokes equations.
According to~\citet{Knight}, the hydrofoil has a chord length of $c=\SI{1}{\meter}$ and a wingspan of $s=\SI{4}{\meter}$,
leading to an aspect ratio of 4. The solid is modeled as a linear Hookean material with a Young's
modulus~$E = \SI{200}{\giga\pascal}$, a Poisson ratio~$\nu = 0.285$ and a
density~$\indexedSolid{\density} = \SI{7832}{\kilo\gram\per\cubic\meter}$. An angle of attack, $\alpha = \SI{10}{\degree}$,
is imposed about the $y$-axis. According to the right-hand rule, in this $\widehat{xyz}$ Cartesian coordinate system,
a positive angle of rotation corresponds to an upward rotation of the hydrofoil ({\ie} towards the positive $z$-direction).
The incoming flow is aligned with the $x$-axis and has an inlet velocity of
$\SI{30}{knots}$ ($\approx \SI{15.4}{\meter\per\second}$). The inviscid fluid has a
density~$\indexedFluid{\density} = \SI{998.1}{\kilo\gram\per\cubic\meter}$.

The simulations have been carried out on a laptop equipped with a 12th Gen Intel Core i7-12650H processor and 16 GB of RAM. The fluid solver is executed in parallel using 10 processors, whereas the structural solver runs on a single one.

\subsection{Numerical setup and mesh generation}
\label{MeshGeneration}

The numerical modeling of the FSI phenomenon requires the adoption of appropriate discretization strategies that take into account the different physical characteristics of the two domains. 
For the solid problem, physically consistent results are obtained by refining the mesh primarily along the spanwise direction of the hydrofoil, where bending effects are dominant.
To properly capture the main hydrodynamic characteristics in the fluid domain, mesh refinement is concentrated in the leading-edge region, where the stagnation point is located, and over the initial portion of the upper surface, where the velocity gradients are highest.
The fluid and solid meshes were generated during the pre-processing stage using two different tools. The solid mesh was created using the open-source platform SALOME\footnote{\url{https://www.salome-platform.org}}.
From a two-dimensional mesh of the wingtip section, a three-dimensional mesh was obtained through an extrusion procedure. This approach allows for accurate control of mesh refinement by prescribing the number of extruded elements along the span direction.
The fluid mesh, on the other hand, was generated using an in-house Python code. The discretization of the hydrofoil surface is defined by specifying the number of points along both the span and chord directions, allowing the generation of meshes with different levels of refinement. Then, a further refinement step is performed internally within the fluid solver.

\subsection{Steady case}
\label{sec:SteadyCase}
\begin{figure}
\centering
\includegraphics[width=\textwidth]{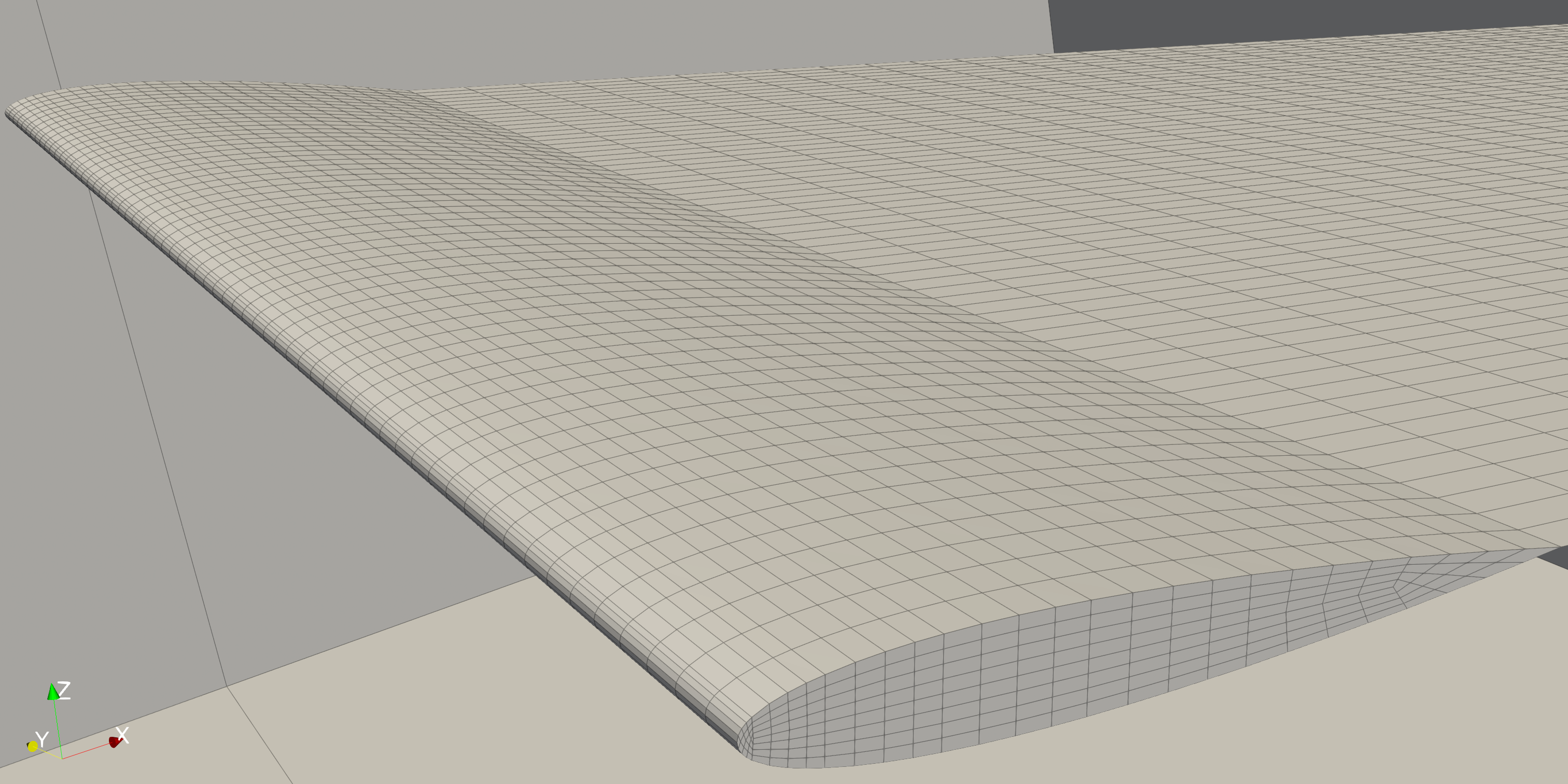}
\caption{Computational grid of the fluid solver: The wake surface detaches from the trailing edge, and the surrounding far-field box is included to represent the outer boundary. The structured mesh is refined near the leading edge and over the upper surface of the hydrofoil.}
\label{fig:FluidMeshFigure}
\end{figure}

\begin{figure}
\centering
\includegraphics[width=\textwidth]{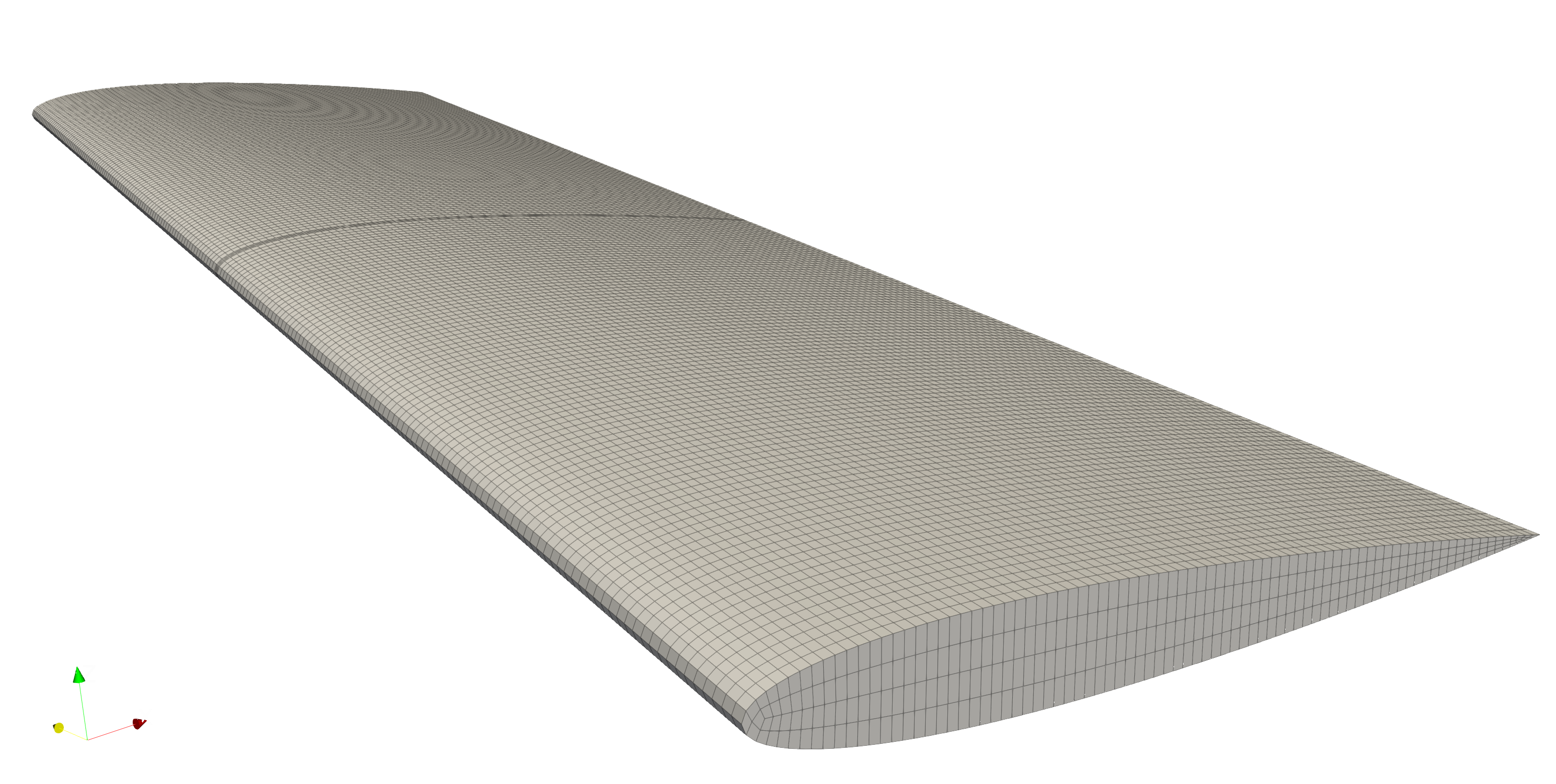}
\caption{Computational grid of the solid solver: The mesh is uniform over the half-span and is refined in the spanwise direction to capture the dominant bending deformation. The central region is shown in detail in~\figref{fig:SolidMeshZoomFigure}.}
\label{fig:SolidMeshFigure}
\end{figure}

\begin{figure}
\centering
\includegraphics[width=0.5\textwidth]{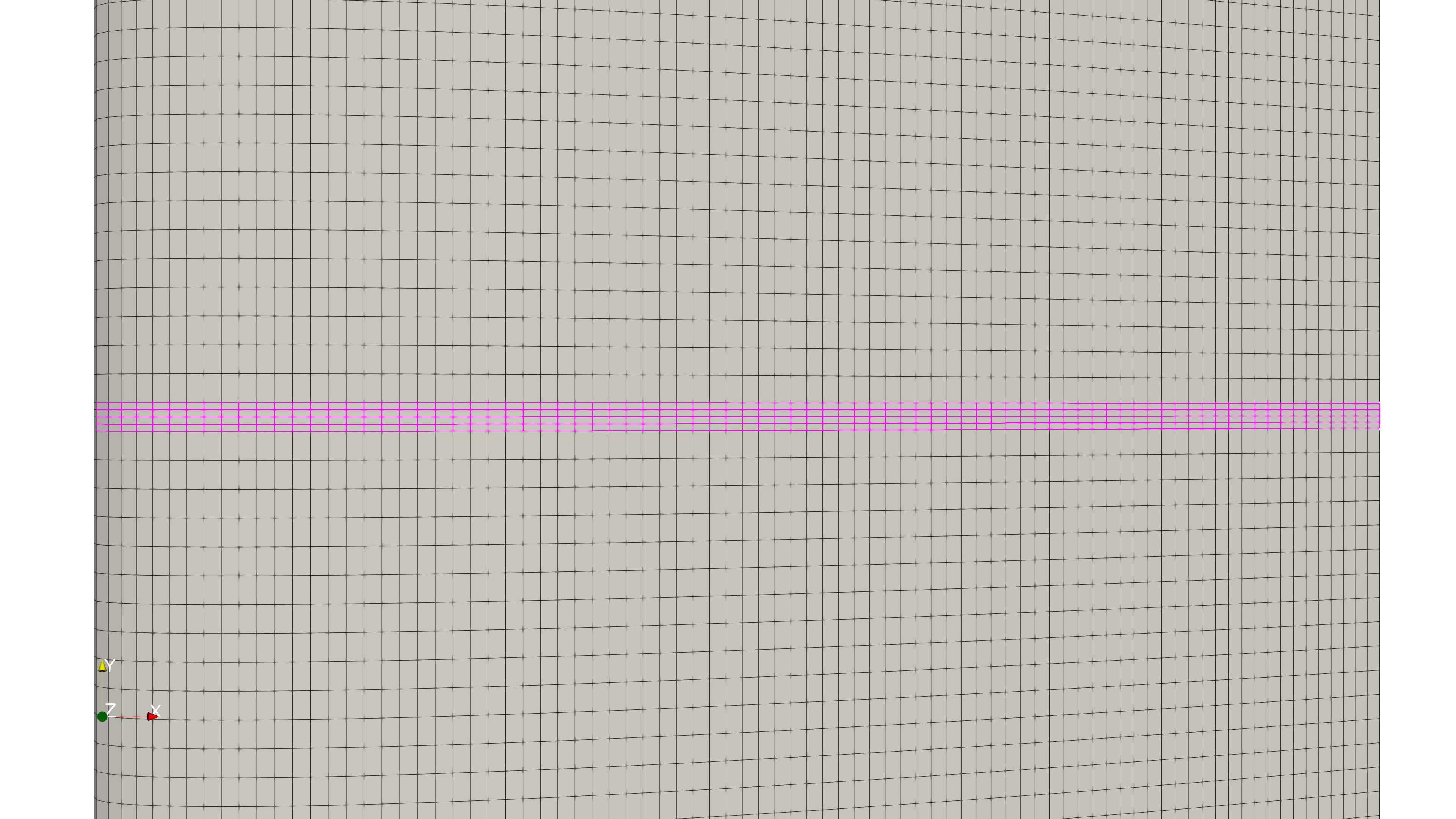}
\caption{Detail of the clamped region in the solid mesh: A thin $\SI{2}{\centi\meter}$ zone, divided into four cells and highlighted in purple, is fixed to prevent rigid-body motion while preserving the physical deformation of the hydrofoil.
}
\label{fig:SolidMeshZoomFigure}
\end{figure}

\begin{figure}
\centering
\includegraphics[width=\textwidth]{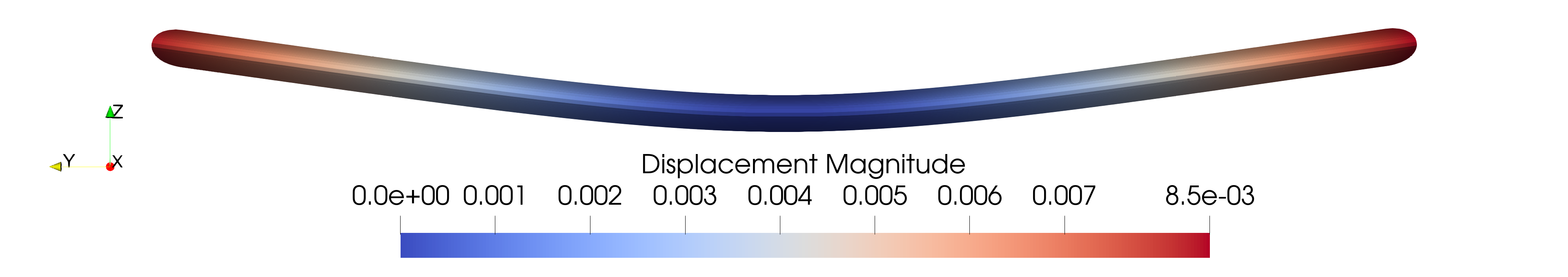}
\caption{Front view of the hydrofoil deformation under fluid-dynamic loading: The deformation is amplified for visualization purposes by a factor of 30.}
\label{fig:WingDeformationFigure}
\end{figure}

We first study the steady-state configuration for an initial assessment of the solution accuracy. A qualitative representation of the resulting deformation field is shown in \figref{fig:WingDeformationFigure}, illustrating the global response of the hydrofoil under fluid-dynamic loading.
Regarding the fluid domain (see~\figref{fig:FluidMeshFigure}), the discretization consists of \num{6436} degrees of freedom, of which \num{4212} are actively involved in the interpolation procedure required by the FSI coupling. The BEM discretization of the potential flow model yields relatively small meshes for the fluid domain. The solid problem is governed by linear elasticity and discretized using the FEM, which leads to a volumetric mesh and, thus, a significantly higher number of degrees of freedom compared to the fluid discretization.
In this configuration ({\cf} \figref{fig:SolidMeshFigure}), the solid mesh consists of \num{253995} degrees of freedom, of which \num{34426} participate in the mapping process at the FSI interface. Some of the interface nodes belong to cells where a clamping boundary condition is imposed, as shown in~\figref{fig:SolidMeshZoomFigure}.


\begin{figure}
\centering
\resizebox{0.7\textwidth}{!}{\input{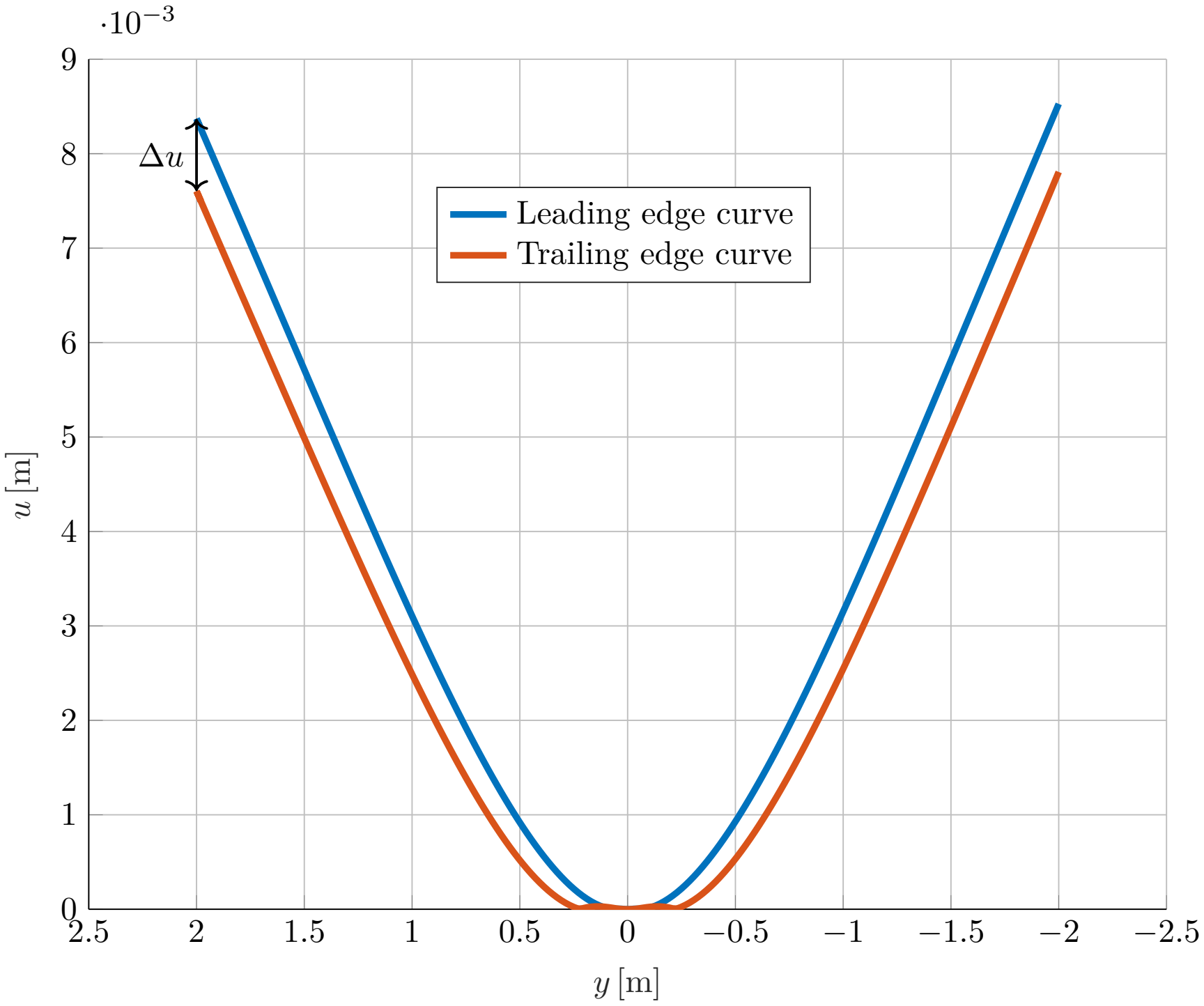}}
\caption{Deformation of the hydrofoil along the leading and trailing edges: The hydrofoil has an aspect ratio of 4 and spans from $y=-2$ to $y=2$.}
\label{fig:WingDeformation}
\end{figure}

In \citet{Knight}, a deformation of $\SI{8.4}{\milli\meter}$ was reported at the tip of the leading edge and a deformation of $\SI{7}{\milli\meter}$ at the tip of the trailing edge. The present simulation produces comparable results, providing a comparison with the reference data and supporting the consistency of the proposed numerical approach.
Specifically, a displacement of $\SI{8.4}{\milli\meter}$ in the $z$-direction (with a total magnitude of $\SI{8.5}{\milli\meter}$) is obtained at the leading edge, and a value of $\SI{7.8}{\milli\meter}$ is obtained at the trailing edge.
The remaining differences are likely attributable primarily to differences in the fluid models and numerical discretizations, as well as to the treatment of the boundary conditions and pressure field.
The resulting deformations of the leading and trailing edges are shown in~\figref{fig:WingDeformation}.

The deformation difference between the leading edge and trailing edge in \figref{fig:WingDeformation} indicates a twisting response. To quantify this behavior, the hydrodynamic loads are evaluated by integrating the pressure field over the hydrofoil surface using the local surface normals. The distribution of the resulting lift, $F_z(y)$, along the half-span is shown in \figref{fig:LiftDistribution}, whereas the distributions of the bending moment $M_x(y)$ and the twisting moment $M_y(y)$ are shown in \figref{fig:MomentsDistribution}. For each case, both initial guess and deformed configuration are included. The initial guess corresponds to the uncoupled fluid solution, obtained from a pressure field computed prior to the start of the FSI coupling and therefore does not account for any solid deformation of the wing. The plots show a small increase in each quantity, but the overall effect remains negligible for the selected material parameters.
%
\begin{figure}
\centering
\resizebox{0.7\textwidth}{!}{
%
%

\definecolor{mycolor1}{rgb}{0.00000,0.44700,0.74100}%
\definecolor{mycolor2}{rgb}{0.85000,0.32500,0.09800}%
\begin{tikzpicture}

\begin{axis}[%
width=4.521in,
height=3.566in,
at={(0.758in,0.481in)},
scale only axis,
x dir=reverse,
xmin=-2.00003124260355,
xmax=0,
xlabel style={font=\color{white!15!black}},
xlabel={$y\,[\si{\meter}]$},
ymin=-2000,
ymax=18000,
ylabel style={font=\color{white!15!black}},
ylabel={$F_z\,[\si{\newton}]$},
axis background/.style={fill=white},
xmajorgrids,
ymajorgrids,
legend style={legend cell align=left, align=left, draw=white!15!black}
]
\addplot [color=mycolor1, line width=2.0pt, mark=o, mark options={solid, mycolor1}]
  table[row sep=crcr]{%
-0.0926121696969697	17187.2634288983\\
-0.276700509090909	17112.9555380836\\
-0.460789660606061	16855.6870420845\\
-0.644880206060606	16552.1241718303\\
-0.828971145454545	16097.5802170619\\
-1.01306284848485	15422.5210067718\\
-1.19715490909091	14424.5584314666\\
-1.38124715151515	13304.3532847091\\
-1.56533939393939	11505.3229142154\\
-1.74943103030303	9076.50494995856\\
-1.92916733333333	3172.82076960749\\
-2.00003124260355	27.1806409574631\\
};
\addlegendentry{Deformed wing}

\addplot [color=mycolor2, line width=2.0pt, mark=o, mark options={solid, mycolor2}]
  table[row sep=crcr]{%
-0.0926121696969697	17140.1900259543\\
-0.276700509090909	17060.8966570155\\
-0.460789660606061	16800.5530361156\\
-0.644880206060606	16496.1830324683\\
-0.828971145454545	16041.7835716314\\
-1.01306284848485	15370.3328488057\\
-1.19715490909091	14374.2972174638\\
-1.38124715151515	13260.223022876\\
-1.56533939393939	11468.4377736297\\
-1.74943103030303	9051.26039245064\\
-1.92916733333333	3176.3833604691\\
-2.00003124260355	-3.32005466573408e-12\\
};
\addlegendentry{Initial guess}

\end{axis}
\end{tikzpicture}%
}
\caption{Distribution of lift $F_z$ along the hydrofoil half-span: The distribution is nearly elliptical, and the aeroelastic deformation produces only a small increase in lift (about 1\%). The rigid case is shown for comparison.}
\label{fig:LiftDistribution}
\end{figure}
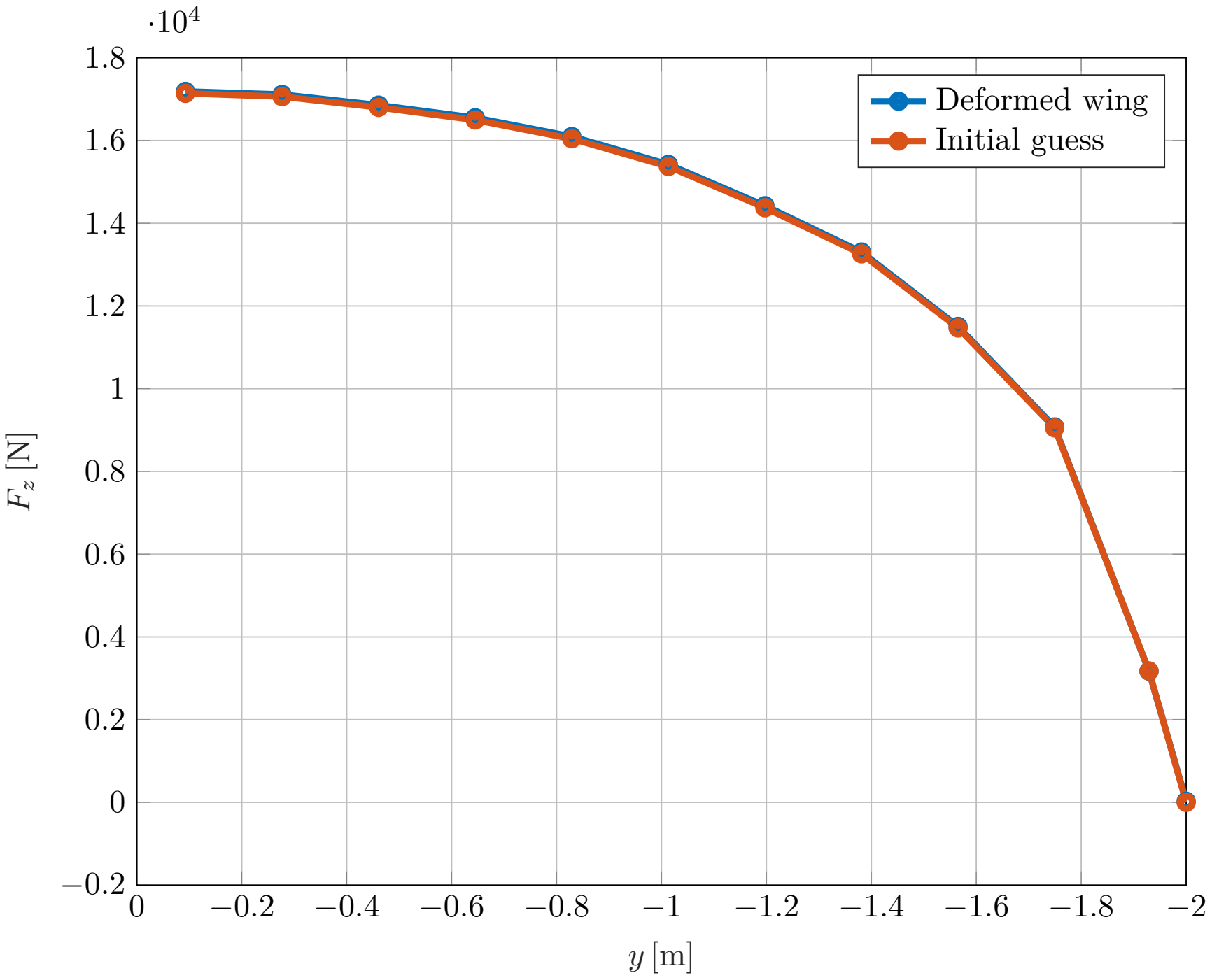
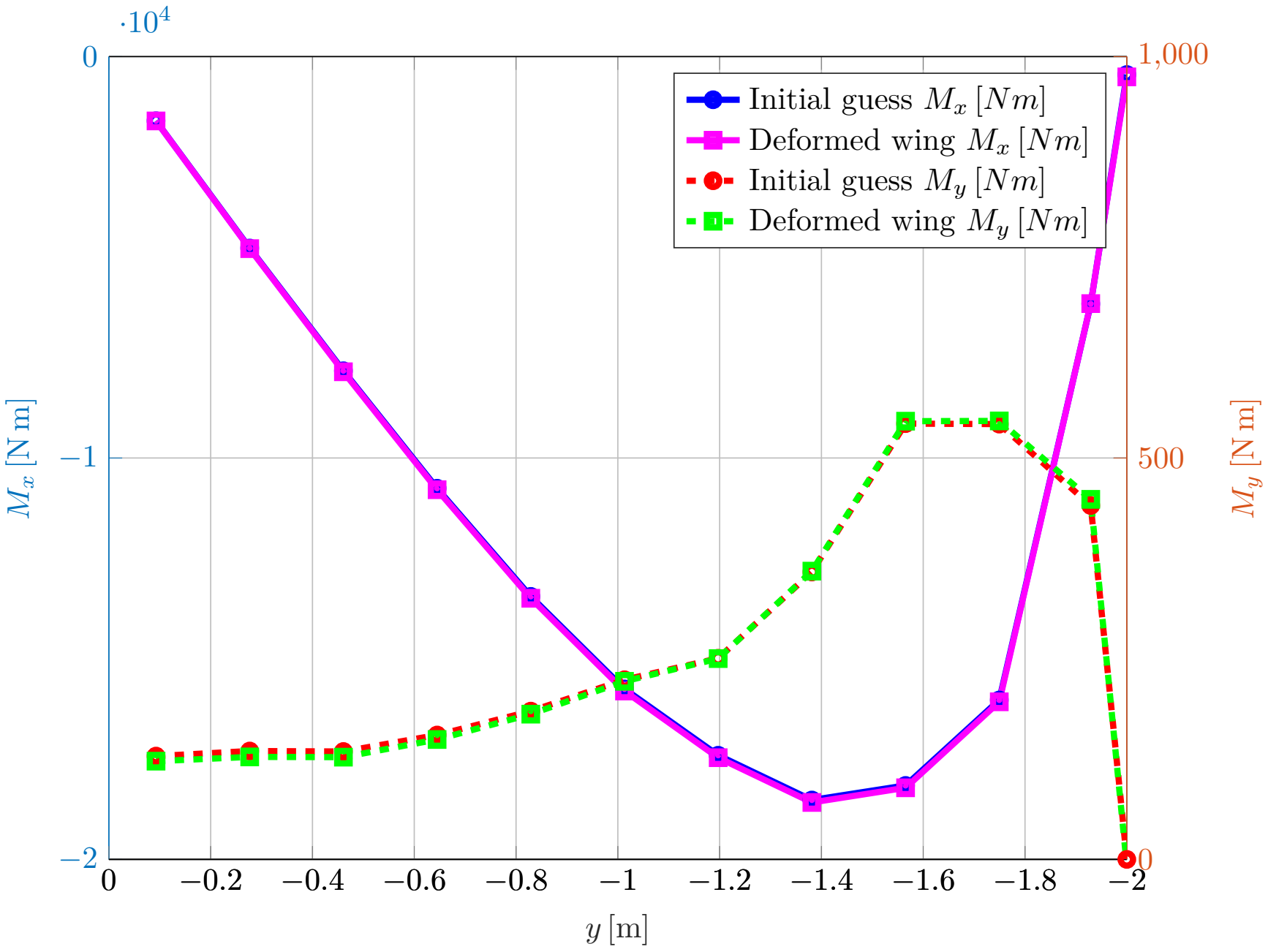
\begin{figure}
\centering
\resizebox{0.7\textwidth}{!}{
%
%

\definecolor{mycolor1}{rgb}{1.00000,0.00000,1.00000}%
\definecolor{mycolor2}{rgb}{0.00000,0.44700,0.74100}%
\definecolor{mycolor3}{rgb}{0.85000,0.32500,0.09800}%
\begin{tikzpicture}

\begin{axis}[%
width=4.521in,
height=3.566in,
at={(0.758in,0.481in)},
scale only axis,
x dir=reverse,
xmin=-2.00003124260355,
xmax=0,
xlabel style={font=\color{white!15!black}},
xlabel={$y\,[\si{\meter}]$},
separate axis lines,
every outer y axis line/.append style={mycolor2},
every y tick label/.append style={font=\color{mycolor2}},
every y tick/.append style={mycolor2},
ymin=-20000,
ymax=0,
ytick={-20000, -10000,      0},
ylabel style={font=\color{mycolor2}},
ylabel={$M_x\, [\si{\newton\meter}]$},
axis background/.style={fill=white},
xmajorgrids,
ymajorgrids
]
\addplot [color=blue, line width=2.0pt, mark=o, mark options={solid, blue}, forget plot]
  table[row sep=crcr]{%
-0.0926121696969697	-1599.14996933284\\
-0.276700509090909	-4770.17214657385\\
-0.460789660606061	-7827.11345310802\\
-0.644880206060606	-10754.5647769729\\
-0.828971145454545	-13448.3840190907\\
-1.01306284848485	-15752.8268237068\\
-1.19715490909091	-17406.0830048022\\
-1.38124715151515	-18520.7730369509\\
-1.56533939393939	-18157.9279432524\\
-1.74943103030303	-16029.0144245014\\
-1.92916733333333	-6159.06454856515\\
-2.00003124260355	-447.9679790389\\
};
\label{plotyyref:leg1}

\addplot [color=mycolor1, line width=2.0pt, mark=square, mark options={solid, mycolor1}, forget plot]
  table[row sep=crcr]{%
-0.0926121696969697	-1603.50014228886\\
-0.276700509090909	-4784.41708321954\\
-0.460789660606061	-7852.07754401347\\
-0.644880206060606	-10790.1917833347\\
-0.828971145454545	-13494.1182811584\\
-1.01306284848485	-15805.2255144095\\
-1.19715490909091	-17466.0412330481\\
-1.38124715151515	-18581.6870381554\\
-1.56533939393939	-18216.1169126549\\
-1.74943103030303	-16073.9931242656\\
-1.92916733333333	-6153.71781920941\\
-2.00003124260355	-505.598260448124\\
};
\label{plotyyref:leg2}

\end{axis}

\begin{axis}[%
width=4.521in,
height=3.566in,
at={(0.758in,0.481in)},
scale only axis,
x dir=reverse,
xmin=-2.00003124260355,
xmax=0,
every outer y axis line/.append style={mycolor3},
every y tick label/.append style={font=\color{mycolor3}},
every y tick/.append style={mycolor3},
ymin=0,
ymax=1000,
ytick={   0,  500, 1000},
ylabel style={font=\color{mycolor3}},
ylabel={$M_y\, [\si{\newton\meter}]$},
axis x line*=bottom,
axis y line*=right,
legend style={legend cell align=left, align=left, draw=white!15!black}
]
\addlegendimage{/pgfplots/refstyle=plotyyref:leg1}
\addlegendentry{Initial guess $M_x\, [Nm]$}
\addlegendimage{/pgfplots/refstyle=plotyyref:leg2}
\addlegendentry{Deformed wing $M_x\, [Nm]$}
\addplot [color=red, dashed, line width=2.0pt, mark=o, mark options={solid, red}]
  table[row sep=crcr]{%
-0.0926121696969697	128.669660646056\\
-0.276700509090909	134.994649527263\\
-0.460789660606061	134.394980266633\\
-0.644880206060606	154.91782130714\\
-0.828971145454545	184.660948965222\\
-1.01306284848485	223.76269544328\\
-1.19715490909091	250.496503107832\\
-1.38124715151515	358.020032066451\\
-1.56533939393939	542.843035033208\\
-1.74943103030303	542.199949548394\\
-1.92916733333333	440.784434246338\\
-2.00003124260355	9.80521899484117e-13\\
};
\addlegendentry{Initial guess $M_y\, [Nm]$}

\addplot [color=green, dashed, line width=2.0pt, mark=square, mark options={solid, green}]
  table[row sep=crcr]{%
-0.0926121696969697	122.356404809409\\
-0.276700509090909	127.674120022928\\
-0.460789660606061	127.357857472984\\
-0.644880206060606	149.34121207427\\
-0.828971145454545	180.91553566913\\
-1.01306284848485	221.814142724502\\
-1.19715490909091	250.143596172134\\
-1.38124715151515	359.06623325648\\
-1.56533939393939	545.834671276472\\
-1.74943103030303	546.163877078598\\
-1.92916733333333	448.502248085847\\
-2.00003124260355	-8.09074897844383\\
};
\addlegendentry{Deformed wing $M_y\, [Nm]$}

\end{axis}
\end{tikzpicture}%
}
\caption{Distribution of the bending moment $M_x(y)$ and of the twisting moment $M_y(y)$ along the half-wing of the hydrofoil:
The first is responsible for the principal deformation of the hydrofoil around the $x$-axis. The second, which has a less pronounced
effect, causes the hydrofoil to rotate around the $y$-axis.
The moment $M_x(y)$ tends to zero near the hydrofoil's axis of symmetry, where the moment arm becomes almost zero, and at the tip of
the hydrofoil, where $F_z$ is actually zero. The $M_y$ function, starting from zero at the tip, increases until it reaches its maximum
absolute value near the plane of symmetry.}
\label{fig:MomentsDistribution}
\end{figure}

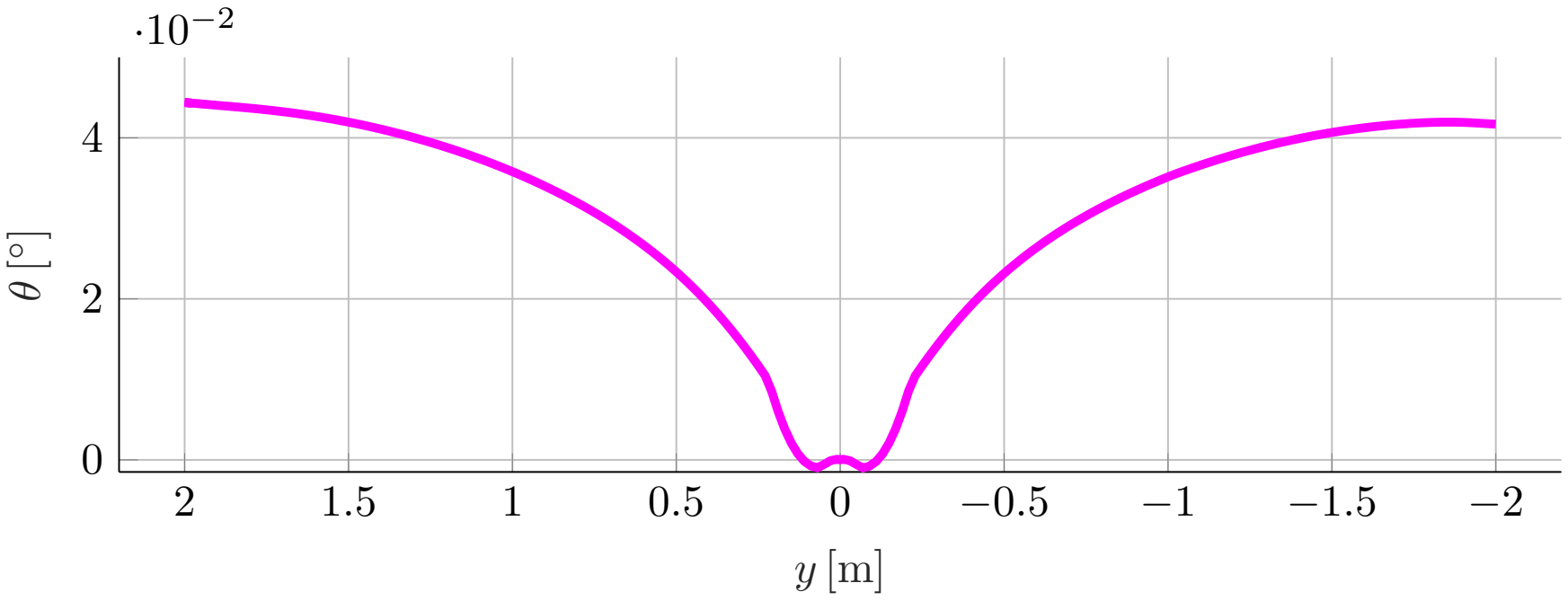
\begin{figure}
\centering
\resizebox{0.7\textwidth}{!}{
%
%

\definecolor{mycolor1}{rgb}{1.00000,0.00000,1.00000}%
\begin{tikzpicture}

\begin{axis}[%
width=4.521in,
height=1.3in,
at={(0.758in,0.481in)},
scale only axis,
x dir=reverse,
xmin=-2.2,
xmax=2.2,
xlabel style={font=\color{white!15!black}},
xlabel={$y\,[\si{\meter}]$},
ymin=-0.0015,
ymax=0.05,
ylabel style={font=\color{white!15!black}},
ylabel={$\theta\,[\si{\degree}]$},
axis background/.style={fill=white},
title style={font=\bfseries},
axis x line*=bottom,
axis y line*=left,
xmajorgrids,
ymajorgrids
]
\addplot [color=mycolor1, line width=2.0pt, forget plot]
  table[row sep=crcr]{%
-2.00001	0.0416975691369499\\
-1.98011	0.0417428327787659\\
-1.96021	0.0417909612079816\\
-1.94031	0.041840808509607\\
-1.92041	0.0418854991937692\\
-1.90051	0.0419187307281131\\
-1.88061	0.0419393571976917\\
-1.86071	0.0419485245175009\\
-1.84081	0.0419456597300607\\
-1.82091	0.0419330546653216\\
-1.80101	0.041910709323274\\
-1.78111	0.0418791966613904\\
-1.76121	0.0418408085096071\\
-1.74131	0.0417938259954331\\
-1.72141	0.0417393950338197\\
-1.70151	0.0416780885822281\\
-1.68161	0.0416093336831334\\
-1.66171	0.0415337032939908\\
-1.64181	0.0414511974147611\\
-1.62191	0.0413618160454016\\
-1.60201	0.0412655591858662\\
-1.58211	0.0411635727511043\\
-1.56221	0.0410547108260708\\
-1.54231	0.0409378274957047\\
-1.52241	0.0408152145899546\\
-1.50251	0.0406851532362503\\
-1.48261	0.0405493623070456\\
-1.46271	0.0404066958872639\\
-1.44281	0.0402577269343467\\
-1.42291	0.0401013095331979\\
-1.40301	0.039938016641251\\
-1.38311	0.0397684212159456\\
-1.36321	0.039592523257207\\
-1.34331	0.0394103227649579\\
-1.32341	0.039220673824066\\
-1.30351	0.0390235764344338\\
-1.28361	0.0388201765110253\\
-1.26371	0.0386099010962195\\
-1.24381	0.0383921772323818\\
-1.22391	0.0381687237920272\\
-1.20401	0.0379378219024411\\
-1.18411	0.0376988986059642\\
-1.16421	0.0374542457326737\\
-1.14431	0.0372009984947144\\
-1.12441	0.0369414487221754\\
-1.10451	0.0366761693725172\\
-1.08461	0.0364034415729572\\
-1.06471	0.0361249841960742\\
-1.04481	0.035839078369063\\
-1.02491	0.0355434322614992\\
-1.00501	0.0352317433398478\\
-0.985106	0.0349051575189689\\
-0.965206	0.0345671125440915\\
-0.945305	0.0342227650333101\\
-0.925405	0.0338692501985386\\
-0.905505	0.0335071409972014\\
-0.885605	0.0331358644715324\\
-0.865705	0.0327554206213556\\
-0.845805	0.0323635176160452\\
-0.825905	0.0319607284129875\\
-0.806005	0.0315464800543433\\
-0.786105	0.0311201995822543\\
-0.766205	0.0306801681235814\\
-0.746305	0.0302275315933064\\
-0.726405	0.0297594252029654\\
-0.706505	0.0292775678251606\\
-0.686605	0.0287796676290006\\
-0.666705	0.028265724614137\\
-0.646805	0.0277328739919182\\
-0.626904	0.0271823762687867\\
-0.607004	0.026612455275575\\
-0.587104	0.0260213348430535\\
-0.567204	0.025409645224196\\
-0.547304	0.0247741778554982\\
-0.527404	0.0241151046237318\\
-0.507504	0.0234301909933492\\
-0.487604	0.0227184629356791\\
-0.467704	0.0219784307600884\\
-0.447804	0.0212087193674494\\
-0.427903	0.0204078963628326\\
-0.408003	0.0195744720555107\\
-0.388103	0.0187071859378296\\
-0.368203	0.0178048347979065\\
-0.348303	0.016866330015418\\
-0.328403	0.0158908121531672\\
-0.308503	0.0148777655486592\\
-0.288603	0.0138270297732862\\
-0.268702	0.0127390631929312\\
-0.248802	0.0116144387651682\\
-0.228902	0.0104480285178519\\
-0.209002	0.00860263120555544\\
-0.189102	0.00604397705981211\\
-0.169202	0.00387518858230245\\
-0.149302	0.00211428874758643\\
-0.129401	0.000760223320846769\\
-0.109501	-0.000196215126519735\\
-0.0896011	-0.000774375378383962\\
-0.0697009	-0.00100406900177612\\
-0.0498008	-0.000577099134054513\\
-0.0299005	-0.00010499050525304\\
-0.0100002	7.66073219979211e-05\\
-0.00500012	5.8592497595002e-05\\
0	0\\
0.00500012	5.81244483721601e-05\\
0.0100002	7.66543045371217e-05\\
0.0299005	-0.00010283561098556\\
0.0498007	-0.000573602945588977\\
0.0697009	-0.000976282840551755\\
0.0896011	-0.000746839026754828\\
0.109501	-0.000174838071183628\\
0.129401	0.000769310431475925\\
0.149302	0.00210457711297212\\
0.169202	0.00383994594848371\\
0.189102	0.00597648263228839\\
0.209002	0.00849999326729539\\
0.228902	0.0104563381244781\\
0.248802	0.0116324926645498\\
0.268702	0.0127658145910606\\
0.288603	0.013863361024954\\
0.308503	0.0149246907889064\\
0.328403	0.0159492538437586\\
0.348303	0.0169372048885082\\
0.368203	0.017888944994071\\
0.388103	0.0188052190060709\\
0.408003	0.0196871155448102\\
0.427903	0.0205357805263795\\
0.447804	0.021352417162645\\
0.467704	0.0221384578485493\\
0.487604	0.0228952776832404\\
0.507504	0.0236242517658383\\
0.527404	0.0243264114208148\\
0.547304	0.025003991183759\\
0.567204	0.0256576213086801\\
0.587104	0.0262881612326441\\
0.607004	0.0268976736037972\\
0.626904	0.0274866167887546\\
0.646805	0.0280565950694354\\
0.666705	0.0286083532912232\\
0.686605	0.0291417768630069\\
0.706505	0.0296597305734178\\
0.726405	0.0301616414651656\\
0.746305	0.0306486554538755\\
0.766205	0.0311219184551326\\
0.786105	0.0315808575116183\\
0.806005	0.0320277644541149\\
0.825905	0.0324620663252693\\
0.845805	0.0328843360829606\\
0.865705	0.0332951466850479\\
0.885605	0.0336944981317736\\
0.905505	0.0340841092961561\\
0.925405	0.0344634072208067\\
0.945305	0.0348335378211037\\
0.965206	0.0351927822244944\\
0.985106	0.0355440052190739\\
1.00501	0.0358860608898572\\
1.02491	0.0362183762794583\\
1.04481	0.0365438161758787\\
1.06471	0.036860088749014\\
1.08461	0.0371677669565935\\
1.10451	0.0374679967138785\\
1.12441	0.037760205063459\\
1.14431	0.0380449649630231\\
1.16421	0.0383234223277814\\
1.18411	0.0385927123701675\\
1.20401	0.0388551269204694\\
1.22391	0.039110665978804\\
1.24381	0.0393587565877614\\
1.26371	0.0395999717049863\\
1.28361	0.0398337383730716\\
1.30351	0.0400617754646809\\
1.32341	0.0402823641073668\\
1.34331	0.0404955043012432\\
1.36321	0.0407023419614336\\
1.38311	0.0409028770880291\\
1.40301	0.0410971096811191\\
1.42291	0.0412844667832933\\
1.44281	0.0414643754371496\\
1.46271	0.0416402733877409\\
1.48261	0.0418081499326872\\
1.50251	0.0419691509870638\\
1.52241	0.0421244224659238\\
1.54231	0.0422733914118499\\
1.56221	0.0424166307823938\\
1.58211	0.0425535676201381\\
1.60201	0.0426842019251482\\
1.62191	0.0428096796124374\\
1.64181	0.0429282818096346\\
1.66171	0.0430417273892182\\
1.68161	0.0431488704362929\\
1.70151	0.0432514298233169\\
1.72141	0.0433476866779254\\
1.74131	0.0434393598725631\\
1.76121	0.0435258764497984\\
1.78111	0.0436083823245929\\
1.80101	0.0436874504544346\\
1.82091	0.0437613619669623\\
1.84081	0.0438329816495051\\
1.86071	0.0439034554169936\\
1.88061	0.043971064397061\\
1.90051	0.0440392463344625\\
1.92041	0.0441102930590172\\
1.94031	0.0441813397834362\\
1.96021	0.0442529594651726\\
2.00001	0.0443858855941088\\
1.98011	0.044320568444605\\
};
\end{axis}
\end{tikzpicture}%
}
\caption{Behavior of the twist angle generated due to a deforming hydrofoil: the twisting effect is stronger near the wingtip. The discrepancy observed in the figure between the maximum twisting value reached at the ends of the right and left wingtips is due to a purely numerical error.}
\label{fig:TorqueMoment}
\end{figure}

Twisting of the hydrofoil is further illustrated in \figref{fig:TorqueMoment}, which reports the rotation $\theta$ along the
wingspan. A consistent twisting moment is evident, confirming that the hydrofoil deforms about its longitudinal axis in response
to the hydrodynamic forces.
We obtain the value of this angle by simply taking the difference of the displacements between the leading edge, $u_{LE}(y)$, and the trailing edge, $u_{TE}(y)$, along the wingspan on each node of the solid grid.
We then divide this value by the chord length and take the arc tangent, as follows:
\begin{equation}
\label{eq:TwistAngle}
\theta(y) = \arctan\left(\frac{u_{LE}(y) - u_{TE}(y)}{c}\right).
\end{equation}
As we approach the wingtip, the leading edge is increasingly distorted upward and the trailing edge increasingly downward, thus highlighting the increase in the twisting moment to which the hydrofoil is subjected.

After establishing the physical consistency of the steady-state solution, we assessed the numerical robustness of the
proposed approach through a mesh-convergence study. To this end, a series of fluid and solid meshes with increasing resolution
(see~\tabsref{tab:solid_mesh}{tab:fluid_mesh}) was generated to quantify the sensitivity of the coupled FSI solution to spatial
discretization. 
\begin{table}
\centering
\caption{Overview of the solid mesh refinement levels: The abbreviation ‘AR’ stands for ‘Aspect Ratio’, which represents the ratio between the largest and smallest dimensions of a mesh cell.  The quantity Refinement (\%) indicates the mesh refinement level relative to the finest mesh employed in the study (100\%).}
\label{tab:solid_mesh}
\begin{tabular}{c c c c}
\hline
Cells semi-span & Interface DoFs & Cells AR & Refinement (\%)  \\
\hline
100 &  34426  &  1.64  & 100 \\
80 &  22426  &  1.66  & 80 \\
64 &  14882  &  1.71  & 64 \\
50 &  8386  & 1.71  & 50 \\
40 &  5426  &  1.56  & 40 \\
32 &  3850  & 1.71  & 32 \\
25 & 2186  & 1.56  & 25 \\
20 & 1426  & 1.56  & 20 \\
16 & 874  & 1.51  & 16 \\
10 & 370  & 1.63  & 10 \\
\hline
\end{tabular}
\end{table}
\begin{table}
\centering
\caption{Overview of the fluid mesh refinement levels.}
\label{tab:fluid_mesh}
\begin{tabular}{c c c c c c}
\hline
N points span & N points chord & Ref. levels & Interface DoFs & Cells AR & Refinement (\%)  \\
\hline
17 & 15 & 2 & 4212 & 1.55 & 100 \\
12 & 11 & 2 & 2188 & 1.61 & 52 \\
17 & 15 & 1 & 1116 & 1.55 & 26.5 \\
8 & 7 & 2 & 908 & 1.53 & 21.5 \\
12 & 11 & 1 & 592 & 1.61 & 14 \\
17 & 15 & 0 & 312 & 1.55 & 7.5 \\
\hline
\end{tabular}
\end{table}
Three different refinement strategies were considered, summarized in Tables~\ref{tab:First_study_case},
\ref{tab:Second_study_case} and \ref{tab:Third_study_case}.
In the first strategy, both the fluid and solid meshes were refined simultaneously from one simulation to the next. In the
remaining two approaches, only one of the two meshes was progressively refined, while the other was kept fixed at the finest resolution available. This methodology allowed us to isolate and quantify the individual contribution of fluid and solid
discretizations to the overall FSI discretization error.

\begin{table}
\centering
\caption{Case study with simultaneous refinement of the fluid and solid meshes: The first two columns report the refinement levels of the fluid and solid grids as percentages of the finest mesh used in the study.}
\label{tab:First_study_case}
\begin{tabular}{c c c c c}
\hline
Ref. Fluid (\%) & Ref. solid (\%) & Tip Displacement $[\si{\meter}]$ & Drag ($F_{x} [{\si{\newton}}]$)  & Lift  ($F_{z} [\si{\newton}]$) \\
\hline
\num{100} & \num{100} & \num{0.00852762} & \num{16094} & \num{301753} \\
\num{52} & \num{50} & \num{0.00778587} & \num{16070} & \num{295489} \\
\num{26.5} & \num{25} & \num{0.00581968} & \num{15914} & \num{288018} \\
\num{21.5} & \num{20} & \num{0.00478583} & \num{21709} & \num{279924} \\
\num{14} & \num{16} & \num{0.00368105} & \num{18243} & \num{274351} \\
\num{7.5} & \num{10} & \num{0.00248467} & \num{20621} & \num{258778} \\
\hline
\end{tabular}
\end{table}
\begin{table}
\centering
\caption{Case study with a fixed solid mesh and successive fluid-mesh refinement: The solid mesh remains at the finest resolution in all simulations, while the fluid mesh is progressively refined.}
\label{tab:Second_study_case}
\begin{tabular}{c c c c c}
\hline
Ref. Fluid (\%) & Ref. solid (\%) & Tip Displacement $[\si{\meter}]$ & Drag ($F_{x} [\si{\newton}]$)  & Lift  ($F_{z} [\si{\newton}]$) \\
\hline
\num{100} & \num{100} & \num{0.00852762} & \num{16094} & \num{301753} \\
\num{52} & \num{100} & \num{0.00812851} & \num{27848} & \num{289620} \\
\num{26.5} & \num{100} & \num{0.00774129} & \num{31297} & \num{278108} \\
\num{21.5} & \num{100} & \num{0.00774245} & \num{32717} & \num{271269} \\
\num{14} & \num{100} & \num{0.0072813} & \num{33342} & \num{260843} \\
\num{7.5} & \num{100} & \num{0.00668261} & \num{33825} & \num{238782} \\
\hline
\end{tabular}
\end{table}
\begin{table}
\centering
\caption{Case study with a fixed fluid mesh and successive solid-mesh refinement: The fluid mesh remains at the finest resolution in all simulations, while the solid mesh is progressively refined.}
\label{tab:Third_study_case}
\begin{tabular}{c c c c c}
\hline
Ref. Fluid (\%) & Ref. solid (\%) & Tip Displacement $[\si{\meter}]$ & Drag ($F_{x} [\si{\newton}]$)  & Lift  ($F_{z} [\si{\newton}]$) \\
\hline
\num{100} & \num{100} & \num{0.00852762} & \num{16094} & \num{301753} \\
\num{100} & \num{80} & \num{0.00846873} & \num{16094} & \num{301766} \\
\num{100} & \num{64} & \num{0.00826359} & \num{16089} & \num{301695} \\
\num{100} & \num{50} & \num{0.00790599} & \num{16082} & \num{301642} \\
\num{100} & \num{40} & \num{0.00758725} & \num{16088} & \num{301670} \\
\num{100} & \num{32} & \num{0.00703297} & \num{16066} & \num{301488} \\
\num{100} & \num{25} & \num{0.00640247} & \num{16063} & \num{301425} \\
\num{100} & \num{20} & \num{0.00567276} & \num{16054} & \num{301359} \\
\num{100} & \num{16} & \num{0.00461855} & \num{16030} & \num{301138} \\
\num{100} & \num{10} & \num{0.00280194} & \num{16010} & \num{300837} \\
\hline
\end{tabular}
\end{table}
Tables \ref{tab:First_study_case} -- \ref{tab:Third_study_case} report, for each simulation, the main mesh characteristics together with selected output quantities: deformation values at the leading-edge tip, lift forces, and drag forces. These quantities provide an initial quantitative indication of the convergence behavior of the steady-state solution. In particular, the change of the leading-edge tip displacement between successive refinement levels is used as a primary indicator of convergence.

\begin{figure}[htbp]
\centering

%
%
%
%

\begin{subfigure}{0.9\textwidth}
    \centering
    \resizebox{0.45\textwidth}{!}{%
%
%

\definecolor{mycolor1}{rgb}{0.00000,0.44700,0.74100}%
\definecolor{mycolor2}{rgb}{0.85000,0.32500,0.09800}%
\definecolor{mycolor3}{rgb}{0.92900,0.69400,0.12500}%
\definecolor{mycolor4}{rgb}{0.49400,0.18400,0.55600}%
\definecolor{mycolor5}{rgb}{0.46600,0.67400,0.18800}%
\definecolor{mycolor6}{rgb}{0.30100,0.74500,0.93300}%

\begin{tikzpicture}

\begin{axis}[%
width=4.521in,
height=3.559in,
at={(0.758in,0.488in)},
scale only axis,
x dir=reverse,
xmin=-2,
xmax=0,
xlabel style={font=\color{white!15!black}},
xlabel={$y\,[\si{\meter}]$},
ymin=0,
ymax=0.009,
ylabel style={font=\color{white!15!black}},
ylabel={$u\,[\si{\meter}]$},
axis background/.style={fill=white},
title style={font=\bfseries},
axis x line*=bottom,
axis y line*=left,
xmajorgrids,
ymajorgrids,
legend pos=north west,
legend style={legend cell align=left, align=left, draw=white!15!black}
]
\addplot [color=mycolor1, line width=2.0pt]
  table[row sep=crcr]{%
-2	0.0024846711\\
-1.801	0.0021746752\\
-1.602	0.0018637237\\
-1.403	0.0015528071\\
-1.204	0.0012452413\\
-1.005	0.00094666103\\
-0.805999	0.00066527305\\
-0.606999	0.00041217332\\
-0.407999	0.00020160957\\
-0.208999	5.284483e-05\\
-0.01	0\\
-0.005	0\\
0	0\\
};
\addlegendentry{10 cells per semi-span}

\addplot [color=mycolor2, line width=2.0pt]
  table[row sep=crcr]{%
-2	0.0036810485\\
-1.87562	0.0033947591\\
-1.75125	0.0031077079\\
-1.62687	0.0028197816\\
-1.5025	0.0025312672\\
-1.37812	0.0022430079\\
-1.25375	0.0019563735\\
-1.12937	0.0016733444\\
-1.005	0.0013964999\\
-0.880624	0.0011291183\\
-0.756249	0.00087523068\\
-0.631874	0.00063973508\\
-0.507499	0.0004285547\\
-0.383124	0.00024889487\\
-0.258749	0.00010964995\\
-0.134375	2.1910524e-05\\
-0.01	0\\
-0.005	0\\
0	0\\
};
\addlegendentry{16 cells per semi-span}

\addplot [color=mycolor3, line width=2.0pt]
  table[row sep=crcr]{%
-2	0.0047858338\\
-1.9005	0.0044891838\\
-1.801	0.0041919009\\
-1.7015	0.003893733\\
-1.602	0.0035946922\\
-1.5025	0.0032951031\\
-1.403	0.0029955445\\
-1.3035	0.00269692\\
-1.204	0.0024004074\\
-1.1045	0.0021075296\\
-1.005	0.0018201543\\
-0.905498	0.0015405252\\
-0.805998	0.0012712815\\
-0.706498	0.0010154993\\
-0.606998	0.00077675298\\
-0.507499	0.00055921305\\
-0.407999	0.00036777351\\
-0.308499	0.00020825066\\
-0.208999	8.77098e-05\\
-0.1095	1.4791468e-05\\
-0.01	0\\
-0.005	0\\
0	0\\
};
\addlegendentry{20 cells per semi-span}

\addplot [color=mycolor4, line width=2.0pt]
  table[row sep=crcr]{%
-2	0.005819685\\
-1.9204	0.0055288263\\
-1.8408	0.005237572\\
-1.7612	0.0049457177\\
-1.6816	0.0046532038\\
-1.602	0.0043601327\\
-1.5224	0.0040667569\\
-1.4428	0.0037734934\\
-1.3632	0.0034808594\\
-1.2836	0.0031895553\\
-1.204	0.0029003943\\
-1.1244	0.0026143803\\
-1.0448	0.0023326807\\
-0.965197	0.0020566062\\
-0.885597	0.0017876982\\
-0.805997	0.0015276629\\
-0.726397	0.0012784291\\
-0.646798	0.0010421689\\
-0.567198	0.00082132947\\
-0.487598	0.00061866386\\
-0.407998	0.00043730521\\
-0.328398	0.00028086354\\
-0.248799	0.00015354305\\
-0.169199	6.032886e-05\\
-0.0895994	7.0699076e-06\\
-0.01	0\\
-0.005	0\\
0	0\\
};
\addlegendentry{25 cells per semi-span}

\addplot [color=mycolor5, line width=2.0pt]
  table[row sep=crcr]{%
-2	0.0077858666\\
-1.9602	0.0075897413\\
-1.9204	0.0073936028\\
-1.8806	0.0071973426\\
-1.8408	0.0070009197\\
-1.801	0.0068043142\\
-1.7612	0.0066075049\\
-1.7214	0.006410505\\
-1.6816	0.0062133307\\
-1.6418	0.0060160052\\
-1.602	0.0058185775\\
-1.5622	0.0056210996\\
-1.5224	0.0054236421\\
-1.4826	0.0052262759\\
-1.4428	0.0050290928\\
-1.403	0.0048322036\\
-1.3632	0.0046356912\\
-1.3234	0.0044397163\\
-1.2836	0.0042443916\\
-1.2438	0.0040498789\\
-1.204	0.0038563509\\
-1.1642	0.0036639606\\
-1.1244	0.0034729203\\
-1.0846	0.0032834232\\
-1.0448	0.0030956827\\
-1.005	0.0029099423\\
-0.965197	0.0027264555\\
-0.925397	0.0025454664\\
-0.885597	0.0023672692\\
-0.845797	0.002192158\\
-0.805997	0.0020204379\\
-0.766197	0.0018524533\\
-0.726397	0.00168853\\
-0.686597	0.0015290533\\
-0.646797	0.0013744184\\
-0.606997	0.0012250124\\
-0.567197	0.0010812914\\
-0.527398	0.00094371792\\
-0.487598	0.00081277608\\
-0.447798	0.00068899425\\
-0.407998	0.00057293796\\
-0.368198	0.0004652115\\
-0.328398	0.00036647161\\
-0.288598	0.0002774311\\
-0.248799	0.00019886786\\
-0.208999	0.00013163308\\
-0.169199	7.6663967e-05\\
-0.129399	3.4979951e-05\\
-0.0895993	7.7036529e-06\\
-0.0497996	4.2851031e-06\\
-0.01	0\\
-0.005	0\\
0	0\\
};
\addlegendentry{50 cells per semi-span}

\addplot [color=mycolor6, line width=2.0pt]
  table[row sep=crcr]{%
-2	0.0085276227\\
-1.9801	0.0084199121\\
-1.9602	0.0083122031\\
-1.9403	0.0082044711\\
-1.9204	0.0080967211\\
-1.9005	0.0079889282\\
-1.8806	0.0078810942\\
-1.8607	0.007773211\\
-1.8408	0.0076652767\\
-1.8209	0.0075573014\\
-1.801	0.0074492652\\
-1.7811	0.0073411682\\
-1.7612	0.0072330318\\
-1.7413	0.0071248427\\
-1.7214	0.0070166142\\
-1.7015	0.0069083348\\
-1.6816	0.0068000142\\
-1.6617	0.006691664\\
-1.6418	0.0065832924\\
-1.6219	0.0064748913\\
-1.602	0.0063664804\\
-1.5821	0.0062580677\\
-1.5622	0.0061496468\\
-1.5423	0.0060412457\\
-1.5224	0.0059328742\\
-1.5025	0.0058245244\\
-1.4826	0.0057162345\\
-1.4627	0.0056079958\\
-1.4428	0.0054998282\\
-1.4229	0.0053917519\\
-1.403	0.0052837771\\
-1.3831	0.0051759143\\
-1.3632	0.0050681933\\
-1.3433	0.0049606247\\
-1.3234	0.0048532288\\
-1.3035	0.0047460257\\
-1.2836	0.0046390359\\
-1.2637	0.0045322696\\
-1.2438	0.004425767\\
-1.2239	0.0043195486\\
-1.204	0.0042136249\\
-1.1841	0.0041080261\\
-1.1642	0.0040027825\\
-1.1443	0.0038979147\\
-1.1244	0.0037934629\\
-1.1045	0.0036894379\\
-1.0846	0.0035858896\\
-1.0647	0.0034828288\\
-1.0448	0.003380296\\
-1.0249	0.0032783215\\
-1.005	0.0031769457\\
-0.985096	0.0030761896\\
-0.965196	0.0029761033\\
-0.945296	0.0028767077\\
-0.925396	0.002778053\\
-0.905496	0.0026801797\\
-0.885596	0.0025831188\\
-0.865696	0.0024869107\\
-0.845797	0.0023915963\\
-0.825897	0.0022972355\\
-0.805997	0.0022038498\\
-0.786097	0.0021114994\\
-0.766197	0.002020225\\
-0.746297	0.0019300776\\
-0.726397	0.0018411079\\
-0.706497	0.0017533662\\
-0.686597	0.0016669037\\
-0.666697	0.0015817613\\
-0.646797	0.0014980194\\
-0.626897	0.0014157092\\
-0.606997	0.0013349015\\
-0.587097	0.0012556669\\
-0.567197	0.0011780468\\
-0.547297	0.0011021119\\
-0.527397	0.0010279331\\
-0.507497	0.00095556757\\
-0.487597	0.0008850963\\
-0.467697	0.00081658522\\
-0.447798	0.00075011179\\
-0.427898	0.00068575178\\
-0.407998	0.0006235856\\
-0.388098	0.00056369759\\
-0.368198	0.00050617292\\
-0.348298	0.00045110197\\
-0.328398	0.00039858017\\
-0.308498	0.00034870402\\
-0.288598	0.00030157706\\
-0.268698	0.00025730594\\
-0.248798	0.00021600343\\
-0.228898	0.00017778934\\
-0.208999	0.00014278466\\
-0.189099	0.00011112244\\
-0.169199	8.2938389e-05\\
-0.149299	5.837591e-05\\
-0.129399	3.7584854e-05\\
-0.109499	2.0720888e-05\\
-0.0895993	7.9538501e-06\\
-0.0696994	1.0414854e-06\\
-0.0497995	4.9208772e-06\\
-0.0298997	4.7903659e-06\\
-0.01	0\\
-0.005	0\\
0	0\\
};
\addlegendentry{100 cells per semi-span}

\end{axis}
\end{tikzpicture}%
%
    }
\hfill
    \centering
    \resizebox{0.45\textwidth}{!}{%
%
%

\definecolor{mycolor1}{rgb}{0.00000,0.44700,0.74100}%
\begin{tikzpicture}

\begin{axis}[%
width=4.521in,
height=3.559in,
at={(0.758in,0.488in)},
scale only axis,
xmin=10,
xmax=100,
xlabel style={font=\color{white!15!black}},
xlabel={Number of cells per semi-span},
ymin=0.002,
ymax=0.009,
ylabel style={font=\color{white!15!black}},
ylabel={$u\,[\si{\meter}]$},
axis background/.style={fill=white},
title style={font=\bfseries},
axis x line*=bottom,
axis y line*=left,
xmajorgrids,
ymajorgrids
]
\addplot [color=mycolor1, line width=2.0pt, mark=o, mark options={solid, mycolor1}, forget plot]
  table[row sep=crcr]{%
10	0.0024846711\\
16	0.0036810485\\
20	0.0047858338\\
25	0.005819685\\
50	0.0077858666\\
100	0.0085276227\\
};
\end{axis}
\end{tikzpicture}%
%
    }
    \caption{Simultaneous refinement of both meshes.}
	\label{fig:DeformationBothRefinement}
\end{subfigure}

 \vspace{1mm}

\begin{subfigure}{0.9\textwidth}
    \centering
    \resizebox{0.45\textwidth}{!}{%
%
%

\definecolor{mycolor1}{rgb}{0.00000,0.44700,0.74100}%
\definecolor{mycolor2}{rgb}{0.85000,0.32500,0.09800}%
\definecolor{mycolor3}{rgb}{0.92900,0.69400,0.12500}%
\definecolor{mycolor4}{rgb}{0.49400,0.18400,0.55600}%
\definecolor{mycolor5}{rgb}{0.46600,0.67400,0.18800}%
\definecolor{mycolor6}{rgb}{0.30100,0.74500,0.93300}%
\begin{tikzpicture}

\begin{axis}[%
width=4.521in,
height=3.566in,
at={(0.758in,0.481in)},
scale only axis,
x dir=reverse,
xmin=-2,
xmax=0,
xlabel style={font=\color{white!15!black}},
xlabel={$y\,[\si{\meter}]$},
ymin=0,
ymax=0.009,
ylabel style={font=\color{white!15!black}},
ylabel={$u\,[\si{\meter}]$},
axis background/.style={fill=white},
title style={font=\bfseries},
axis x line*=bottom,
axis y line*=left,
xmajorgrids,
ymajorgrids,
legend pos=north west,
legend style={legend cell align=left, align=left, draw=white!15!black}
]
\addplot [color=mycolor1, line width=2.0pt]
  table[row sep=crcr]{%
-2	0.00668261\\
-1.75	0.00557695\\
-1.5	0.00455413\\
-1.25	0.00345565\\
-1	0.00247602\\
-0.750001	0.00149902\\
-0.5	0.000737057\\
-0.25	0.000162428\\
0	0\\
};
\addlegendentry{10 cells per semi-span}

\addplot [color=mycolor2, line width=2.0pt]
  table[row sep=crcr]{%
-2	0.0072813\\
-1.81818	0.0064554\\
-1.63636	0.00562677\\
-1.45455	0.00479661\\
-1.27273	0.00387979\\
-1.09091	0.00307174\\
-0.909091	0.00229696\\
-0.727273	0.00157784\\
-0.545455	0.000943522\\
-0.363636	0.000431733\\
-0.181818	9.32184e-05\\
0	0\\
};
\addlegendentry{16 cells per semi-span}

\addplot [color=mycolor3, line width=2.0pt]
  table[row sep=crcr]{%
-2	0.00774245\\
-1.85714	0.00706138\\
-1.71429	0.00637824\\
-1.57143	0.00559492\\
-1.42857	0.00490942\\
-1.28571	0.00422778\\
-1.14286	0.00355566\\
-1	0.00290073\\
-0.857143	0.00227282\\
-0.714285	0.00160404\\
-0.571428	0.00107852\\
-0.428571	0.000628102\\
-0.285714	0.000276102\\
-0.142857	5.31056e-05\\
0	0\\
};
\addlegendentry{20 cells per semi-span}

\addplot [color=mycolor4, line width=2.0pt]
  table[row sep=crcr]{%
-2	0.00774129\\
-1.875	0.00715839\\
-1.75	0.00647655\\
-1.625	0.00589021\\
-1.5	0.00530294\\
-1.375	0.00471657\\
-1.25	0.00403739\\
-1.125	0.00346392\\
-1	0.00290383\\
-0.875	0.00227575\\
-0.75	0.00176794\\
-0.625	0.00129799\\
-0.5	0.000876845\\
-0.375	0.000464791\\
-0.25	0.000198292\\
-0.125	3.42641e-05\\
0	0\\
};
\addlegendentry{25 cells per semi-span}

\addplot [color=mycolor5, line width=2.0pt]
  table[row sep=crcr]{%
-2	0.00812851\\
-1.90909	0.00761689\\
-1.81818	0.00720696\\
-1.72727	0.00669339\\
-1.63636	0.00628168\\
-1.54545	0.00576648\\
-1.45454	0.0053545\\
-1.36364	0.00484094\\
-1.27273	0.00433073\\
-1.18182	0.00392658\\
-1.09091	0.00342884\\
-0.999999	0.00303872\\
-0.90909	0.0025645\\
-0.818181	0.00219867\\
-0.727272	0.00176263\\
-0.636363	0.00135566\\
-0.545454	0.00105546\\
-0.454545	0.000718326\\
-0.363636	0.00048459\\
-0.272727	0.000246083\\
-0.181818	0.000106011\\
-0.0909088	7.27506e-06\\
0	0\\
};
\addlegendentry{50 cells per semi-span}

\addplot [color=mycolor6, line width=2.0pt]
  table[row sep=crcr]{%
-2	0.00852762\\
-1.9375	0.00820448\\
-1.875	0.00788109\\
-1.8125	0.0075573\\
-1.75	0.00712484\\
-1.6875	0.00680002\\
-1.625	0.00647489\\
-1.5625	0.00614965\\
-1.5	0.00582453\\
-1.4375	0.00549983\\
-1.375	0.00517592\\
-1.3125	0.00474603\\
-1.25	0.00442577\\
-1.1875	0.00410802\\
-1.125	0.00379346\\
-1.0625	0.00348283\\
-0.999996	0.00317694\\
-0.937496	0.00287671\\
-0.874996	0.00248691\\
-0.812497	0.00220385\\
-0.749997	0.00193008\\
-0.687497	0.0016669\\
-0.624997	0.00141571\\
-0.562497	0.00117804\\
-0.499997	0.000955568\\
-0.437498	0.000685752\\
-0.374998	0.000506173\\
-0.312498	0.000348704\\
-0.249998	0.000216004\\
-0.187499	0.000111122\\
-0.124999	3.75849e-05\\
-0.0624994	1.04149e-06\\
0	0\\
};
\addlegendentry{100 cells per semi-span}

\end{axis}
\end{tikzpicture}%
%
    }
\hfill
    \centering
    \resizebox{0.45\textwidth}{!}{%
%
%

\definecolor{mycolor1}{rgb}{0.00000,0.44700,0.74100}%
\begin{tikzpicture}

\begin{axis}[%
width=4.521in,
height=3.566in,
at={(0.758in,0.481in)},
scale only axis,
xmin=10,
xmax=100,
xlabel style={font=\color{white!15!black}},
xlabel={Number of cells per semi-span},
ymin=0.0066,
ymax=0.0086,
ylabel style={font=\color{white!15!black}},
ylabel={$u\,[\si{\meter}]$},
axis background/.style={fill=white},
title style={font=\bfseries},
axis x line*=bottom,
axis y line*=left,
xmajorgrids,
ymajorgrids
]
\addplot [color=mycolor1, line width=2.0pt, mark=o, mark options={solid, mycolor1}, forget plot]
  table[row sep=crcr]{%
10	0.00668261\\
16	0.0072813\\
20	0.00774245\\
25	0.00774129\\
50	0.00812851\\
100	0.00852762\\
};
\end{axis}
\end{tikzpicture}%
%
    }
    \caption{Refinement of the fluid mesh while keeping the solid mesh fixed.}
        \label{fig:DeformationFluidRefinement}
\end{subfigure}

\vspace{1mm}

\begin{subfigure}{0.9\textwidth}
    \centering
    \resizebox{0.45\textwidth}{!}{%
        \input{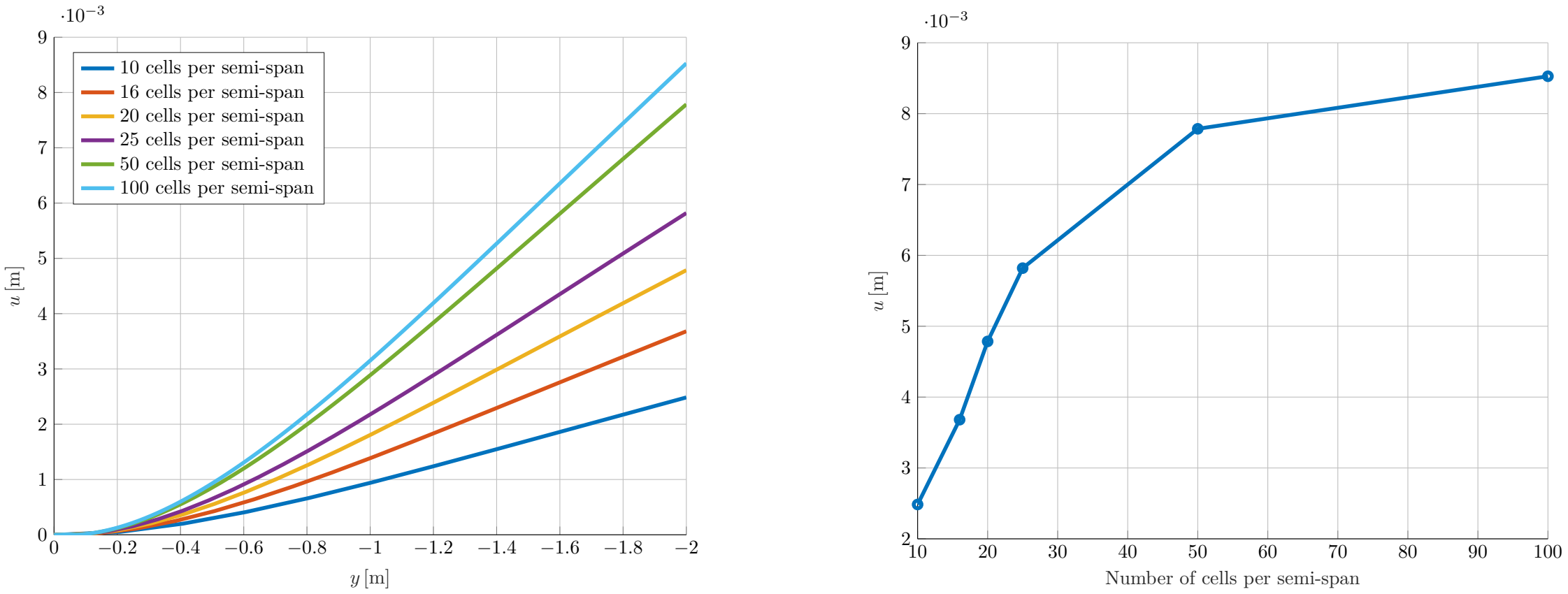}%
    }
\hfill
    \centering
    \resizebox{0.45\textwidth}{!}{%
%
%

\definecolor{mycolor1}{rgb}{0.00000,0.44700,0.74100}%
\begin{tikzpicture}

\begin{axis}[%
width=4.521in,
height=3.566in,
at={(0.758in,0.481in)},
scale only axis,
xmin=10,
xmax=100,
xlabel style={font=\color{white!15!black}},
xlabel={Number of cells per semi-span},
ymin=0.002,
ymax=0.009,
ylabel style={font=\color{white!15!black}},
ylabel={$u\,[\si{\meter}]$},
axis background/.style={fill=white},
title style={font=\bfseries},
axis x line*=bottom,
axis y line*=left,
xmajorgrids,
ymajorgrids
]
\addplot [color=mycolor1, line width=2.0pt, mark=o, mark options={solid, mycolor1}, forget plot]
  table[row sep=crcr]{%
10	0.00280194\\
16	0.00461855\\
20	0.00567276\\
25	0.00640247\\
32	0.00703297\\
40	0.00758725\\
50	0.00790599\\
64	0.00826359\\
80	0.00846873\\
100	0.0085276227\\
};
\end{axis}
\end{tikzpicture}%
%
    }
    \caption{Refinement of the solid mesh while keeping the fluid mesh fixed.}
    \label{fig:DeformationSolidRefinement}
\end{subfigure}

\caption{Hydrofoil deformation for three mesh-refinement cases:
The left plots show the deformation along the leading edge of the half-wing, while the right plots show the displacement of a single mesh node located at the hydrofoil tip on the leading edge under mesh refinement.
Since the aspect ratio is constant, the number of spanwise cells determines the number of chordwise cells (as shown in Tables~\ref{tab:solid_mesh} and~\ref{tab:fluid_mesh}).}
\label{fig:Deformation}
\end{figure}

First, the evolution of the deformation curve is examined, highlighting how its trend differs between the three refinement strategies discussed above.
Results for all mesh refinement schemes are shown in \figref{fig:Deformation}.
For each case, the left plot compares the deformation curves obtained for different refinement levels.
Clear differences emerge depending on whether only one of the two meshes is refined or both are refined simultaneously.
The sole refinement of the fluid mesh, while maintaining a fixed solid mesh, is particularly worth noting, {\cf} \figref{fig:DeformationFluidRefinement}. Since the deformation is mainly governed by the solid response, and the solid mesh is already at its finest resolution in this configuration, the deformation curves are already close to their asymptotic values from the first considered discretization. 
Nevertheless, all three strategies show a clear convergence trend.


The plots on the right-hand side in \figref{fig:Deformation} show the displacement of a single point located at the leading-edge tip
as a function of the number of cells along the mid-span direction, allowing the convergence behavior of the solution to be directly evaluated.
The expected behavior is a curve that approaches an asymptotic value as the mesh is progressively refined.
This trend is particularly evident in \figref{fig:DeformationSolidRefinement}, where only the solid mesh is refined.
Thanks to the mesh generation strategy adopted for the solid domain (see~\secref{MeshGeneration}),
it was possible to consider a greater number of refinement levels, resulting in a smoother and more clearly defined convergence curve.
As the mesh approaches its finest resolution, the deformation stabilizes and its variations become negligible.
A similar trend, albeit less pronounced, can also be observed in \figsref{fig:DeformationBothRefinement}{fig:DeformationFluidRefinement}.
In particular, in the second case, the solid mesh is already at its finest resolution and the resulting deformation values are therefore very close to each other.
As a result, the corresponding curve is more sensitive to numerical noise and appears less smooth.

\begin{figure}
\centering
\begin{subfigure}{0.4\textwidth}
\includegraphics[width=\textwidth]{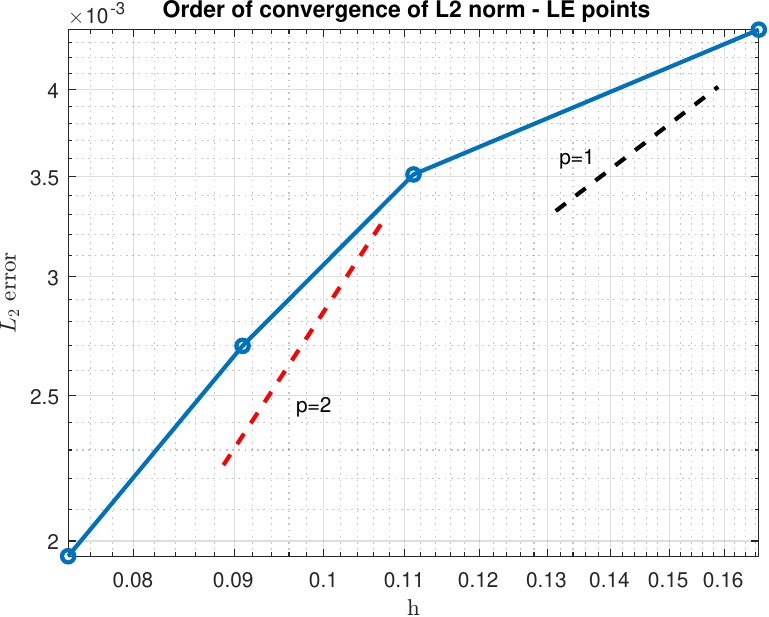}
\caption{Refinement of both meshes.}
\end{subfigure}
\begin{subfigure}{0.4\textwidth}
\includegraphics[width=\textwidth]{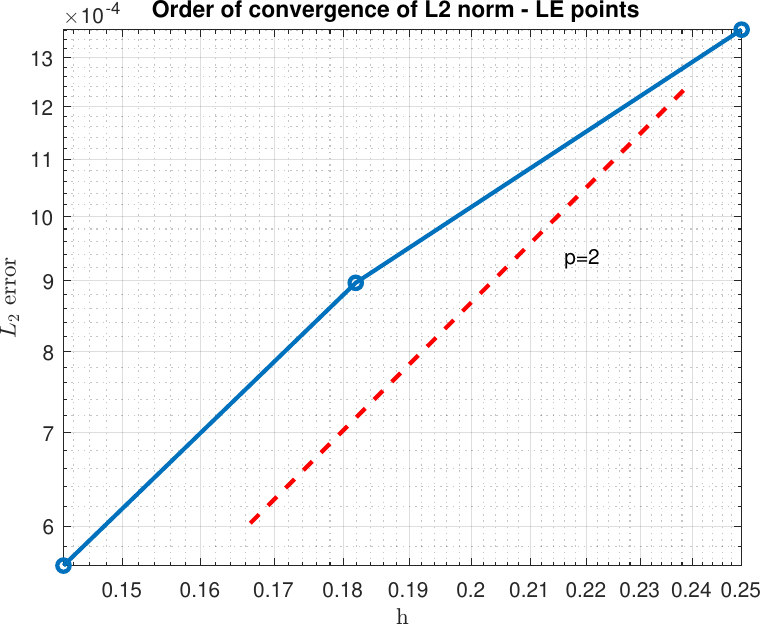}
\caption{Refinement of fluid mesh only.}
\end{subfigure}
\begin{subfigure}{0.4\textwidth}
\vspace{1em}
\includegraphics[width=\textwidth]{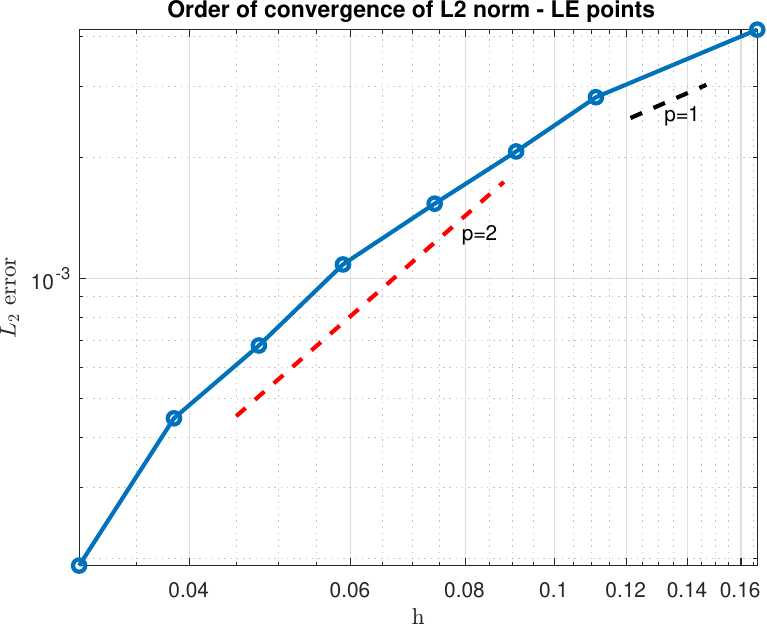}
\caption{Refinement of solid mesh only.}
\end{subfigure}
\caption{Convergence trend of the $L_2$ error for different mesh refinement strategies: A comparison with first- and second-order reference slopes indicates mesh-dependent convergence behavior, often with a transition from approximately first- to second-order convergence.}
\label{fig:LE_Order_of_Convergence}
\end{figure}

To further quantify the convergence properties of the solution, an error analysis is performed. \figref{fig:LE_Order_of_Convergence} highlights how the error decreases as the spatial resolution increases.
The error is evaluated in the $L_2$ norm with respect to a reference solution, which is defined as the one obtained using the finest available discretization, in the absence of an analytical solution. For each case, the error evolution is compared with linear and quadratic reference trends.
Data points corresponding to solutions already extremely close to the reference are excluded from the convergence analysis, as their inclusion could artificially distort the estimated convergence order.
In the first refinement strategy, where both meshes are refined simultaneously, the points associated with the first two rows of \tabref{tab:First_study_case} are excluded. In the second case, only the last three refinement levels shown in \tabref{tab:Second_study_case} are considered. In the third case, where a greater number of refinement levels are available, all points are included except those corresponding to meshes with 64, 80, and 100 cells (see~\tabref{tab:Third_study_case}).
In all three analyses, the intrinsic nature of the problem emerges quite clearly, i.e., the discretization of the solid mesh weighs more heavily on the overall accuracy of the solution than that of the fluid mesh.

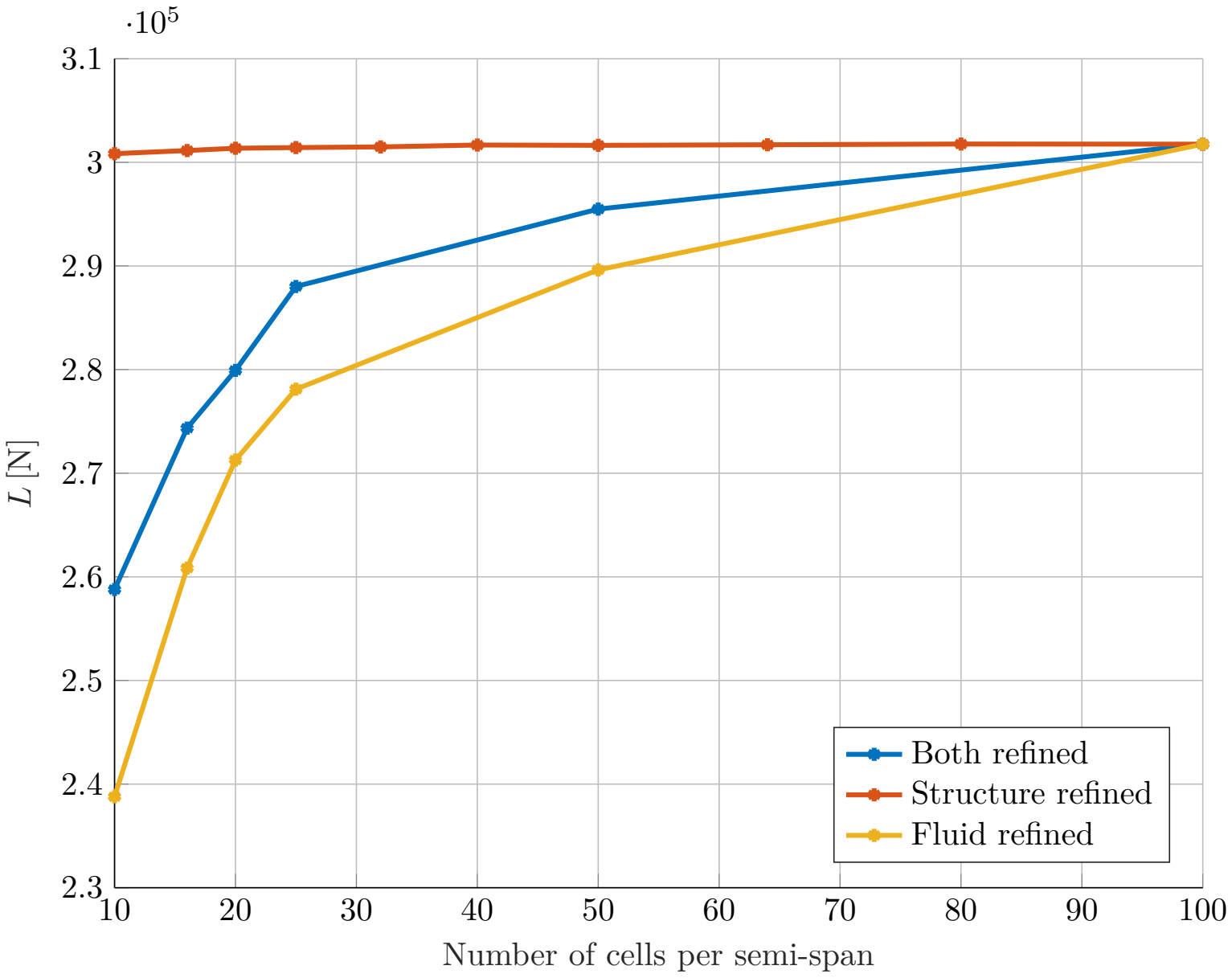
\begin{figure}[ht!]
\centering
\resizebox{0.7\textwidth}{!}{
%
%

\definecolor{mycolor1}{rgb}{0.00000,0.44700,0.74100}%
\definecolor{mycolor2}{rgb}{0.85000,0.32500,0.09800}%
\definecolor{mycolor3}{rgb}{0.92900,0.69400,0.12500}%
\begin{tikzpicture}

\begin{axis}[%
width=4.602in,
height=3.506in,
at={(0.772in,0.473in)},
scale only axis,
xmin=10,
xmax=100,
xlabel style={font=\color{white!15!black}},
xlabel={Number of cells per semi-span},
ymin=230000,
ymax=310000,
ylabel style={font=\color{white!15!black}},
ylabel={$L\,[\si{\newton}]$},
axis background/.style={fill=white},
title style={font=\bfseries},
axis x line*=bottom,
axis y line*=left,
xmajorgrids,
ymajorgrids,
legend pos = south east,
legend style={legend cell align=left, align=left, draw=white!15!black}
]
\addplot [color=mycolor1, line width=1.5pt, mark=asterisk, mark options={solid, mycolor1}]
  table[row sep=crcr]{%
100	301753\\
50	295489\\
25	288018\\
20	279924\\
16	274351\\
10	258778\\
};
\addlegendentry{Both refined}

\addplot [color=mycolor2, line width=1.5pt, mark=asterisk, mark options={solid, mycolor2}]
  table[row sep=crcr]{%
100	301753\\
80	301766\\
64	301695\\
50	301642\\
40	301670\\
32	301488\\
25	301425\\
20	301359\\
16	301138\\
10	300837\\
};
\addlegendentry{Structure refined}

\addplot [color=mycolor3, line width=1.5pt, mark=asterisk, mark options={solid, mycolor3}]
  table[row sep=crcr]{%
100	301753\\
50	289620\\
25	278108\\
20	271269\\
16	260843\\
10	238782\\
};
\addlegendentry{Fluid refined}

\end{axis}

\begin{axis}[%
width=5.938in,
height=4.302in,
at={(0in,0in)},
scale only axis,
xmin=0,
xmax=1,
ymin=0,
ymax=1,
axis line style={draw=none},
ticks=none,
axis x line*=bottom,
axis y line*=left
]
\end{axis}
\end{tikzpicture}%
}
\caption{Lift response of the hydrofoil in the deformed configuration: The plot shows the lift as a function of mesh refinement for the three cases considered.}
\label{fig:Lift}
\end{figure}

We conclude the discussion on the steady-state case by considering a key engineering quantity in fluid dynamics, namely the lift. \figref{fig:Lift} compares the lift values obtained for the three refinement strategies.
A trend similar to that observed for deformation is evident, although the roles of the two physical quantities are reversed. When only the solid mesh is refined, the lift is essentially converged from the first simulation onward, because the fluid mesh is already at its highest resolution. Further refinement of the structural discretization has only a marginal effect on the hydrodynamic forces. In contrast, when the fluid mesh is progressively refined, the lift increases gradually toward an asymptotic converged value. This behavior highlights the strong dependence of hydrodynamic quantities on the resolution of the fluid discretization and confirms the need for a balanced mesh refinement strategy in FSI simulations.

\subsection{Unsteady case}
\label{sec:TimeDependentCase}

\begin{figure}[ht!]
\centering
\resizebox{0.6\textwidth}{!}{
%
%

\definecolor{mycolor1}{rgb}{0.00000,0.44700,0.74100}%
\definecolor{mycolor2}{rgb}{0.85000,0.32500,0.09800}%
\definecolor{mycolor3}{rgb}{0.92900,0.69400,0.12500}%
\begin{tikzpicture}

\begin{axis}[%
width=4.521in,
height=3.566in,
at={(0.758in,0.481in)},
scale only axis,
xmin=0,
xmax=0.5,
xlabel style={font=\color{white!15!black}},
xlabel={$t[s]$},
ymin=0,
ymax=0.018,
ylabel style={font=\color{white!15!black}},
ylabel={$u[m]$},
axis background/.style={fill=white},
title style={font=\bfseries},
axis x line*=bottom,
axis y line*=left,
xmajorgrids,
ymajorgrids,
legend style={legend cell align=left, align=left, draw=white!15!black}
]
\addplot [color=mycolor1, dashed, line width=1.5pt]
  table[row sep=crcr]{%
0	0.0085276227\\
0.01	0.0085276227\\
0.02	0.0085276227\\
0.03	0.0085276227\\
0.04	0.0085276227\\
0.05	0.0085276227\\
0.06	0.0085276227\\
0.07	0.0085276227\\
0.08	0.0085276227\\
0.09	0.0085276227\\
0.1	0.0085276227\\
0.11	0.0085276227\\
0.12	0.0085276227\\
0.13	0.0085276227\\
0.14	0.0085276227\\
0.15	0.0085276227\\
0.16	0.0085276227\\
0.17	0.0085276227\\
0.18	0.0085276227\\
0.19	0.0085276227\\
0.2	0.0085276227\\
0.21	0.0085276227\\
0.22	0.0085276227\\
0.23	0.0085276227\\
0.24	0.0085276227\\
0.25	0.0085276227\\
0.26	0.0085276227\\
0.27	0.0085276227\\
0.28	0.0085276227\\
0.29	0.0085276227\\
0.3	0.0085276227\\
0.31	0.0085276227\\
0.32	0.0085276227\\
0.33	0.0085276227\\
0.34	0.0085276227\\
0.35	0.0085276227\\
0.36	0.0085276227\\
0.37	0.0085276227\\
0.38	0.0085276227\\
0.39	0.0085276227\\
0.4	0.0085276227\\
0.41	0.0085276227\\
0.42	0.0085276227\\
0.43	0.0085276227\\
0.44	0.0085276227\\
0.45	0.0085276227\\
0.46	0.0085276227\\
0.47	0.0085276227\\
0.48	0.0085276227\\
0.49	0.0085276227\\
0.5	0.0085276227\\
};
\addlegendentry{Steady sol.}

\addplot [color=mycolor2, line width=1.3pt, mark=asterisk, mark options={solid, mycolor2}]
  table[row sep=crcr]{%
0	0\\
0.01	0.00546721\\
0.02	0.0142454\\
0.03	0.0161541\\
0.04	0.00911198\\
0.05	0.000730467\\
0.06	0.00255514\\
0.07	0.0111523\\
0.08	0.0166315\\
0.09	0.0126916\\
0.1	0.00285765\\
0.11	0.000889813\\
0.12	0.00747238\\
0.13	0.0156087\\
0.14	0.0154799\\
0.15	0.00602987\\
0.16	0.000731206\\
0.17	0.00396489\\
0.18	0.0132251\\
0.19	0.0170024\\
0.2	0.00957762\\
0.21	0.00218496\\
0.22	0.00121088\\
};
\addlegendentry{Quasi-steady sol.}

\addplot [color=mycolor3, line width=1.3pt, mark=asterisk, mark options={solid, mycolor3}]
  table[row sep=crcr]{%
0	0\\
0.01	0.00408335\\
0.02	0.00990406\\
0.03	0.0128294\\
0.04	0.0134521\\
0.05	0.0103126\\
0.06	0.00724568\\
0.07	0.00580281\\
0.08	0.00582713\\
0.09	0.0079845\\
0.1	0.00946135\\
0.11	0.0102669\\
0.12	0.0098942\\
0.13	0.00860872\\
0.14	0.0078695\\
0.15	0.00746186\\
0.16	0.00787954\\
0.17	0.00860322\\
0.18	0.00896134\\
0.19	0.0091803\\
0.2	0.00877491\\
0.21	0.00846302\\
0.22	0.00820778\\
0.23	0.00817496\\
0.24	0.00844515\\
0.25	0.00856644\\
0.26	0.00877831\\
0.27	0.00866166\\
0.28	0.008601\\
0.29	0.00844143\\
0.3	0.00840898\\
0.31	0.00844118\\
0.32	0.00851135\\
0.33	0.00858249\\
0.34	0.00860121\\
0.35	0.00856405\\
0.36	0.00853752\\
0.37	0.00847832\\
0.38	0.00849916\\
0.39	0.00849988\\
0.4	0.00853331\\
0.41	0.00855951\\
0.42	0.00853312\\
0.43	0.00855896\\
0.44	0.0084963\\
0.45	0.00853746\\
0.46	0.00849509\\
0.47	0.00853941\\
0.48	0.0085234\\
0.49	0.00854047\\
0.5	0.00853308\\
};
\addlegendentry{$\text{Unsteady sol. - }\Theta\text{ = 0.5}$}

\end{axis}
\end{tikzpicture}%
}
\caption{Time history comparison of the hydrofoil deformation obtained using the steady-state, quasi-steady-state, and time-dependent formulation: The persistent periodic oscillation highlights the absence of hydrodynamic damping in the quasi-steady-state case.\label{fig:quasi_steady}}
\end{figure}
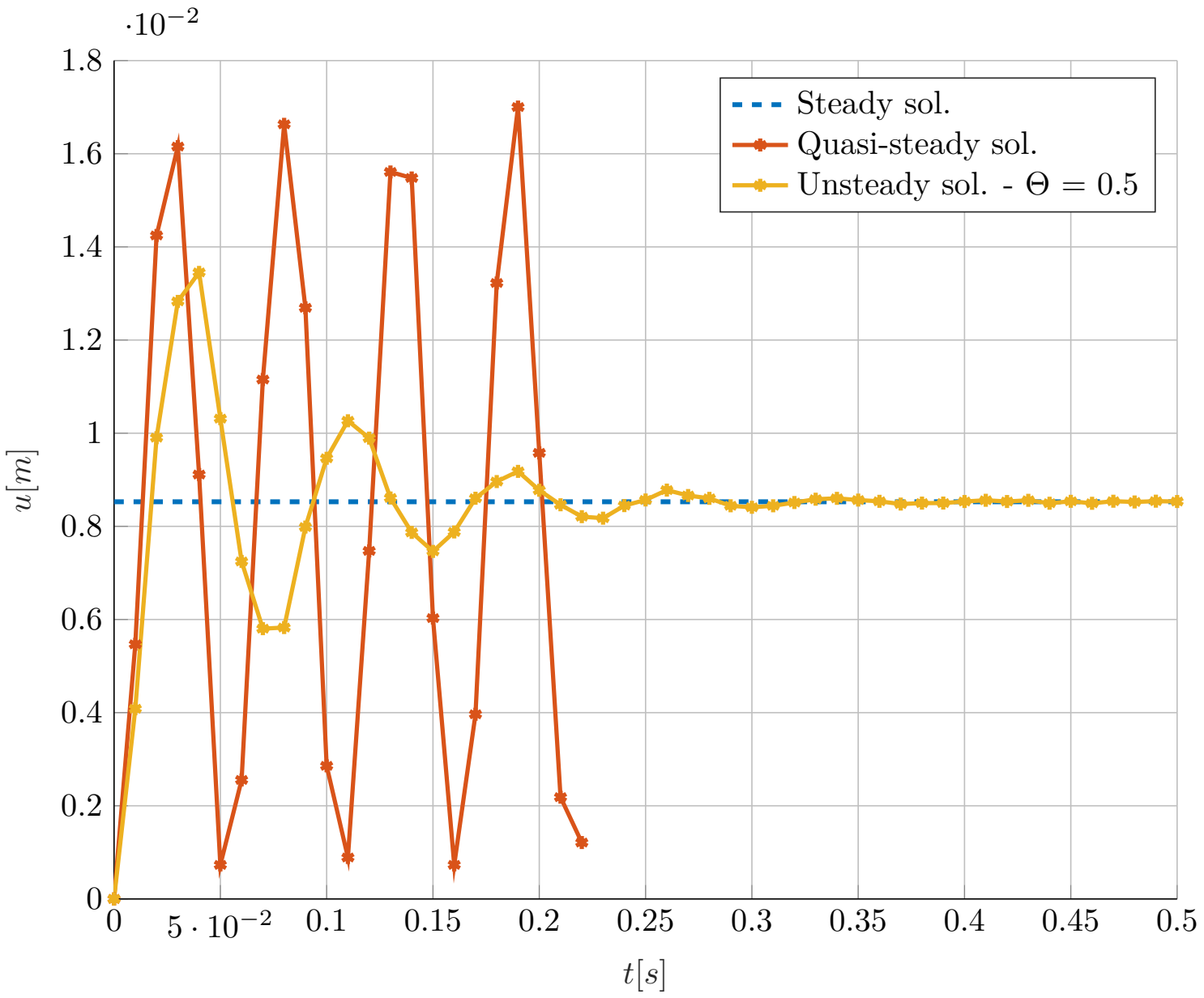

Extending the analysis to the \textit{unsteady} regime presents an additional challenge, as it requires a consistent treatment of the time evolution within the FSI scheme,
together with the associated numerical and computational implications.
As discussed in \secref{sec:BEM}, the potential flow solver is inherently formulated for steady-state problems.
In order to extend it to a time-dependent context as discussed in \secref{subsec:unsteady},
modifications are introduced primarily in the wake evolution algorithm and in the application of the non-penetration condition to the moving solid.
These modifications allow the flow field to evolve over time, while preserving physical consistency.
Before introducing the fully time-dependent formulation, a preliminary analysis was conducted using a \textit{quasi-steady} approach, where the unsteady solver is used for the solid problem, while the fluid is treated as a sequence of steady-state problems. 
Specifically, the quasi-steady assumption is enforced by setting the wall velocity $\indexedFluid{\myvec{\velocity}}_g$ to zero in the Neumann boundary condition \eqref{eq:moove_BC}.
Under these assumptions, the hydrofoil's deformation exhibits a persistent periodic oscillation, as shown in \figref{fig:quasi_steady}.
This behavior can be explained by the hydrodynamic response to hydrofoil deformation. When the hydrofoil moves upward, the effective angle of attack decreases, reducing the lift and opposing the upward motion. Conversely, when it moves downward, the effective angle of attack increases, increasing the lift and opposing the downward motion. In a fully unsteady formulation, this feedback would provide hydrodynamic damping. Because the quasi-steady formulation cannot capture this effect, the system exhibits a persistent limit-cycle oscillation. This highlights the importance of enforcing the kinematic boundary condition correctly; otherwise, the system may continue oscillating without sufficient dissipation to reach a steady state.
For the present analysis, only the finest solid and fluid mesh discretizations are considered. This choice allows us to focus exclusively on temporal effects, avoiding contamination from spatial discretization errors.

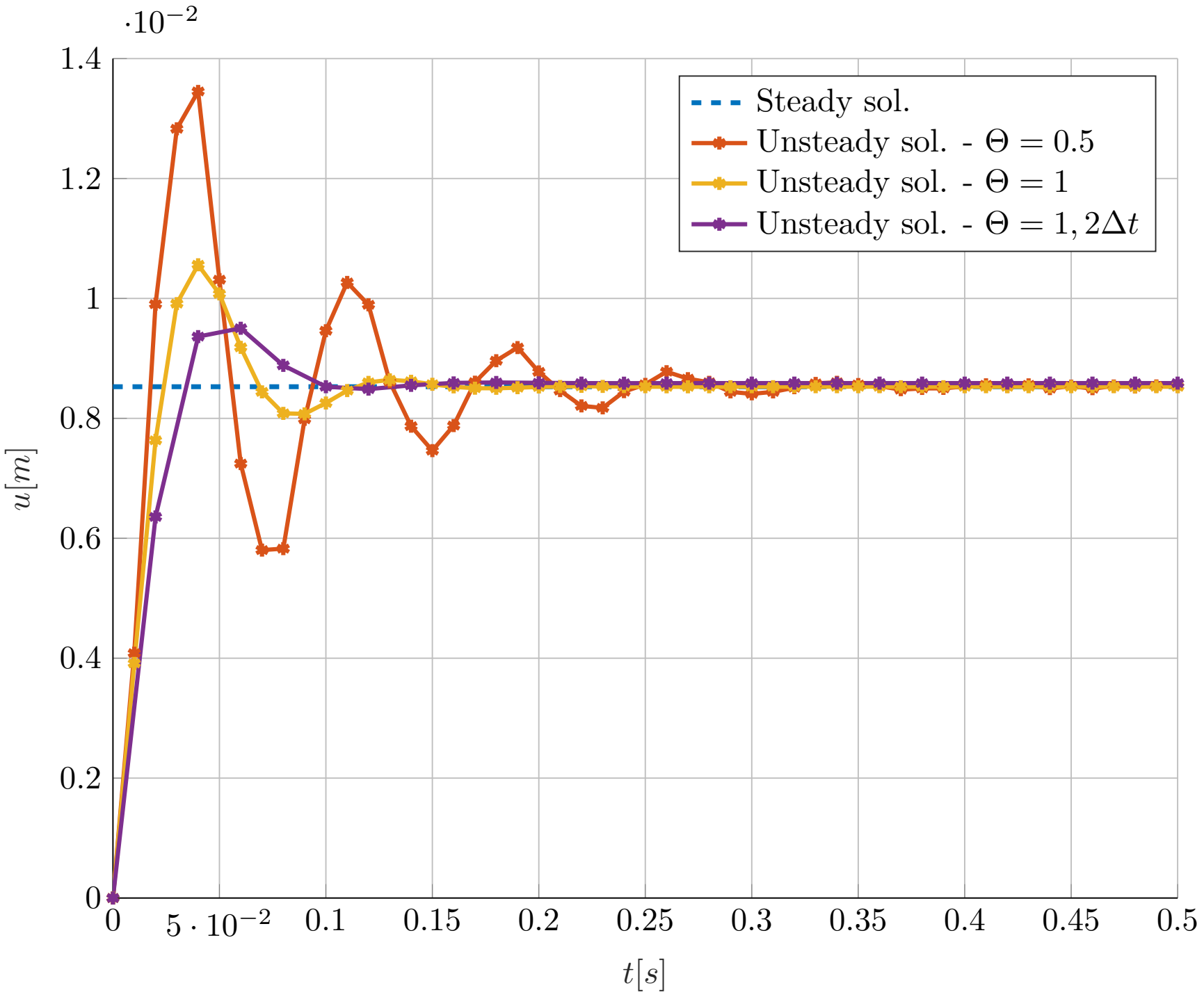
\begin{figure}[ht!]
\centering
\resizebox{0.7\textwidth}{!}{
%
%

\definecolor{mycolor1}{rgb}{0.00000,0.44700,0.74100}%
\definecolor{mycolor2}{rgb}{0.85000,0.32500,0.09800}%
\definecolor{mycolor3}{rgb}{0.92900,0.69400,0.12500}%
\definecolor{mycolor4}{rgb}{0.49400,0.18400,0.55600}%
\begin{tikzpicture}

\begin{axis}[%
width=4.521in,
height=3.566in,
at={(0.758in,0.481in)},
scale only axis,
xmin=0,
xmax=0.5,
xlabel style={font=\color{white!15!black}},
xlabel={$t[s]$},
ymin=0,
ymax=0.014,
ylabel style={font=\color{white!15!black}},
ylabel={$u[m]$},
axis background/.style={fill=white},
axis x line*=bottom,
axis y line*=left,
xmajorgrids,
ymajorgrids,
legend style={legend cell align=left, align=left, draw=white!15!black}
]
\addplot [color=mycolor1, dashed, line width=1.5pt]
  table[row sep=crcr]{%
0	0.0085276227\\
0.01	0.0085276227\\
0.02	0.0085276227\\
0.03	0.0085276227\\
0.04	0.0085276227\\
0.05	0.0085276227\\
0.06	0.0085276227\\
0.07	0.0085276227\\
0.08	0.0085276227\\
0.09	0.0085276227\\
0.1	0.0085276227\\
0.11	0.0085276227\\
0.12	0.0085276227\\
0.13	0.0085276227\\
0.14	0.0085276227\\
0.15	0.0085276227\\
0.16	0.0085276227\\
0.17	0.0085276227\\
0.18	0.0085276227\\
0.19	0.0085276227\\
0.2	0.0085276227\\
0.21	0.0085276227\\
0.22	0.0085276227\\
0.23	0.0085276227\\
0.24	0.0085276227\\
0.25	0.0085276227\\
0.26	0.0085276227\\
0.27	0.0085276227\\
0.28	0.0085276227\\
0.29	0.0085276227\\
0.3	0.0085276227\\
0.31	0.0085276227\\
0.32	0.0085276227\\
0.33	0.0085276227\\
0.34	0.0085276227\\
0.35	0.0085276227\\
0.36	0.0085276227\\
0.37	0.0085276227\\
0.38	0.0085276227\\
0.39	0.0085276227\\
0.4	0.0085276227\\
0.41	0.0085276227\\
0.42	0.0085276227\\
0.43	0.0085276227\\
0.44	0.0085276227\\
0.45	0.0085276227\\
0.46	0.0085276227\\
0.47	0.0085276227\\
0.48	0.0085276227\\
0.49	0.0085276227\\
0.5	0.0085276227\\
};
\addlegendentry{Steady sol.}

\addplot [color=mycolor2, line width=1.3pt, mark=asterisk, mark options={solid, mycolor2}]
  table[row sep=crcr]{%
0	0\\
0.01	0.00408335\\
0.02	0.00990406\\
0.03	0.0128294\\
0.04	0.0134521\\
0.05	0.0103126\\
0.06	0.00724568\\
0.07	0.00580281\\
0.08	0.00582713\\
0.09	0.0079845\\
0.1	0.00946135\\
0.11	0.0102669\\
0.12	0.0098942\\
0.13	0.00860872\\
0.14	0.0078695\\
0.15	0.00746186\\
0.16	0.00787954\\
0.17	0.00860322\\
0.18	0.00896134\\
0.19	0.0091803\\
0.2	0.00877491\\
0.21	0.00846302\\
0.22	0.00820778\\
0.23	0.00817496\\
0.24	0.00844515\\
0.25	0.00856644\\
0.26	0.00877831\\
0.27	0.00866166\\
0.28	0.008601\\
0.29	0.00844143\\
0.3	0.00840898\\
0.31	0.00844118\\
0.32	0.00851135\\
0.33	0.00858249\\
0.34	0.00860121\\
0.35	0.00856405\\
0.36	0.00853752\\
0.37	0.00847832\\
0.38	0.00849916\\
0.39	0.00849988\\
0.4	0.00853331\\
0.41	0.00855951\\
0.42	0.00853312\\
0.43	0.00855896\\
0.44	0.0084963\\
0.45	0.00853746\\
0.46	0.00849509\\
0.47	0.00853941\\
0.48	0.0085234\\
0.49	0.00854047\\
0.5	0.00853308\\
};
\addlegendentry{Unsteady sol. - $\Theta = 0.5$}

\addplot [color=mycolor3, line width=1.3pt, mark=asterisk, mark options={solid, mycolor3}]
  table[row sep=crcr]{%
0	0\\
0.01	0.00391346\\
0.02	0.00763383\\
0.03	0.00991336\\
0.04	0.0105612\\
0.05	0.0100757\\
0.06	0.00918398\\
0.07	0.00844183\\
0.08	0.00808316\\
0.09	0.00807492\\
0.1	0.00825596\\
0.11	0.00846329\\
0.12	0.00859963\\
0.13	0.00864247\\
0.14	0.00861813\\
0.15	0.00856813\\
0.16	0.00852498\\
0.17	0.00850315\\
0.18	0.00850156\\
0.19	0.00851138\\
0.2	0.00852322\\
0.21	0.00853129\\
0.22	0.00853406\\
0.23	0.00853287\\
0.24	0.00853007\\
0.25	0.00852757\\
0.26	0.00852625\\
0.27	0.00852608\\
0.28	0.00852661\\
0.29	0.00852729\\
0.3	0.00852777\\
0.31	0.00852794\\
0.32	0.00852789\\
0.33	0.00852773\\
0.34	0.00852759\\
0.35	0.00852751\\
0.36	0.0085275\\
0.37	0.00852753\\
0.38	0.00852756\\
0.39	0.00852759\\
0.4	0.0085276\\
0.41	0.0085276\\
0.42	0.00852759\\
0.43	0.00852758\\
0.44	0.00852758\\
0.45	0.00852758\\
0.46	0.00852758\\
0.47	0.00852758\\
0.48	0.00852758\\
0.49	0.00852758\\
0.5	0.00852758\\
};
\addlegendentry{Unsteady sol. - $\Theta = 1$}

\addplot [color=mycolor4, line width=1.3pt, mark=asterisk, mark options={solid, mycolor4}]
  table[row sep=crcr]{%
0	0\\
0.02	0.00635585\\
0.04	0.00936334\\
0.06	0.00950287\\
0.08	0.00888365\\
0.1	0.00852733\\
0.12	0.00848756\\
0.14	0.00855035\\
0.16	0.00859135\\
0.18	0.00859847\\
0.2	0.0085924\\
0.22	0.00858773\\
0.24	0.00858668\\
0.26	0.00858723\\
0.28	0.00858775\\
0.3	0.0085879\\
0.32	0.00858785\\
0.34	0.00858779\\
0.36	0.00858777\\
0.38	0.00858777\\
0.4	0.00858778\\
0.42	0.00858778\\
0.44	0.00858778\\
0.46	0.00858778\\
0.48	0.00858778\\
0.5	0.00858778\\
};
\addlegendentry{Unsteady sol. - $\Theta = 1, 2\Delta t$}

\end{axis}
\end{tikzpicture}%
}
\caption{Effects of the time step $\Delta t$ and the change in the value of $\theta$ on the temporal convergence behavior:
The graph shows the asymptotic solution along with three time-dependent curves obtained with $\Delta t = \SI{0.01}{\second}$
using $\theta=0.5$ and $\theta=1.0$, as well as $\Delta t = \SI{0.02}{\second}$ while keeping~$\theta = 1.0$.
\label{fig:TimeDependentComparison}}
\end{figure}

An initial validation step consists of comparing the unsteady solution with the corresponding steady-state result.
For the one-step-$\theta$ method with $\theta=0.5$,
a time step of $\Delta t = 0.01\ s$ is selected, which is sufficiently small to ensure numerical stability.
The coupling strategy is the same as for the steady-state case, namely a serial implicit scheme with a relative convergence criterion.
The result is shown in \figref{fig:TimeDependentComparison}, which displays the time history of the displacement of a point located at the leading edge tip. The solution (red curve) exhibits a damped transient response, characterized by a peak displacement of approximately $1.35\ cm$ and a damped oscillation. After four oscillations, the system approaches its steady-state value, which coincides with the solution given by the steady-state analysis.

A first analysis aims to evaluate the impact of the time integration scheme. Specifically, the {\ost} method is modified from a value of $\theta = 0.5$ to $\theta = 1$. While the first case corresponds to a second-order Crank--Nicolson scheme, which does not impose artificial numerical dissipation, the second case corresponds to a first-order backward Euler method, which introduces significant numerical dissipation. The result, shown as yellow curve in \figref{fig:TimeDependentComparison}, is a more strongly damped response (with a peak of about $\SI{1.05}{\centi\meter}$), and the solution converges rapidly toward equilibrium within about twenty time steps.

A second analysis is performed to study the influence of the time step size~$\Delta t$ on the stability and accuracy of the coupled solution. \figref{fig:TimeDependentComparison} compares the aforementioned results with those obtained using a time step
of~$\Delta t = 0.02\ s$.
While maintaining a value of $\theta = 1$,
the most obvious effect of increasing the time step size is an increase in numerical dissipation. This is reflected in a reduced peak displacement (approximately $9.5\ mm$) and a faster convergence to the steady state.
However, both unsteady simulations converge to the same steady-state solution, with a relative error of about 0.7\%.
Both analyses,
{\ie} changing the time integration scheme and increasing the time step, yield the expected results and behavior.


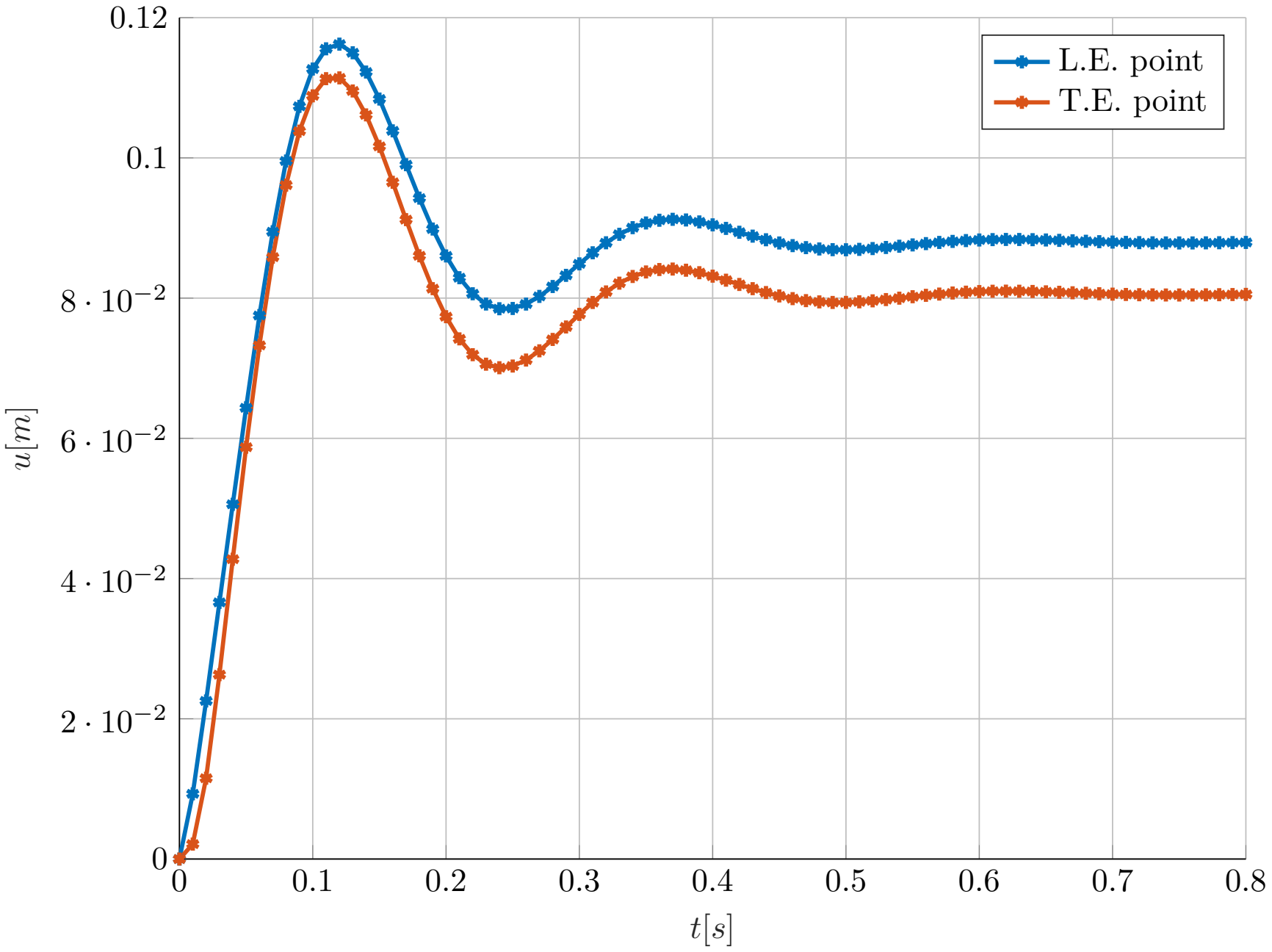
\begin{figure}[ht!]
\centering
\resizebox{0.7\textwidth}{!}{
%
%

\definecolor{mycolor1}{rgb}{0.00000,0.44700,0.74100}%
\definecolor{mycolor2}{rgb}{0.85000,0.32500,0.09800}%
\begin{tikzpicture}

\begin{axis}[%
width=4.521in,
height=3.566in,
at={(0.758in,0.481in)},
scale only axis,
xmin=0,
xmax=0.8,
xlabel style={font=\color{white!15!black}},
xlabel={$t[s]$},
ymin=0,
ymax=0.12,
ylabel style={font=\color{white!15!black}},
ylabel={$u[m]$},
axis background/.style={fill=white},
axis x line*=bottom,
axis y line*=left,
xmajorgrids,
ymajorgrids,
legend style={legend cell align=left, align=left, draw=white!15!black}
]
\addplot [color=mycolor1, line width=1.3pt, mark=asterisk, mark options={solid, mycolor1}]
  table[row sep=crcr]{%
0	0\\
0.01	0.00929967\\
0.02	0.0225464\\
0.03	0.0366026\\
0.04	0.050596\\
0.05	0.0643532\\
0.06	0.0775151\\
0.07	0.0894621\\
0.08	0.0995568\\
0.09	0.107354\\
0.1	0.112671\\
0.11	0.115557\\
0.12	0.116225\\
0.13	0.114993\\
0.14	0.112245\\
0.15	0.108394\\
0.16	0.103857\\
0.17	0.0990298\\
0.18	0.0942634\\
0.19	0.0898511\\
0.2	0.0860169\\
0.21	0.0829128\\
0.22	0.0806206\\
0.23	0.0791574\\
0.24	0.0784851\\
0.25	0.0785216\\
0.26	0.0791527\\
0.27	0.0802446\\
0.28	0.0816557\\
0.29	0.0832459\\
0.3	0.0848864\\
0.31	0.0864652\\
0.32	0.087892\\
0.33	0.0891007\\
0.34	0.0900487\\
0.35	0.0907173\\
0.36	0.0911081\\
0.37	0.0912402\\
0.38	0.0911461\\
0.39	0.0908672\\
0.4	0.0904504\\
0.41	0.0899438\\
0.42	0.0893937\\
0.43	0.0888414\\
0.44	0.0883227\\
0.45	0.0878647\\
0.46	0.087487\\
0.47	0.0872008\\
0.48	0.0870098\\
0.49	0.086911\\
0.5	0.0868962\\
0.51	0.0869532\\
0.52	0.0870669\\
0.53	0.0872214\\
0.54	0.0874004\\
0.55	0.0875887\\
0.56	0.0877731\\
0.57	0.0879425\\
0.58	0.0880885\\
0.59	0.0882055\\
0.6	0.0882909\\
0.61	0.088344\\
0.62	0.0883668\\
0.63	0.0883624\\
0.64	0.0883355\\
0.65	0.0882912\\
0.66	0.0882351\\
0.67	0.0881727\\
0.68	0.0881087\\
0.69	0.0880476\\
0.7	0.0879927\\
0.71	0.0879464\\
0.72	0.0879104\\
0.73	0.0878854\\
0.74	0.0878711\\
0.75	0.0878667\\
0.76	0.0878711\\
0.77	0.0878826\\
0.78	0.0878992\\
0.79	0.0879193\\
0.8	0.0879409\\
};
\addlegendentry{L.E. point}

\addplot [color=mycolor2, line width=1.3pt, mark=asterisk, mark options={solid, mycolor2}]
  table[row sep=crcr]{%
0	0\\
0.01	0.0021293\\
0.02	0.0115241\\
0.03	0.0262949\\
0.04	0.042766\\
0.05	0.0587363\\
0.06	0.0732581\\
0.07	0.0858421\\
0.08	0.0961167\\
0.09	0.103818\\
0.1	0.10885\\
0.11	0.1113\\
0.12	0.111411\\
0.13	0.109545\\
0.14	0.106134\\
0.15	0.10164\\
0.16	0.0965182\\
0.17	0.0911942\\
0.18	0.0860372\\
0.19	0.0813479\\
0.2	0.0773498\\
0.21	0.0741875\\
0.22	0.0719297\\
0.23	0.0705769\\
0.24	0.070072\\
0.25	0.0703134\\
0.26	0.071168\\
0.27	0.0724849\\
0.28	0.0741076\\
0.29	0.0758851\\
0.3	0.0776803\\
0.31	0.0793766\\
0.32	0.0808822\\
0.33	0.0821317\\
0.34	0.0830864\\
0.35	0.0837323\\
0.36	0.0840772\\
0.37	0.0841467\\
0.38	0.0839798\\
0.39	0.0836243\\
0.4	0.0831324\\
0.41	0.0825569\\
0.42	0.081947\\
0.43	0.0813472\\
0.44	0.0807934\\
0.45	0.0803137\\
0.46	0.0799268\\
0.47	0.0796422\\
0.48	0.0794621\\
0.49	0.0793813\\
0.5	0.0793894\\
0.51	0.0794718\\
0.52	0.0796116\\
0.53	0.0797908\\
0.54	0.0799922\\
0.55	0.0801994\\
0.56	0.0803983\\
0.57	0.0805778\\
0.58	0.0807296\\
0.59	0.0808484\\
0.6	0.0809319\\
0.61	0.0809804\\
0.62	0.0809963\\
0.63	0.0809838\\
0.64	0.0809481\\
0.65	0.0808951\\
0.66	0.0808309\\
0.67	0.0807611\\
0.68	0.0806914\\
0.69	0.0806258\\
0.7	0.0805679\\
0.71	0.0805202\\
0.72	0.0804841\\
0.73	0.08046\\
0.74	0.0804476\\
0.75	0.0804458\\
0.76	0.0804531\\
0.77	0.0804676\\
0.78	0.0804872\\
0.79	0.0805099\\
0.8	0.0805338\\
};
\addlegendentry{T.E. point}

\end{axis}
\end{tikzpicture}%
}
\caption{Deformation over time of points located at the leading-edge and trailing-edge at the tip section of the hydrofoil: The curves respectively converge to a value of approximately $9\ cm$ and $8\ cm$ after about $0.8\ s$ of simulation time. The corresponding animation, showing the 3D deformation of the hydrofoil, is available at: \url{https://youtu.be/uPuY7yZnVS0}.}\label{fig:YoungInvestigation}
\end{figure}

After this model validation and as a final analysis, we investigated the effect of varying the Young's modulus, thereby considering a more compliant material. In particular, the shear modulus was reduced by a factor of 10 compared to the reference case (represented by the yellow curve in~\figref{fig:TimeDependentComparison}), while keeping Poisson's ratio ($\nu$) constant. Since $E = 2 G(1+\nu)$, this also results in a tenfold reduction of the Young's modulus. The resulting deformation is shown in \figref{fig:YoungInvestigation}.
As expected, the deformation is significantly larger, nevertheless, the system still manages to reach a steady-state solution. This behavior demonstrates that the proposed fluid-structure coupling is able to capture relatively large deformations while maintaining the convergence of the coupled solution.
An important aspect to consider, however, is the effective angle of attack experienced by the flow as the hydrofoil deforms. Excessive deformation could lead to flow separation and stall, a phenomenon that cannot be adequately reproduced by the current potential flow model 
. For the range of Reynolds numbers considered in this work, experimental data for the NACA 0012 airfoil indicate that stall occurs at angles of attack exceeding $15$-$16^\circ$ \citet{abbott1959theory}.
To assess whether the deformation could cause the hydrofoil to enter a range of angles of attack associated with stall, a heuristic and deliberately conservative estimate of the effective angle of attack was performed. The kinematic contribution associated with the hydrofoil’s vertical velocity and the geometric contribution associated with the change in chord angle were considered separately. The maximum vertical velocity and the maximum change in the chord angle induced by deformation were used independently, even though their respective maximum values do not occur at the same instant. This approach provides a conservative estimate of the maximum possible contribution of deformation to the effective angle of attack.
The deformation history reported in \figref{fig:YoungInvestigation} shows that, although the hydrofoil undergoes a relatively large overall vertical displacement, the difference between the leading- and trailing-edge displacements remains comparatively small. In the asymptotic regime, the maximum difference between the two displacements is approximately $10\ mm$. For a chord length of $c=1\ m$, this corresponds to a maximum change in chord inclination of approximately
$\Delta\theta_{max}\approx 0.57^\circ$ according to Eq.~\eqref{eq:TwistAngle}.
The kinematic contribution can instead be estimated from the maximum vertical velocity. For the present free-stream velocity, $V_\infty \approx 15.43\ \frac{m}{s}$, the maximum vertical velocity considered in the simulation is $V_{z, max}=1.622\ \frac{m}{s}$. This corresponds to a velocity-induced angular contribution of approximately $\Delta\alpha_{kin}\simeq\arctan\left(\frac{V_{z, max}}{V_\infty}\right)\approx 6.0^\circ.$

This latter simulation therefore pushes the model to the limit of its range of applicability, and perhaps even slightly beyond it. Nevertheless, the coupling algorithm remains stable and converges.

\section{Concluding remarks}
\label{sec:Conclusions}

This work demonstrated the feasibility of coupling a BEM-based fluid solver with a FEM-based structural solver within a partitioned FSI scheme. To the authors' knowledge, the proposed framework is also particularly relevant from the perspective of the interface treatment, where the fluid and structural solvers are coupled through a Neumann--Neumann formulation. The coupling is handled via the {\precice} open source library, enabling a modular partitioned approach in which the two physical problems are solved separately and only the required interface quantities are exchanged.
A careful analysis of the time-dependent problem underscores the importance of a consistent treatment of the fluid dynamics and coupling strategy for accurately capturing transient fluid-structure interactions. When the problem is treated as quasi-steady, persistent oscillations are observed and the system does not reach a stable equilibrium. This behavior highlights the need for a consistent treatment of both the fluid dynamics and the coupling algorithm to ensure the stability and convergence of the coupled FSI solution.

The study focused on a realistic case study, with structural properties selected to represent the expected flexibility of hydrofoils used in competitive applications. The obtained results were compared with the reference solution reported in~\citet{Knight}, in which the same physical problem is investigated using a fluid model based on the Navier--Stokes equations. The agreement between the two approaches provides further validation of the proposed framework and is particularly significant given the substantially different fluid-dynamic formulations.

Future work will address more complex configurations, including sails and other highly deformable structures. Of particular interest is the extension of this coupling strategy to models with different dimensional representations, such as a three-dimensional fluid model coupled to a one- or two-dimensional structural model.

\section*{Acknowledgements}

L. C. acknowledges Piano Nazionale di Ripresa e Resilienza (PNRR) and ToolsPole for co-funding his PhD scholarship.
A. M. acknowledges project ROMEU: Reduced Order Models for Environmental and Urban flow (CUP D53D230188800) funded by
Ministero Università e Ricerca (MUR), Italy, and the support of Istituto Nazionale di Alta Matematica "Francesco Severi" (INdAM), Gruppo Nazionale per il Calcolo Scientifico (GNCS).
A.M and M.P. acknowledge Regional Program FESR Toscana 2021-2027 - Call RS2 2023 "Avanguardia e Qualità nell'Universo del Rowing Acquatico - AQUA ROW" (CUP ST 27717.29122023.043000561\_2634). 
M. F., A. P., and M. M. acknowledge funding by \emph{dtec.bw -- Digitalization and Technology Research Center of the Bundeswehr}
under the project ``hpc.bw -- Competence Platform for High Performance Computing''.
dtec.bw is funded by the European Union – NextGenerationEU.

\section*{Data Availability Statement}

All data that support the findings of this study are available from the corresponding author upon reasonable request.

\section*{CRediT authorship contribution statement}


\textbf{Luca Cattarossi:} Formal Analysis, Methodology, Software, Validation, Visualization, Writing – Original Draft Preparation;
\textbf{Max Firmbach:} Methodology, Software, Writing – Original Draft Preparation;
\textbf{Matthias Mayr:} Conceptualization, Methodology, Supervision, Writing – Original Draft Preparation, Writing – Review \& Editing;
\textbf{Andrea Mola:} Conceptualization, Supervision, Writing – Original Draft Preparation, Writing – Review \& Editing;
\textbf{Alexander Popp:} Supervision, Writing – Review \& Editing;
\textbf{Marco Paggi:} Supervision, Writing – Review \& Editing;

All authors read and approved the final manuscript.

\section*{Declaration of Competing Interest}

The authors declare that they have no known competing financial interests or personal relationships
that could have appeared to influence the work reported in this paper.

\bibliographystyle{unsrtnat}

\bibliography{bibliography}

\end{document}